\documentclass[12pt]{article}
\usepackage[utf8]{inputenc}
\usepackage{amssymb}
\usepackage{amsbsy}
\usepackage{latexsym}
\usepackage{amsmath}
\allowdisplaybreaks
\usepackage{array}
\usepackage{multirow}
\usepackage{graphicx}
\usepackage{caption}
\usepackage{subcaption}
\usepackage{algorithmic}
\usepackage{float}
\usepackage{hyperref}
\usepackage{url} 
\usepackage{cleveref}
\usepackage{algorithm}
\usepackage{amsthm}
\usepackage{verbatim}
\usepackage{color}
\usepackage{geometry}  
\usepackage{dsfont}
\usepackage[mathscr]{eucal}
\usepackage{booktabs}
\usepackage{epstopdf}
\usepackage[left]{lineno}
\usepackage{bbm}
\usepackage{makecell}
\usepackage{orcidlink}

\DeclareMathOperator*{\esssup}{ess\,sup}

\theoremstyle{definition}
\newtheorem{theorem}{Theorem}
\newtheorem{definition}{Definition}
\newtheorem{lemma}{Lemma}

\newtheorem{proposition}{Proposition}
\newtheorem{corollary}{Corollary}
\newtheorem{hypothesis}{Hypothesis}

\newtheorem{maintheorem}{Theorem}

\numberwithin{equation}{section}
\numberwithin{figure}{section}
\numberwithin{table}{section} 

\newcommand{\avg}[1]{\left\{\!\!\left\{#1\right\}\!\!\right\}}
\newcommand{\diff}[1]{\left[\!\left[#1\right]\!\right]}

\newcommand{\diffL}[1]{\left[\!\!\left[#1\right]\!\!\right]}
\newcommand{\modL}[1]{\left|#1\right|}

\newcommand{\sumintK}[1]{\sum_{\sigma \in \mathcal{E}(\mathcal{K}) \bigcap \mathcal{E}_{\text{int}}} \frac{|\sigma|}{|\mathcal{K}|}}
\newcommand{\sumintKK}[1]{\sum_{\sigma \in \mathcal{E}(\mathcal{K})} \frac{|\sigma|}{|\mathcal{K}|}}
\newcommand{\sumK}[1]{\sum_{\mathcal{K} \in \mathcal{T}_h} }
\newcommand{\sumintall}[1]{\sum_{\sigma \in \mathcal{E}_h}}
\newcommand{\norm}[1]{\left\lVert#1\right\rVert}
\newcommand{\dx}[1]{\ \mathrm{d}x}
\newcommand{\dy}[1]{\ \mathrm{d}y}
\newcommand{\dt}[1]{\ \mathrm{d}t}
\newcommand{\ds}[1]{\ \mathrm{d}s}
\newcommand{\dK}[1]{\ \mathrm{d}\mathcal{K}}
\newcommand{\divx}[1]{\text{div}_x}
\newcommand{\divh}[1]{\text{div}_h}


\hypersetup{
    colorlinks=true, linkcolor=blue,
    urlcolor=cyan, citecolor=blue,
}

\title{Continuous data assimilation for the compressible Navier-Stokes equations\footnote{ \textbf{Funding:} The authors gratefully acknowledge the funding of the Gutenberg Research College University Mainz; DFG Project 525853336 funded within Focused Programme SPP 2410 "Hyperbolic Balance Laws: Complexity, Scales and Randomness"; and the Mainz Institute of Multiscale Modeling.}}
\date{}

\author{
Megala Anandan\orcidlink{0000-0003-4631-3996}\thanks{Institute for Mathematics, Johannes Gutenberg University of Mainz, 55128 Mainz, Germany. E-mail: manandan@uni-mainz.de}
	\and M\'{a}ria Luk\'{a}\v{c}ov\'{a}-Medvid'ov\'{a}\orcidlink{0000-0002-4351-0161}\thanks{Institute for Mathematics, Johannes Gutenberg University of Mainz, 55128 Mainz, Germany; RMU Co-Affiliate, Technical University of Darmstadt, Germany. E-mail: lukacova@uni-mainz.de }
\and Jiahui Zhang\orcidlink{0000-0003-4796-5371}\thanks{Institute for Mathematics, Johannes Gutenberg University of Mainz, 55128 Mainz, Germany. E-mail: jizhang@uni-mainz.de
	} 
}

\begin{document}

\maketitle

\begin{abstract}
    We consider continuous data assimilation technique for the compressible Navier-Stokes equations. It is based on a feedback mechanism that incorporates coarse observational measurements over a time interval into the mathematical model. We perform rigorous numerical analysis to establish that the numerical solution of the synchronised system yields a reliable approximation of the compressible barotropic Navier-Stokes equations after synchronisation over a time interval. Numerical experiments confirm the theoretical results and demonstrate synchronisation property.
\end{abstract}


\section{Introduction}\label{se:in}

Continuous data assimilation (CDA) provides a framework for incorporating
observational measurements directly into the governing equations of a
mathematical model via a feedback (nudging) mechanism acting continuously in
time. The aim is to recover the full state of the system from partial,
coarse-resolution observations, enabling reliable long-time predictions
independently of the initial data. The idea of relaxing a model solution
toward observations was introduced in meteorology by Hoke and
Anthes~\cite{hoke1976initialization}. A rigorous mathematical foundation was
provided by Azouani, Olson, and Titi~\cite{azouani2014continuous}, who
established synchronisation between the nudged solution and the reference
solution for the two-dimensional incompressible Navier--Stokes equations.

To illustrate the ideas, let $u(t)$ denote the reference
solution of a dynamical system
\begin{equation*}
    \frac{\mathrm{d}u}{\mathrm{d}t} = F(u), \quad u(0) = u_0
\end{equation*}
with unknown initial data $u_0$, and let $I_\delta[u(t)]$ denote coarse spatial
observations of the system at resolution $\delta > 0$. The CDA algorithm seeks
an approximate solution $v(t)$, evolving from arbitrary initial data
$v(0) = v_0$, governed by the synchronised system
\begin{equation*}
    \frac{\mathrm{d}v}{\mathrm{d}t} = F(v)
    - \Lambda\bigl(I_\delta[v] - I_\delta[u]\bigr),
    \quad v(0) = v_0,
\end{equation*}
where $\Lambda > 0$ is a nudging parameter. For suitable $\Lambda$
and sufficiently fine resolution $\delta$, the feedback term steers the
coarse-scale dynamics of $v$ toward those of $u$, yielding synchronisation
$v(t) \to u(t)$ as $t \to \infty$, regardless of the choice of $v_0$.

\subsection{Related results}

Since the seminal work of Azouani, Olson, and
Titi~\cite{azouani2014continuous}, the CDA framework has undergone 
rigorous mathematical analysis. Azouani and Titi~\cite{azouani2014feedback}
established that the nudging parameter $\Lambda$ can be interpreted through
the theory of finite determining modes, giving a precise criterion for
the resolution of observations required to ensure synchronisation. The
discrete-in-time analogue of the algorithm and its long-time statistical
properties were subsequently studied by Foias, Mondaini, and
Titi~\cite{foias2016discrete}, a perspective that is particularly relevant
for numerical implementations. The numerical analysis of CDA for the incompressible Navier--Stokes equations includes error estimates uniform in time for spectral Galerkin methods \cite{MonTit2018, IbdMonTit2020}, finite element methods \cite{GarNovTit2020, GarNov2020, LarRebZer2019, RebZer2021} and reduced order models \cite{ZerRebSchIli2019, GarNovRub2022}; see also \cite{GesOlsTit2016} for a computational study. CDA was also applied to a velocity-vorticity formulation of the two-dimensional Navier--Stokes equations \cite{GarLarRebVarZer2021} and to parameter recovery \cite{CarHudLar2020}. The algorithm has since been extended and
analysed for a wide variety of incompressible fluid and geophysical models,
including the three-dimensional Navier--Stokes-$\alpha$ equations, B\'enard
convection, porous media flows, and settings with stochastic measurement
noise; see~\cite{albanez2016continuous, farhat2015benard,
markowich2016continuous, bessaih2015continuous, farhat2016charney,
carlson2023superexponential} and the references therein.

While the CDA framework is well-established for incompressible flows, its
extension to compressible fluid dynamics poses significant challenges.
Compressible flows are characterised by strong coupling between density,
velocity, and pressure, a broad spectrum of wave speeds, and the delicate
interplay between compressible and viscous effects, making both the
mathematical analysis and the numerical approximation considerably more
demanding. Feireisl and Neves~\cite{FeiNev2025} extended the CDA framework
to the Navier--Stokes--Fourier system for compressible, rotating, thermally
driven fluids, providing a rigorous proof of the tracking property in the
low Mach number regime. CDA was subsequently studied for a singular limit of
the three-dimensional compressible Navier--Stokes--Fourier system with
rotation~\cite{feireisl2026system}. For the barotropic Navier--Stokes
system, Feireisl~\cite{feireisl2026data} established complete
synchronisation on any compact prediction interval under suitable nudging
parameters. At the fully discrete level, Chaumet and Giesselmann~\cite{chaumet2026observer} recently established a rigorous error estimate for a discrete observer for the one-dimensional
barotropic Euler equations, employing a mixed finite element discretisation
and the relative energy technique to obtain a uniform-in-time error bound.

Despite these advances, a CDA scheme with rigorous error analysis for the multidimensional barotropic Navier--Stokes equations has not been considered in the literature. The present paper provides the first results on rigorous numerical error analysis of CDA for viscous compressible fluid flows. We present the analysis for DG scheme.

\subsection{Main contributions}
The main contributions of the paper are as follows:
\begin{itemize}
    \item We develop a
fully discrete numerical scheme for the barotropic
Navier--Stokes equations within the CDA framework. We discretise the
synchronised system by a discontinuous Galerkin (DG)
method~\cite{reed1973triangular}, employing the Symmetric Interior Penalty
Galerkin (SIPG) approach~\cite{arnold1982interior, Arnold2002} for the
viscous terms. To circumvent the severe time-step restriction arising from
the stiff viscous and nudging contributions, we employ an implicit-explicit
Runge--Kutta (IMEX-RK) time integrator~\cite{ascher1997implicit,
pareschi2000implicit}, treating the viscous and nudging terms implicitly and
the convective fluxes explicitly.
    \item We perform rigorous numerical analysis to show that the numerical solution of the semi-discrete DG scheme for the synchronised system provides a reliable approximation of the barotropic Navier-Stokes equations once synchronisation is achieved over a finite time interval. The following theorem states this result in an informal way:
    \begin{maintheorem}[Synchronisation property]
    Let $(\widehat{\varrho}_h,\widehat{\boldsymbol{u}}_h)$ be the numerical solution corresponding to the semi-discrete DG scheme for the synchronised barotropic Navier-Stokes equations and let $(\varrho,\boldsymbol{u})$ be the solution of the observed system with regularity $W^{1,\infty}([0,\tau],\allowbreak W^{k+1,\infty}(\Omega;\mathbb{R}^{d+1}))$. Then, under suitable conditions on the nudging parameters $\Lambda_\varrho, \Lambda_{\boldsymbol{u}}$, we obtain for $\tau \leq T$,
\begin{equation*}
    \int_{\Omega}E(\widehat{\varrho}_h,\widehat{\boldsymbol{u}}_h|\varrho,\boldsymbol{u}) \dx{} (t=\tau) \lesssim \mathrm{e}^{-(\Lambda_\varrho-C)\tau}\int_{\Omega}E(\widehat{\varrho}_h,\widehat{\boldsymbol{u}}_h|\varrho,\boldsymbol{u}) \dx{} (t=0) + h^k + \text{observation errors},
\end{equation*}
and for $\tau > T$,
\begin{equation*}
    \int_{\Omega}E(\widehat{\varrho}_h,\widehat{\boldsymbol{u}}_h|\varrho,\boldsymbol{u}) \dx{} (t=\tau) \lesssim \left[ h^k +   \int_{\Omega}E(\widehat{\varrho}_h,\widehat{\boldsymbol{u}}_h|\varrho,\boldsymbol{u}) \dx{} (t=T) \right] \mathrm{e}^{C(\tau-T)}.
\end{equation*}
\end{maintheorem}
Here $\int_{\Omega}E(\widehat{\varrho}_h,\widehat{\boldsymbol{u}}_h|\varrho,\boldsymbol{u}) \dx{}$ is the relative energy or the Bregman distance that measures the distance between $(\widehat{\varrho}_h,\widehat{\boldsymbol{u}}_h)$ and $(\varrho,\boldsymbol{u})$. The precise statement and proof of the above theorem are presented in \Cref{se:es}, after introducing the necessary notation and auxiliary lemmas. 
    \item We present numerical experiments to illustrate theoretical results and demonstrate synchronisation property of the method. 
\end{itemize}

\subsection{Outline}
The paper is structured as follows. In Sections \ref{se:ar} and \ref{se:dg}, we present
the problem description and the numerical discretisation using the Symmetric Interior Penalty Galerkin (SIPG) method, respectively.  In Section \ref{se:es}, 
we present the rigorous analysis that proves the synchronisation
of the numerical solutions of the synchronised system with the strong solution of the
observed system. Numerical experiments in Section \ref{se:ex}  illustrate the
synchronisation of the CDA method. Finally,  Section~\ref{se:co}  presents concluding remarks.

\section{Problem description}\label{se:ar}
The observed system describes viscous compressible fluid flows governed by barotropic Navier-Stokes equations, 
\begin{align} 
    &\partial_t \varrho +  \divx{} ({\varrho} {\boldsymbol{u}}) = 0, \label{NS_rho}\\
    &\partial_t (\varrho\boldsymbol{u}) +  \divx{} ({\varrho} {\boldsymbol{u}} \otimes {\boldsymbol{u}} + p\mathbb{I})   = \varrho  {\boldsymbol{f}} + \divx{} \mathbb{S}(\nabla_x{\boldsymbol{u}}). \label{NS_m}
\end{align} 
Here $\varrho$, $\boldsymbol{u}$, $p(\varrho) = \kappa \varrho^\gamma$ are the density, fluid velocity, and pressure, respectively. $\boldsymbol{f}$ is a driving force, 
$\kappa$ is a positive constant and $\gamma>1$ is the adiabatic coefficient. 
$\mathbb{S}$ is the viscous stress tensor given by
\begin{equation}\label{visc}
    \mathbb{S}(\nabla_x{\boldsymbol{u}}) = \mu\left(\nabla_x \boldsymbol{u} + \nabla_x^T \boldsymbol{u} - \frac{2}{d} \divx{} \boldsymbol{u} \mathbb{I}\right) + \lambda \divx{} \boldsymbol{u} \mathbb{I},\ \mu>0,\ \lambda\geq 0.
\end{equation}
The total energy is given by $\frac{1}{2} \varrho |\boldsymbol{u}|^2 + P(\varrho)$, where the potential or internal energy $P(\varrho) = \frac{p(\varrho)}{\gamma - 1} =  \frac{\kappa}{\gamma - 1} \varrho^\gamma$. The observed system \eqref{NS_rho}-\eqref{NS_m} is considered on a periodic spatial domain $\Omega \subset \mathbb{R}^d, d=2,3,$ and time domain $(T^-, T^+) \subset \mathbb{R}$, with $-\infty<T^-<0<T^+<+\infty$. 

As proposed by Feireisl \cite{feireisl2026data}, we consider the following synchronised system in the time interval $(0,T^+)$,
\begin{align}
    &\partial_t \widehat\varrho +  \divx{} (\widehat{\varrho} \widehat{\boldsymbol{u}})  =-\mathbbm{1}_{t\in[0,T]}\Lambda_{{\varrho}}(\widehat{\varrho} - {I}_{\delta}[\varrho]), \label{ns_s_rho}\\
    &\partial_t (\widehat{\varrho} \widehat{\boldsymbol{u}}) + \divx{}(\widehat{\varrho} \widehat{\boldsymbol{u}} \otimes \widehat{\boldsymbol{u}} + \widehat{p}\mathbb{I})  = \widehat\varrho \widehat{\boldsymbol{f}} +  \divx{} \mathbb{S}(\nabla_x\widehat{\boldsymbol{u}}) -\mathbbm{1}_{t\in[0,T]}\Lambda_{{\boldsymbol{u}}}(1+\widehat \varrho) (\widehat{\boldsymbol{u}} - {I}_{\delta}[\boldsymbol{u}]). \label{ns_s_m}
\end{align}  
Here $\Lambda_\varrho,\Lambda_{\boldsymbol{u}}$ are positive relaxation parameters, and ${I}_{\delta}[(\cdot)]$ corresponds to the coarse observations of $(\cdot)$ at the scale $\delta$. The coarse-scale observations $I_\delta[\varrho], I_\delta[\boldsymbol{u}]$ are incorporated as a nudging (or feedback) mechanism acting over the time interval $[0,T]$. Subsequently, the time interval $(T,T^+)$ is the prediction period where the solution $(\widehat\varrho, \widehat\varrho\widehat{\boldsymbol{u}})$ for synchronised system \eqref{ns_s_rho}-\eqref{ns_s_m} is a reliable approximation of $(\varrho, \varrho \boldsymbol{u})$ in \eqref{NS_rho}-\eqref{NS_m}.  The operator ${I}_{\delta}$ is chosen in a way such that it satisfies $\norm{I_{\delta}[\boldsymbol{u}]-\boldsymbol{u}}_{L^\infty((0,T)\times\Omega)}^2 \lesssim \delta$, cf. Equation (4.16) of \cite{feireisl2026data}. The total energy of the synchronised system \eqref{ns_s_rho}-\eqref{ns_s_m} is given by $\frac{1}{2} \widehat{\varrho} |\widehat{\boldsymbol{u}}|^2 + P(\widehat{\varrho})$, where $P(\widehat{\varrho}) = \frac{p(\widehat{\varrho})}{\gamma - 1} =  \frac{\kappa}{\gamma - 1} \widehat{\varrho}^\gamma$.  \\
The following theorem shows that a generalised solution, the so-called dissipative weak solution, of the synchronised system \eqref{ns_s_rho}-\eqref{ns_s_m} is close to the strong solution of the observed system \eqref{NS_rho}-\eqref{NS_m} in the time interval $(T,T^+)$, under suitable conditions on $\delta, \Lambda_\varrho,\Lambda_{\boldsymbol{u}}$.
\begin{theorem}[Synchronisation property \cite{feireisl2026data}]
    Let the solution $(\varrho,\boldsymbol{u})$ of \eqref{NS_rho}-\eqref{NS_m} be bounded on the time interval $(T^-,T^+)$, and satisfy $\norm{\varrho(T^-,\cdot)}_{W^{1,q}(\Omega)}<\infty, \varrho(T^-,\cdot)>0$ in $\overline{\Omega}$, \\$\norm{\boldsymbol{u}(T^-,\cdot)}_{W^{2(1-1/q),q}(\Omega)} < \infty$ with $q>\max \{12; 6\gamma/(5\gamma-6) \}$. Let $(\widehat{\varrho},\widehat{\boldsymbol{u}})$ be a dissipative weak solution of the synchronised system \eqref{ns_s_rho}-\eqref{ns_s_m}. Then there is a non-decreasing function $\Gamma:(0,\infty)\rightarrow [1,\infty)$ such that 
    \begin{equation*}
        \text{ess} \sup_{t\in[T,T^+]} \left[\int_{\Omega} E \left(\widehat{\varrho},\widehat{\boldsymbol{u}}\big|\varrho,\boldsymbol{u} \right)(t,\cdot) \dx{} + a \int_{\overline{\Omega}} \mathrm{d}\text{trace}[\mathcal{R}(t)] \right]<\varepsilon
    \end{equation*}
    whenever
    \begin{equation*}
        \left[\dfrac{1}{\Lambda_\varrho}+\exp(-\Lambda_\varrho T)\right]\Gamma(||\text{data}||)<\varepsilon, \quad         \Lambda_{\boldsymbol{u}}\geq \Gamma(||\text{data}||)\Lambda_\varrho,\quad
        \delta \Lambda_{\boldsymbol{u}} \Gamma(||\text{data}||) \leq 1.
    \end{equation*}
\end{theorem}
Here $E\left(\widehat{\varrho},\widehat{\boldsymbol{u}}\big|\varrho,\boldsymbol{u} \right)$ is the relative energy (or Bregman distance) that measures the distance between $(\widehat\varrho,\widehat{\boldsymbol{u}})$ and $(\varrho,\boldsymbol{u})$. $a$ is a positive constant and $\mathcal{R}(t)$ is the Reynolds stress, cf. \cite{feireisl2026data}. Furthermore, $||\text{data}||=D_0 + \overline{\varrho} + \overline{u} + \overline{f} + (T^+ - T^-)$, where $$D_0 = \inf_{t \in [T^-,0]} \left( \norm{\varrho(t,\cdot)}_{W^{1,q}(\Omega)} + \norm{\varrho^{-1}(t,\cdot)}_{L^{\infty}(\Omega)} + \norm{\boldsymbol{u}(t,\cdot)}_{W^{2(1-1/q),q}(\Omega)} \right) < \infty,$$$\overline{f} = \esssup_{(t,x) \in (T^-,T^+)\times \Omega} |\boldsymbol{f}(t,x)|$, $0\leq \varrho (t,x) \leq \overline{\varrho}$, $|\boldsymbol{u}(t,x)|\leq \overline{u}$ for $x \in \overline{\Omega}$ uniformly for $T^-<t<T^+$.

\section{Numerical scheme}\label{se:dg}
We describe a numerical method to approximate both the synchronised and the observed systems, given by \eqref{ns_s_rho}-\eqref{ns_s_m} and \eqref{NS_rho}-\eqref{NS_m}, respectively.

\subsection{Notation}
Let $\mathcal{T}_h$ be a shape-regular tessellation of the computational domain $\Omega\subset \mathbb{R}^d$, consisting of elements $\mathcal {K}$, such that $\Omega = \bigcup_{\mathcal{K}\in\mathcal{T}_h} \mathcal{K}$. 
The set of boundary faces of an element $\mathcal {K}\in\mathcal{T}_h$ is denoted by $\partial \mathcal{K}$. 
Let $\mathcal{E}_h$ denote the set of all mesh faces, which is decomposed as $\mathcal{E}_h = \mathcal{E}_h^{I} \cup \mathcal{E}_h^{B}$, where $\mathcal{E}_h^{I}$, $\mathcal{E}_h^{B}$ are the sets of interior and boundary faces, respectively. In the two-dimensional case,  $\mathcal {K}$ is rectangular for Cartesian meshes.

For an edge $\sigma\in \mathcal{E}_h$ shared by two neighbouring elements $\mathcal{K}_L$ and $\mathcal{K}_R$, let $\boldsymbol{n}_L$ and $\boldsymbol{n}_R$ denote the unit outward normals to $\sigma$ relative to $\mathcal{K}_L$ and $\mathcal{K}_R$, respectively, and $\boldsymbol{n}_L = -\boldsymbol{n}_R$. Furthermore, $h_{\mathcal{K}}$ and $h_\sigma$ denote the diameter of the element $\mathcal{K}$ and the face $\sigma$. 
For a function $\phi$ defined on an element $\mathcal{K}$ with outward unit normal $\boldsymbol{n}$, we introduce the following two one-sided traces, 
\begin{equation}\label{in_out}
    \phi^{in}({x}) := \lim _{\epsilon \rightarrow 0^+} \phi({x} - \epsilon\boldsymbol{n}), \
    \phi^{out}({x}) := \lim _{\epsilon \rightarrow 0^+} \phi({x} + \epsilon\boldsymbol{n}), \ \forall {x}\in \partial \mathcal{K}.
\end{equation} 
In particular, when considering a fixed face $\sigma$, we assign a unit normal vector $\boldsymbol{n}_{\sigma}$ with an arbitrary but fixed orientation. The traces in the definition \eqref{in_out} are then understood with respect to this orientation. Without loss of generality, $\boldsymbol{n}_{\sigma}$ is chosen to point rightward for vertical faces and upward for horizontal faces. 

For any face $\sigma\in \mathcal{E}_h$, the average and jump of $\phi$ are given by
\begin{equation*}
    \avg{\phi} = \frac{1}{2}(\phi^{in} + \phi^{out}),\quad
    \diff{\phi} = \phi^{out} -  \phi^{in}.
\end{equation*}
For $\sigma\in \mathcal{E}_h^{B}$, $\phi^{out}$ has to be prescribed according to the imposed boundary conditions. 

Further, $h_{\mathcal{K}}$ and
$h_\sigma$ denote the diameters of $\mathcal{K}$ and $\sigma$ respectively, and the maximal mesh size is given by $h= \max_{\mathcal{K} \in \mathcal{T}_h} h_{\mathcal{K}}$.
The finite-dimensional space is defined in the following way
\begin{equation}\label{fes_sca}
\mathcal{W}_h^k:= \left\{ w\in L^2(\Omega): w|_{\mathcal {K}}\in \mathcal{P}^k(\mathcal {K}), \forall \mathcal {K}\in \mathcal{T}_h \right\},
\end{equation}
where $\mathcal{P}^k(\mathcal {K})$ denotes the space of polynomials of degree at most $k\geq 0$ on cell $\mathcal{K}$, and
\begin{equation}\label{fes_sys}
    \begin{aligned}
        &{\mathcal{V}}_h^k:= \left\{ \boldsymbol v: \boldsymbol v = (v_1,\dots, v_{l})^T \in (L^2(\Omega))^{l} | \ v_i \in  \mathcal{W}_h^k, i = 1,\cdots, l  \right\}
    \end{aligned}
\end{equation}
is the piecewise polynomial finite element space of vectors, where $l=d+1$.
In DG methods, any unknown variable $u$ is projected into the finite element space $\mathcal{W}_h^k$ and its projection is denoted by $u_h$. 
The broken Sobolev norm is defined as follows
\begin{eqnarray}\|r_h\|_{W^{m,p}(\Omega)}
&:=& \left( \sum_{\mathcal{K}\in\mathcal{T}_h}\|r_h\|_{W^{m,p}(\mathcal{K})}^p \right)^{1/p} \text{ for } 1\le p<\infty, \\
\| r_h \|_{W^{m,\infty}(\Omega)}&:=& \max_{\mathcal{K}\in\mathcal{T}_h}\| r_h \|_{W^{m,\infty}(\mathcal{K})}.
\end{eqnarray}
The jump semi-norm is defined as follows
\begin{eqnarray}
\| r_h \|_{J^p(\Omega)}&:=&\left(\sum_{\sigma\in\mathcal{E}_h}h^{1-p}\,\|\diff{r_h} \|_{L^p(\sigma)}^p\right)^{1/p} \text{ for } 1\le p<\infty, \\
\| r_h \|_{J^{\infty}(\Omega)}&:=& \max_{\sigma \in \mathcal{E}_h}\  (h^{-1} \|\diff{r_h} \|_{L^{\infty}(\sigma)}). 
\end{eqnarray} 


\subsection{The spatial discretisation}
In what follows, we want to introduce a DG approximation of the synchronised system. To this end, we firstly rewrite the synchronised system \eqref{ns_s_rho}-\eqref{ns_s_m} in the vector form
\begin{equation}\label{NS}
    \partial_t \widehat{\boldsymbol{U}} + \divx{} {\boldsymbol{F}}(\widehat{\boldsymbol{U}})  = \divx{} \boldsymbol{B}(\widehat{\boldsymbol{U}}) + {R}(\widehat{\boldsymbol{U}},\widehat{\boldsymbol{f}}) +  N(\widehat{\boldsymbol{U}},\boldsymbol{U}),
\end{equation} 
with the conservative variable, flux term, viscous term, force term being, respectively, 
\begin{equation*}
    \widehat{\boldsymbol{U}} =  \left(\begin{array}{c}
        \widehat\varrho \\
        \widehat\varrho \widehat{\boldsymbol{u}}\\
        \end{array}\right), \ 
    {\boldsymbol{F}}(\widehat{\boldsymbol{U}})= \left(\begin{array}{c}
        \widehat\varrho \widehat{\boldsymbol{u}}\\
        \widehat\varrho \widehat{\boldsymbol{u}}\otimes \widehat{\boldsymbol{u}}+\widehat p\mathbb{I}\\
    \end{array}\right), \ 
    \boldsymbol{B} (\widehat{\boldsymbol{U}}) = \left(\begin{array}{c}
        0\\
        \mathbb{S}(\nabla_x{\widehat{\boldsymbol{u}}}) \\
        \end{array}\right), \
    {R}(\widehat{\boldsymbol{U}},\widehat{\boldsymbol{f}}) = \left(\begin{array}{c}
    0\\
    \widehat{\varrho} \widehat{\boldsymbol{f}} \\
    \end{array}\right),
\end{equation*} 
and the nudging term for \eqref{ns_s_rho}-\eqref{ns_s_m}
\begin{equation*} 
    N(\widehat{\boldsymbol{U}},\boldsymbol{U}) = 
    \left(\begin{array}{c}
        -\mathbbm{1}_{t\in[0,T]}\Lambda_{{\varrho}}(\widehat{\varrho} - {I}_{\delta}[\varrho])\\
        -\mathbbm{1}_{t\in[0,T]}\Lambda_{{\boldsymbol{u}}}(1+\widehat \varrho) (\widehat{\boldsymbol{u}} - {I}_{\delta}[\boldsymbol{u}])\\
        \end{array}\right).
\end{equation*}

The interpolation operator is defined by considering the coarse grid $\mathcal{T}_\delta$ of the computational domain $\Omega \subset \mathbb{R}^d$, consisting of elements $Q$, such that $\Omega = \bigcup_{Q\in \mathcal{T}_\delta} Q$. We have $0<h\ll\delta<1$, and for simplicity, we consider that cell interfaces in $\mathcal{T}_\delta$ coincide with the interfaces in $\mathcal{T}_h$. 
We define the operator $I_\delta$ on $Q\in \mathcal{T}_\delta$ as:
\begin{equation}
\label{Interpolation operator}
    I_\delta [\cdot]|_Q = \frac{1}{N_Q}\sum_{\mathcal{K} \in \mathcal{T}_h, \mathcal{K} \subseteq Q} \frac{\int_\mathcal{K} (\cdot)_{h} \dx{}}{|\mathcal{K}|},
\end{equation}
where $N_Q$ indicates the number of $\mathcal{K} \in \mathcal{T}_h$ contained within the cell $Q$.

To achieve an accurate and stable discretisation of the viscous term in the momentum equation, we adopt the Symmetric Interior Penalty Galerkin (SIPG) method \cite{Arnold2002}. It provides a consistent discretisation of the diffusion operator and preserves the symmetry of the discrete bilinear form, which facilitates the subsequent stability and consistency analysis.

The SIPG method is defined as follows:
find $\widehat{\boldsymbol{U}}_h\in {\mathcal{V}}_h^k $, such that for all test functions $\boldsymbol{\varphi} = (\Psi,\boldsymbol{\Phi})^T\in {\mathcal{V}}_h^k$, we have 
\begin{align}
    &\sumK{}(\partial_t\widehat{\boldsymbol{U}}_h,\boldsymbol{\varphi})_{\mathcal{K}} = 
    {\mathcal{F}}_h(\widehat{\boldsymbol{U}}_h,\boldsymbol{\varphi}) + 
    \mathcal{B}_h(\widehat{\boldsymbol{U}}_h,\boldsymbol{\varphi}) + 
    \mathcal{R}_h(\widehat{\boldsymbol{U}}_h,\widehat{\boldsymbol{f}},\boldsymbol{\varphi})+ 
    \mathcal{N}_h(\widehat{\boldsymbol{U}}_h,{\boldsymbol{U}},\boldsymbol{\varphi}), \label{scheme:DG}
\end{align} 
with
\begin{align*} 
    & (\partial_t\widehat{\boldsymbol{U}}_h,\boldsymbol{\varphi})_{\mathcal{K}} = \int_{\mathcal{K}}\partial_t\widehat{\boldsymbol{U}}_h \cdot \boldsymbol{\varphi} \dx{}, \\ 
    &{\mathcal{F}}_h(\widehat{\boldsymbol{U}}_h,\boldsymbol{\varphi}) = \sumK{}\int_{\mathcal{K}} \boldsymbol{F}(\widehat{\boldsymbol{U}}_h):\nabla_x\boldsymbol{\varphi} \dx{} - \sumK{} \int_{\partial\mathcal{K}} \widetilde{\boldsymbol{F}}\cdot \boldsymbol{\varphi} \ \ds{},\\
    &\mathcal{R}_h(\widehat{\boldsymbol{U}}_h,\widehat{\boldsymbol{f}},\boldsymbol{\varphi}) = \sumK{}\int_{\mathcal{K}}\boldsymbol{R}(\widehat{\boldsymbol{U}}_h,\widehat{\boldsymbol{f}})\cdot \boldsymbol{\varphi} \dx{},\\
    & \mathcal{N}_h(\widehat{\boldsymbol{U}}_h,{\boldsymbol{U}},\boldsymbol{\varphi})  = \sumK{} \int_{\mathcal{K}} \boldsymbol{N}(\widehat{\boldsymbol{U}}_h,{\boldsymbol{U}})\cdot \boldsymbol{\varphi} \dx{}.
\end{align*}
Here $``\cdot"$ is the Euclidean dot product, and $``:"$ is the Frobenius inner product. The second component of ${\mathcal{B}}_h$ is the SIPG approximation for the viscous term, which is defined as follows,
\begin{equation}\label{SIPG}
\begin{aligned}
    {\mathcal{B}}_h^{[2]}(\widehat{\boldsymbol{U}}_h,\boldsymbol{\varphi}) 
     =& 
    -\sumK{}\int_{\mathcal{K}} \mathbb{S}(\nabla_x{\widehat{\boldsymbol{u}}}): \nabla_x \boldsymbol{\Phi} \dx{} 
    - \sumintall{} \int_{\sigma}\avg{\mathbb{S}(\nabla_x{\widehat{\boldsymbol{u}}})\boldsymbol{n}}\cdot \diff{\boldsymbol{\Phi}} \ds{} \\
    &- \sumintall{} \int_{\sigma}\avg{\mathbb{S}(\nabla_x{\boldsymbol{\Phi}})\boldsymbol{n}}\cdot \diff{\widehat{\boldsymbol{u}}} \ds{} 
    - \sumintall{}\int_{\sigma} \dfrac{\eta}{h_{\sigma}}\diff{\widehat{\boldsymbol{u}}}\cdot \diff{\boldsymbol{\Phi}} \ds{}:=-B_h(\widehat{\boldsymbol{u}}_h,\boldsymbol{\Phi}).
\end{aligned}
\end{equation}
The second line of \eqref{SIPG} consists of two stabilisation terms: a symmetrising term associated with the fluxes arising from integration by parts, and a penalty term weakly enforcing continuity of the numerical solution across element interfaces. $\eta$ is the penalty parameter. Moreover, $\widetilde{\boldsymbol{F}} $ is the numerical flux
\begin{align} 
    &\widetilde{\boldsymbol{F}} = \boldsymbol{F}(\boldsymbol{U}^-,\boldsymbol{U}^+,\boldsymbol{n})  = \frac{1}{2}\left(\boldsymbol{F}(\boldsymbol{U}^-)\cdot \boldsymbol{n} + \boldsymbol{F}(\boldsymbol{U}^+)\cdot \boldsymbol{n} - \alpha(\boldsymbol{U}^+ - \boldsymbol{U}^-)\right),\label{LF_flux}
\end{align}
where $\alpha \in \mathbb{R}$ is a suitably chosen diffusion coefficient. A typical choice is to set $\alpha$ as the spectral radius of the Jacobian matrix $\frac{\partial\boldsymbol{F}}{\partial \boldsymbol{U}}\cdot\boldsymbol{n}$. In numerical experiments presented in Section \ref{se:ex}, the maximum is taken locally on each interface.

\subsection{The time discretisation}
Because nudging terms become stiff for large nudging parameters, and the viscous terms impose severe stability restrictions on the time step, we treat both terms implicitly, while the remaining terms are discretized explicitly. To this end, we rewrite the spatial discretisation as follows,
\begin{equation*}
    \begin{aligned}
        &\sumK{} \dfrac{\mathrm{d}}{\mathrm{d}t}(\widehat{\boldsymbol{U}}_h,\boldsymbol{\varphi})_{\mathcal{K}} := 
         \text{RHS}^{E}(\widehat{\boldsymbol{U}}_h,\widehat{\boldsymbol{f}},\boldsymbol{\varphi})+ \text{RHS}^{I}(\widehat{\boldsymbol{U}}_h,{\boldsymbol{U}},\boldsymbol{\varphi}), 
    \end{aligned}
\end{equation*}
where $\text{RHS}^{E}$, $\text{RHS}^{I}$ denote the explicit and implicit parts of the scheme, respectively,
\begin{align*}
   &\text{RHS}^{E}(\widehat{\boldsymbol{U}}_h,\widehat{\boldsymbol{f}},\boldsymbol{\varphi}) =  {\mathcal{F}}_h(\widehat{\boldsymbol{U}}_h,\boldsymbol{\varphi}) + \mathcal{R}_h(\widehat{\boldsymbol{U}}_h,\widehat{\boldsymbol{f}},\boldsymbol{\varphi}),\\
   & \text{RHS}^{I}(\widehat{\boldsymbol{U}}_h,{\boldsymbol{U}},\boldsymbol{\varphi}) =  \mathcal{B}_h(\widehat{\boldsymbol{U}}_h,\boldsymbol{\varphi})+\mathcal{N}_h(\widehat{\boldsymbol{U}}_h,{\boldsymbol{U}},\boldsymbol{\varphi}).
\end{align*} 
High-order implicit-explicit Runge-Kutta (IMEX-RK) methods \cite{pareschi2000implicit} are widely used with implicit treatments for stiff parts and explicit treatments for non-stiff parts. 
To obtain high-order accuracy in time, we adopt an $s$-stage IMEX-RK method, which can be represented by the following double Butcher tableau:
\begin{equation*}
    \begin{array}{c|c}
        \tilde c & \tilde A \\[4pt]
        \hline\\[-6pt]
         & \tilde b^T
        \end{array}
    \quad\quad
    \begin{array}{c|c}
         c & A \\[4pt]
        \hline\\[-6pt]
         & b^T
        \end{array}
\end{equation*} 
where the matrix $\tilde A = (\tilde a_{ij})_{s\times s}$ is lower triangular with a zero diagonal and the matrix  $ A = (a_{ij})_{s\times s}$  is lower triangular with a non-zero diagonal, corresponding to the explicit and implicit parts of the scheme, respectively. The coefficients $\tilde c$ and $c$ satisfy the assumptions 
\begin{equation*}
    \tilde c_i = \sum_{j=1}^{i-1} \tilde a_{ij}, \  c_i = \sum_{j=1}^{i}  a_{ij},
\end{equation*}
$\tilde b$ and $b$ are $s\times1$ vectors which give quadrature weights that combine the stages. 

An $s$-stage IMEX-RK method can be written as follows. Given $\widehat{\boldsymbol{U}}_h^n\in {\mathcal{V}}_h^k$ approximating the solution $\widehat{\boldsymbol{U}}$ at time $t_n$, we look for $\widehat{\boldsymbol{U}}_h^{n+1}\in {\mathcal{V}}_h^k$, such that for all $\boldsymbol{\varphi}\in {\mathcal{V}}_h^k$, we have 
\begin{equation*}
    \sumK{}(\widehat{\boldsymbol{U}}_h^{n+1},\boldsymbol{\varphi})_{\mathcal{K}} = \sumK{}(\widehat{\boldsymbol{U}}_h^{n},\boldsymbol{\varphi})_{\mathcal{K}} 
    + \Delta t\sum_{i=1}^{s}\tilde{b}_{i}\text{RHS}^{E}(\widehat{\boldsymbol{U}}_h^{n,i},\widehat{\boldsymbol{f}},\boldsymbol{\varphi})
    + \Delta t \sum_{i=1}^{s}b_{i} \text{RHS}^{I}(\widehat{\boldsymbol{U}}_h^{n,i},{\boldsymbol{U}}^{n,i},\boldsymbol{\varphi}).
\end{equation*}
Here the approximations at the internal stages of the RK step $\widehat{\boldsymbol{U}}_h^{n,i}\in {\mathcal{V}}_h^k$ with $i=1,\cdots,s$, satisfy
\begin{align*}
    \sumK{}(\widehat{\boldsymbol{U}}_h^{n,i},\boldsymbol{\varphi})_{\mathcal{K}} &= \sumK{}(\widehat{\boldsymbol{U}}_h^{n},\boldsymbol{\varphi})_{\mathcal{K}} 
    + \Delta t\sum_{j=1}^{i-1}\tilde{a}_{ij}\text{RHS}^{E}(\widehat{\boldsymbol{U}}_h^{n,j},\widehat{\boldsymbol{f}},\boldsymbol{\varphi})
    + \Delta t \sum_{j=1}^{i}a_{ij} \text{RHS}^{I}(\widehat{\boldsymbol{U}}_h^{n,j},{\boldsymbol{U}}^{n,j},\boldsymbol{\varphi}). 
\end{align*}

\section{Numerical analysis}\label{se:es}
In this section, we perform rigorous analysis for the semi-discrete DG scheme \eqref{scheme:DG}. In particular, we are interested in proving that \eqref{scheme:DG} gives a reliable approximation of \eqref{NS_rho}-\eqref{NS_m} on the time interval $(T,T^+)$. In this regard, we first present the conditional regularity result for the global-in-time existence of a strong solution $(\varrho,\boldsymbol{u})$ of the observed system \eqref{NS_rho}-\eqref{NS_m}, before discussing the main lemmas concerning the synchronisation property.  

\begin{proposition}[Conditional regularity]
\label{Prop: Cond Reg}
Let $d=2,3$ and $k>0$. Moreover, let $K$ be the smallest integer such that $K>k+3+d/2$ and $K\ge6$. Let $(\varrho,\boldsymbol{u})$ be a weak solution of \eqref{NS_rho}--\eqref{NS_m} on $\Omega=\mathbb T^d$ satisfying
\begin{equation}
\label{CR-bdd}
    0\le \varrho \le \overline\varrho, \qquad |\boldsymbol{u}|\le \overline u \qquad \text{a.e. on } [T^-,T^+] \times \Omega,
\end{equation}
originating from initial data $(\varrho_0,\boldsymbol{u}_0)$ such that
\begin{equation}
    \varrho_0 \in W^{K,2}(\Omega), \quad \varrho_0>0 \ \text{in } \Omega, \qquad
\boldsymbol{u}_0 \in W^{K,2}(\Omega;\mathbb R^d),
\end{equation}
and $\boldsymbol{f} \in C\big([T^-,T^+];W^{K,2}(\Omega;\mathbb R^d)\big)$. Then $(\varrho,\boldsymbol{u})$ is a strong solution on $[T^-,T^+]\times\Omega$, $\varrho$ is bounded away from $0$ on $[T^-,T^+]\times\Omega$, and
\begin{equation}
\label{cond reg 1}
\varrho \in W^{1,\infty}\big((T^-,T^+);W^{k+1,\infty}(\Omega)\big), \qquad
\boldsymbol{u} \in W^{1,\infty}\big((T^-,T^+);W^{k+1,\infty}(\Omega;\mathbb R^d)\big),
\end{equation}
with
\begin{equation}
\label{cond reg 2}
\|\varrho\|_{W^{1,\infty}((T^-,T^+);W^{k+1,\infty}(\Omega))} + \|\boldsymbol{u}\|_{W^{1,\infty}((T^-,T^+);W^{k+1,\infty}(\Omega;\mathbb{R}^d))} \;\le\; D,
\end{equation}
where $D$ is a constant depending on data, $D=D\big(T^+-T^-,\overline\varrho,\overline u,\|(\varrho_0,\boldsymbol{u}_0)\|_{W^{K,2}},\min_{\Omega}\varrho_0,\allowbreak\|\boldsymbol{f}\|_{C([T^-,T^+];W^{K,2})}\big)$.    
\end{proposition}
\begin{proof}
Since $K\ge6$, Proposition 1.1 of Feireisl, Luk\'a\v{c}ov\'a-Medvid'ov\'a and She \cite{FeiLukShe2023} gives, for $\varrho_0,\boldsymbol u_0\in W^{K,2}(\Omega)$, a classical solution with $\varrho,\boldsymbol u\in C([T^-,T^+];W^{K,2}(\Omega))$ and $\varrho$ bounded away from $0$ uniformly on $[T^-,T^+]\times\Omega$. The forcing term $\varrho\boldsymbol f$ enters only additively and is handled by the standard inhomogeneous Gronwall argument, without affecting the threshold $K\ge6$; thus
\begin{equation}
\label{eq:step1}
\varrho,\boldsymbol{u}\in C\big([T^-,T^+];W^{K,2}(\Omega)\big),\qquad
\sup_{t\in[T^-,T^+]}\big(\|\varrho(t)\|_{W^{K,2}}+\|\boldsymbol{u}(t)\|_{W^{K,2}}\big)\le D_1
\end{equation}
with $D_1=D_1\big(T^+-T^-,\overline\varrho,\overline u,\|(\varrho_0,\boldsymbol{u}_0)\|_{W^{K,2}},\min_{\Omega}\varrho_0,\|\boldsymbol{f}\|_{C([T^-,T^+];W^{K,2})}\big)$. By the Sobolev embedding theorem \cite{Sobolev1938,Morrey1938}, $K>k+3+d/2$ gives $W^{K,2}(\Omega)\hookrightarrow W^{k+3,\infty}(\Omega)$, hence
\begin{equation}
\label{eq:step2}
\varrho,\boldsymbol{u}\in C\big([T^-,T^+];W^{k+3,\infty}(\Omega)\big)\subset L^\infty(T^-,T^+;W^{k+1,\infty}(\Omega)).
\end{equation}
Finally, applying up to $k+1$ spatial derivatives to $\partial_t\varrho=-\operatorname{div}(\varrho\boldsymbol u)$ and to
$\partial_t\boldsymbol{u}=-(\boldsymbol{u}\cdot\nabla)\boldsymbol{u}-\frac1\varrho\nabla p(\varrho)+\frac1\varrho\operatorname{div}\mathbb{S}(\nabla_x\boldsymbol{u})+\boldsymbol{f}$, and expanding each product and composition by the Leibniz and chain rules, shows every resulting term is controlled by \eqref{eq:step2}: the advective and pressure terms need $k+2$ derivatives of $\varrho,\boldsymbol u$, the second-order viscous term needs $\boldsymbol u\in W^{k+3,\infty}$, and the forcing term needs only $\boldsymbol f\in W^{k+1,\infty}$, given by the same embedding at no extra cost in $K$. This gives $\partial_t\varrho,\partial_t\boldsymbol u\in L^\infty(T^-,T^+;W^{k+1,\infty}(\Omega))$ and completes the proof.
\end{proof}

\begin{lemma}[Averaging property of $I_\delta$]
\label{lem:averaging}
Let $(\varrho,\boldsymbol u)$ satisfy $\varrho,\boldsymbol u\in
W^{1,\infty}\big((T^-,T^+);W^{k+1,\infty}(\Omega)\big)$, and let $I_\delta$
be defined by \eqref{Interpolation operator}. Then
\begin{equation*}
\|I_\delta[\varrho]-\varrho\|_{L^\infty((T^-,T^+)\times\Omega)}\le C\delta\,\|\varrho\|_{W^{1,\infty}((T^-,T^+);W^{1,\infty}(\Omega))},
\end{equation*}
\begin{equation*}
\|I_\delta[\boldsymbol u]-\boldsymbol u\|_{L^\infty((T^-,T^+)\times\Omega;\mathbb R^d)}\le C\delta\,\|\boldsymbol u\|_{W^{1,\infty}((T^-,T^+);W^{1,\infty}(\Omega;\mathbb R^d))},
\end{equation*}
where $C$ depends only on $d$.
\end{lemma}
\begin{proof}
For $x\in Q\in\mathcal{T}_\delta$, $I_\delta[\varrho](x)-\varrho(x)$ is the average over $\mathcal{K}\subseteq Q$ of $\frac{1}{|\mathcal{K}|}\int_{\mathcal{K}}(\varrho(y)-\varrho(x))\dx{y}$, and each of these is bounded by $\norm{\nabla_x\varrho}_{L^\infty(\Omega)}\operatorname{diam}Q\le C\delta\norm{\nabla_x\varrho}_{L^\infty(\Omega)}$. The same argument applies to $\boldsymbol{u}$.
\end{proof}

Now, we present the main lemmas concerning the semi-discrete DG scheme \eqref{scheme:DG} of the synchronised system to rigorously show the synchronisation property.  

The total energy for DG scheme \eqref{scheme:DG} is given by $\frac{1}{2} \widehat{\varrho}_h \modL{\widehat{\boldsymbol{u}}_h}^2 + P(\widehat{\varrho}_h)$ where $P(\widehat{\varrho}_h) = \frac{p(\widehat{\varrho}_h)}{\gamma - 1} =  \frac{\kappa}{\gamma - 1} \widehat{\varrho}_h^\gamma$. In what follows, we prove that DG scheme \eqref{scheme:DG} is energy-stable for suitably chosen numerical diffusion coefficient $\alpha$.
In the analysis, we consider $\widehat{\varrho}_h\in\mathcal{W}_h^k$ and $\widehat{\boldsymbol{u}}_h\in(\mathcal{W}_h^k)^d$. 

\begin{lemma}[Energy inequality]
\label{lem: energy ineq}
    DG scheme \eqref{scheme:DG} satisfies the following energy inequality for a suitably chosen numerical diffusion parameter $\alpha \in \mathbb{R}$, cf. condition \eqref{energy cond}.
    \begin{multline}
    \label{Syn energy_main - nudge}
    \left[ \int_{\Omega} \left( \frac{1}{2} \widehat{\varrho}_h \modL{\widehat{\boldsymbol{u}}_h}^2 + P(\widehat{\varrho}_h) \right) \dx{} \right]_{t=0}^{t=\tau} + \int_0^{\tau} B_h(\widehat{\boldsymbol{u}}_h,\widehat{\boldsymbol{u}}_h) \dt{} 
    +  \int_0^{\tau} \mathbbm{1}_{t \in [0,T]} \int_\Omega \left( \frac{\Lambda_\varrho I_\delta[\varrho]}{2} + \Lambda_{\boldsymbol{u}}  \right) |\widehat{\boldsymbol{u}}_h|^2 \dx{} \dt{} \\ 
    \leq - \int_0^\tau \mathbbm{1}_{t \in [0,T]} \int_\Omega   \left(\Lambda_{\boldsymbol{u}} - \frac{\Lambda_\varrho}{2}\right) \widehat{\varrho}_h |\widehat{\boldsymbol{u}}_h|^2 \dx{} \dt{} 
     - \Lambda_\varrho \int_0^{\tau} \mathbbm{1}_{t \in [0,T]} \int_\Omega (P(\widehat{\varrho}_h) - P(I_\delta[\varrho])) \dx{} \dt{}
    \\
      + \Lambda_{\boldsymbol{u}} \int_{0}^{\tau} \mathbbm{1}_{t \in [0,T]} \int_{\Omega} (1+\widehat{\varrho}_h) I_{\delta}[\boldsymbol{u}] \cdot \widehat{\boldsymbol{u}}_h  \dx{} \dt{} + \int_{0}^{\tau} \int_{\Omega} \widehat{\varrho}_h \widehat{\boldsymbol{u}}_h \cdot \widehat{\boldsymbol{f}}_h \dx{} \dt{},
\end{multline}
where $B_h(\widehat{\boldsymbol{u}}_h,\widehat{\boldsymbol{u}}_h)$ is defined in \eqref{SIPG}.
\end{lemma}
\begin{proof}
    See \Cref{Proof_lem: energy ineq}. 
\end{proof}

The viscous operator $B_h$ is coercive as the following lemma shows. 
\begin{lemma}[Discrete coercivity property of $B_h$]
\label{lem: disc coerc}
Let $\lambda>0$ and let the penalty parameter $\eta$ be sufficiently large. Let $\widehat{\boldsymbol{u}}_h\in{\mathcal{V}}_h^k$,
$\boldsymbol{u}\in W^{k+1,\infty}(\Omega;\mathbb{R}^d)$ and $\boldsymbol{w}=\widehat{\boldsymbol{u}}_h-\boldsymbol{u}$. Then
\begin{equation}\label{coercivity w}
    B_h(\boldsymbol{w},\boldsymbol{w}) \ge K\left(\norm{\nabla_x\boldsymbol{w}}_{L^2(\Omega)}^2+\norm{\boldsymbol{w}}_{J^2(\Omega)}^2\right) - C_B\,h^{2k}\norm{\boldsymbol{u}}_{W^{k+1,\infty}(\Omega)}^2 
\end{equation}
with $K(\mu,\lambda,d),C_B>0$ independent of $h$. Furthermore, 
 \begin{equation}
 \label{coercivity u_h}
        B_h(\widehat{\boldsymbol{u}}_h,\widehat{\boldsymbol{u}}_h) \geq K(\mu,\lambda,d) \left( \norm{\nabla_x \widehat{\boldsymbol{u}}_h}_{L^2(\Omega)}^2 + \norm{\widehat{\boldsymbol{u}}_h}_{J^2(\Omega)}^2 \right).
    \end{equation}
\end{lemma}
\begin{proof}
    See \Cref{Proof_lem: disc coerc}. 
\end{proof}

Throughout the paper, we assume that a synchronised solution remains positive. 
\begin{hypothesis}[Positivity of density]
\label{Hyp: Positivity of density}
    $\widehat{\varrho}_h(t)$ is positive, that is, $\widehat{\varrho}_h(t) > 0$ for $t \in [0,T^+]$.
\end{hypothesis}

We observe that mass is not conserved due to the nudging term in the mass balance equation. That is, $\norm{\widehat{\varrho}_h(t)}_{L^1(\Omega)}\neq\norm{\widehat{\varrho}_h^0}_{L^1(\Omega)}$. \\
Taking the test function $ \Psi = 1$ in \eqref{scheme:DG} and integrating in time, we have for any $\tau\in[0,T]$
\begin{eqnarray*}
    \norm{\widehat{\varrho}_h(\tau)}_{L^1(\Omega)} &=& \norm{\widehat{\varrho}_h^0}_{L^1(\Omega)} - \Lambda_\varrho \int_0^\tau \mathbbm{1}_{t \in [0,T]} \int_\Omega (\widehat{\varrho}_h- I_{\delta}[\varrho])  \dx{} \dt{}, \\
    &\leq& \norm{\widehat{\varrho}_h^0}_{L^1(\Omega)}  + \Lambda_\varrho \norm{\varrho}_{L^1(0,T;L^1(\Omega))} \quad \text{(by considering } \widehat{\varrho}_h>0 \text{ pointwise)}, \\
    &=& C(\Lambda_\varrho,\norm{\widehat{\varrho}_h^0}_{L^1(\Omega)},\norm{\varrho^0}_{L^1(\Omega)},T).
\end{eqnarray*}

Applying the discrete energy inequality in \eqref{Syn energy_main - nudge}, we derive a priori estimates.
\begin{lemma}[A priori estimates]
\label{lem: a priori estimates}
    Let Hypothesis~\ref{Hyp: Positivity of density} hold. Let $\lambda>0$, the penalty parameter $\eta$ be sufficiently large, and the numerical diffusion parameter $\alpha \in \mathbb{R}$ be suitably chosen, cf. condition \eqref{energy cond}. Then the numerical solution $(\widehat{\varrho}_h,\widehat{\boldsymbol{u}}_h)$ of the DG scheme \eqref{scheme:DG} satisfies the following estimates:
    \begin{gather}
    \label{Syn A priori estimates - nudge2}
    \norm{\widehat{\varrho}_h |\widehat{\boldsymbol{u}}_h|^2}_{L^{\infty}L^1} \leq C, \norm{\widehat{\varrho}_h}_{L^{\infty}L^{\gamma}} \leq C , \norm{\widehat{\varrho}_h \widehat{\boldsymbol{u}}_h}_{L^{\infty}L^{\frac{2\gamma}{\gamma+1}}} \leq C \\ 
    \norm{\nabla_x \widehat{\boldsymbol{u}}_h}_{L^2 L^2} \leq C, \norm{\widehat{\boldsymbol{u}}_h}_{L^2J^2} \leq C. 
    \end{gather}
    Here, $C$ is a generic constant depending on $\frac{1}{\mu},  \norm{\widehat{\boldsymbol{f}}}_{L^{\infty}(\Omega)}, \Lambda_\varrho, \norm{\varrho}_{L^\gamma(\Omega)}$, $\Lambda_{\boldsymbol{u}}$, $\norm{\boldsymbol{u}}_{L^\infty(\Omega)}$,$\norm{\widehat{\varrho}_h^0}_{L^1(\Omega)}$, $\norm{\varrho^0}_{L^1(\Omega)}$, the initial energy $\int_\Omega \left( \frac{1}{2} \widehat{\varrho}_h^0 |\widehat{\boldsymbol{u}}_h^0|^2 + P(\widehat{\varrho}_h^0) \right) \dx{}$, $T,|\Omega|, d, k,$ and the mesh regularity parameter.
\end{lemma}
\begin{proof}
    See \Cref{Proof_lem: a priori estimates}. 
\end{proof}

We proceed by showing consistency of a DG numerical solution \eqref{scheme:DG} for the synchronised system \eqref{ns_s_rho}-\eqref{ns_s_m}. 
\begin{lemma}[Consistency]
\label{lem: Consistency}
Let Hypothesis~\ref{Hyp: Positivity of density} hold. Let $\lambda>0$, the penalty parameter $\eta$ be sufficiently large, and the numerical diffusion parameter $\alpha \in \mathbb{R}$ be suitably chosen, cf. condition \eqref{energy cond} and let $\alpha$ be uniformly bounded, i.e., $\alpha \lesssim \overline{\alpha}$. Then the numerical solutions $(\widehat \varrho_h,\widehat {\boldsymbol{u}}_h)$ obtained by DG scheme \eqref{scheme:DG} satisfy 
    \begin{multline}
    \label{Syn cons-mass - nudge2}
    \left[\int_{\Omega} \widehat{\varrho}_h \Psi \dx{} \right]_{t=0}^{\tau}  = \int_{0}^{\tau}  \int_{\Omega} \widehat{\varrho}_h \partial_t  \Psi \dx{} \dt{} + \int_0^{\tau}  \int_{\Omega} (\widehat{\varrho}_h\widehat{\boldsymbol{u}}_h ) \cdot \nabla_x \Psi \ d\boldsymbol{x} \dt{}  \\
    - \Lambda_\varrho\int_0^\tau \mathbbm{1}_{t \in [0,T]} \int_\Omega  (\widehat{\varrho}_h- I_{\delta}[\varrho]) \Psi \dx{} \dt{} + e_{\widehat{\varrho}} (\tau,|\Omega|,\Lambda_\varrho, h, \Psi)
    \end{multline}
    \begin{multline}
    \label{Syn cons-mom - nudge2}
    \left[\int_{\Omega} \widehat{\varrho}_h \widehat{\boldsymbol{u}}_h \cdot \boldsymbol{\Phi} \dx{} \right]_{t=0}^{\tau} = \int_{0}^{\tau} \int_{\Omega} \widehat{\varrho}_h \widehat{\boldsymbol{u}}_h \cdot  \partial_t  \boldsymbol{\Phi} \dx{} \dt{} + \int_0^{\tau}  \int_{\Omega} (\widehat{\varrho}_h\widehat{\boldsymbol{u}}_h \otimes \widehat{\boldsymbol{u}}_h ) : \nabla_x \boldsymbol{\Phi} \dx{} \dt{}  \\
      + \int_0^{\tau} \int_{\Omega} (\widehat{\varrho}_h\widehat{\boldsymbol{f}}_h ) \cdot  \boldsymbol{\Phi} \dx{} \dt{} + \int_0^{\tau} \int_{\Omega} p(\widehat{\varrho}_h) \divx{} \boldsymbol{\Phi} \dx{} \dt{} 
      -  \int_0^{\tau}  \int_{\Omega} \mathbb{S} (\nabla_x \widehat{\boldsymbol{u}}_h) : \nabla_x \boldsymbol{\Phi}  \dx{}\dt{} \\ + \int_0^{\tau} \sumK{} \int_{\partial \mathcal{K}}   \widehat{\boldsymbol{u}}_h \cdot\mathbb{S} (\nabla_x \boldsymbol{\Phi}) \cdot \boldsymbol{n} \ds{} \dt{}  
      - \Lambda_{\boldsymbol{u}} \int_{0}^{\tau} \mathbbm{1}_{t \in [0,T]} \int_{\Omega} (1+\widehat{\varrho}_h) (\widehat{\boldsymbol{u}}_h- I_{\delta}[\boldsymbol{u}]) \cdot \boldsymbol{\Phi}  \dx{} \dt{} \\ + e_{\widehat{\boldsymbol{m}}}  (\tau,|\Omega|, \Lambda_{\boldsymbol{u}}, h, \boldsymbol{\Phi}) 
\end{multline}
for $(\Psi,\boldsymbol{\Phi}) \in W^{1,\infty}([0,\tau];W^{k+1,\infty}(\Omega;\mathbb{R}^{d+1}))$ with the consistency errors,
\begin{gather}
e_{\widehat{\varrho}} (\tau,|\Omega|,\Lambda_\varrho, h,\Psi) = C(\tau,|\Omega|,\Lambda_\varrho, \norm{\Psi}_{W^{1,\infty}W^{k+1,\infty}}) h^k, \\
e_{\widehat{\boldsymbol{m}}}  (\tau,|\Omega|,\Lambda_{\boldsymbol{u}}, h, \boldsymbol{\Phi}) = C( \tau,|\Omega|,\Lambda_{\boldsymbol{u}},\norm{\boldsymbol{\Phi}}_{W^{1,\infty}W^{k+1,\infty}})h^{k}. 
\end{gather}
\end{lemma}
\begin{proof}
    See \Cref{Proof_lem: Consistency}. 
\end{proof}

In order to rigorously analyse the error between a numerical solution $(\widehat{\varrho}_h,\widehat{\boldsymbol{u}}_h)$ of DG scheme \eqref{scheme:DG} for the synchronised system \eqref{ns_s_rho}-\eqref{ns_s_m} and an exact strong solution $(\varrho,\boldsymbol{u})$ of the observed system \eqref{NS_rho}-\eqref{NS_m}, we introduce a suitable distance. 
\begin{definition}[Relative energy]
    \begin{equation}
        E(\widehat{\varrho}_h,\widehat{\boldsymbol{u}}_h|\varrho,\boldsymbol{u}) := \frac{1}{2} \widehat{\varrho}_h\lvert\widehat{\boldsymbol{u}}_h - \boldsymbol{u}\rvert^2 + P(\widehat{\varrho}_h) - P(\varrho) - P^\prime(\varrho)(\widehat{\varrho}_h - \varrho)
    \end{equation}
\end{definition}
The above relative energy, which is the remainder in the first-order Taylor expansion of the (convex) total energy in the variables $(\varrho,\varrho\boldsymbol{u})$, is non-negative; that is, $E(\widehat{\varrho}_h,\widehat{\boldsymbol{u}}_h|\varrho,\boldsymbol{u}) \geq 0$. Furthermore $E(\widehat{\varrho}_h,\widehat{\boldsymbol{u}}_h|\varrho,\boldsymbol{u})=0$ if and only if $\widehat{\varrho}_h=\varrho,\widehat{\boldsymbol{u}}_h=\boldsymbol{u}$.  

We can now prove the main theoretical result. 

\begin{theorem}[Synchronisation property]
\label{thm: sync prop}
    Let $\varrho \in W^{1,\infty}\big((T^-,T^+);W^{k+1,\infty}(\Omega)\big), \boldsymbol{u} \in W^{1,\infty}\allowbreak \big( (T^-,T^+);W^{k+1,\infty}(\Omega;\mathbb R^d)\big)$ be the exact regular solution of Navier-Stokes equations \eqref{NS_rho}-\eqref{NS_m} such that \eqref{cond reg 2} holds. Let $\lambda>0$ and $(\widehat{\varrho}_h,\widehat{\boldsymbol{u}}_h)$ be the numerical solution corresponding to DG scheme \eqref{scheme:DG}. Assume that the penalty parameter $\eta$ is sufficiently large, and the numerical diffusion parameter $\alpha \in \mathbb{R}$ is suitably chosen, $\alpha \lesssim \overline{\alpha}$ and condition \eqref{energy cond} holds. Let \begin{equation} \label{cond nudging}
        \Lambda_{\boldsymbol{u}} > (\Lambda_\varrho + \Lambda_\varrho^2) \max\{ 1, \norm{\varrho}_{L^\infty ((0,T)\times \Omega)}, \norm{\boldsymbol{u}}_{L^\infty ((0,T)\times\Omega)} \}
    \end{equation}
    for a given $\Lambda_\varrho$. Then for $\tau \leq T$,
\begin{equation}
\label{Thm: Sync prop 1}
    \int_{\Omega}E(\widehat{\varrho}_h,\widehat{\boldsymbol{u}}_h|\varrho,\boldsymbol{u}) \dx{} (t=\tau) \lesssim \mathrm{e}^{-(\Lambda_\varrho - C)\tau} \int_{\Omega}E(\widehat{\varrho}_h,\widehat{\boldsymbol{u}}_h|\varrho,\boldsymbol{u}) \dx{} (t=0) + \frac{h^k + \delta^2\Lambda_\varrho + \delta^2 \Lambda_{\boldsymbol{u}}}{\Lambda_\varrho - C},
\end{equation}
and for $\tau > T$,
\begin{multline}
\label{Thm: Sync prop 2}
    \int_{\Omega}E(\widehat{\varrho}_h,\widehat{\boldsymbol{u}}_h|\varrho,\boldsymbol{u}) \dx{} (t=\tau) \lesssim \left[ h^k + \int_{\Omega}E(\widehat{\varrho}_h,\widehat{\boldsymbol{u}}_h|\varrho,\boldsymbol{u}) \dx{} (t=T) \right] \mathrm{e}^{C(\tau-T)} \\
    \lesssim \left[ h^k + \mathrm{e}^{-(\Lambda_\varrho - C)T} \int_{\Omega}E(\widehat{\varrho}_h,\widehat{\boldsymbol{u}}_h|\varrho,\boldsymbol{u}) \dx{} (t=0) + \frac{h^k + \delta^2\Lambda_\varrho + \delta^2 \Lambda_{\boldsymbol{u}}}{\Lambda_\varrho - C} \right] \mathrm{e}^{C(\tau-T)},
\end{multline}
where $\Lambda_\varrho > C$.
Here $C=C(\delta, \gamma, \norm{\boldsymbol{f}}_{L^{\infty}((0,\tau)\times \Omega)},D)$, and $D=D\big(T^+-T^-,\overline\varrho, \overline u, \|(\varrho_0,\boldsymbol{u}_0)\|_{W^{K,2}}, \allowbreak \min_{\Omega}\varrho_0,\|\boldsymbol{f}\|_{C([T^-,T^+];W^{K,2})}\big)$, cf. \eqref{cond reg 2}.  
\end{theorem}
\begin{proof}
    By taking $\boldsymbol{\Phi} = \boldsymbol{u}$ in \eqref{Syn cons-mom - nudge2} and $\Psi = \frac{1}{2}|\boldsymbol{u}|^2 - P'(\varrho)$ in \eqref{Syn cons-mass - nudge2}, and performing a tedious but straightforward manipulation by using the fact that $(\varrho,\boldsymbol{u})$ is a strong solution of \eqref{NS_rho}-\eqref{NS_m}, we obtain the following inequality:
    \begin{multline}
    \label{proof_re_ineq1}
\left[\int_{\Omega}E(\widehat{\varrho}_h,\widehat{\boldsymbol{u}}_h|\varrho,\boldsymbol{u}) \dx{}\right]_{t=0}^{\tau} + \int_0^{\tau}B_h(\widehat{\boldsymbol{u}}_h - \boldsymbol{u},\widehat{\boldsymbol{u}}
    _h - \boldsymbol{u})  \dt{} \\ + \int_0^\tau \mathbbm{1}_{t \in [0,T]} \int_\Omega \Lambda_{\boldsymbol{u}} (1+\widehat{\varrho}_h) (\widehat{\boldsymbol{u}}_h - I_\delta[\boldsymbol{u}]) \cdot (\widehat{\boldsymbol{u}}_h-\boldsymbol{u}) \dx{} \dt{}  \\
    + \int_0^\tau \mathbbm{1}_{t \in [0,T]} \int_\Omega \Lambda_\varrho \left( P(\widehat{\varrho}_h) - P'(\varrho)(\widehat{\varrho}_h - I_\delta[\varrho]) - P(I_\delta[\varrho]) \right) \dx{} \dt{}
    \leq  e_{\widehat{S}} + \sum_{i=1}^4 R_i^E \\
    + \int_0^\tau \mathbbm{1}_{t \in [0,T]} \int_\Omega \frac{\Lambda_\varrho}{2} (I_\delta[\varrho]-\widehat{\varrho}_h) (\boldsymbol{u}+\widehat{\boldsymbol{u}}_h) \cdot (\boldsymbol{u} -\widehat{\boldsymbol{u}}_h) \dx{} \dt{},
\end{multline}
where $$e_{\widehat{S}} := e_{\widehat{S}} (e_{\widehat{\varrho}} (T,|\Omega|,\Lambda_\varrho, h,\frac{1}{2}|\boldsymbol{u}|^2 - P'(\varrho)), e_{\widehat{\boldsymbol{m}}}  (T,|\Omega|,\Lambda_{\boldsymbol{u}}, h, \boldsymbol{u})) \lesssim h^k.$$ 
The integrals $R_i^E$ are given by
\begin{eqnarray}
    R_1^E &=& \int_0^{\tau} \int_{\Omega} (\widehat{\varrho}_h-\varrho) (\boldsymbol{u}-\widehat{\boldsymbol{u}}_h) \cdot \left(\partial_t \boldsymbol{u}+\boldsymbol{u}\cdot\nabla_x \boldsymbol{u} + \frac{\nabla_x p(\varrho)}{\varrho}\right) \dx{} \dt{} \\
    &=& \int_0^{\tau} \int_{\Omega} (\widehat{\varrho}_h-\varrho) (\boldsymbol{u}-\widehat{\boldsymbol{u}}_h) \cdot \left(\frac{\nabla_x \cdot \mathbb{S}(\nabla_x \boldsymbol{u})}{\varrho} + \boldsymbol{f} \right) \dx{} \dt{},\\
    R_2^E &=& -  \int_0^{\tau} \int_{\Omega} \widehat{\varrho}_h (\widehat{\boldsymbol{u}}_h - \boldsymbol{u}) \otimes (\widehat{\boldsymbol{u}}_h - \boldsymbol{u})  : \nabla_x \boldsymbol{u} \dx{} \dt{}, \\ 
    R_3^E &=&  - \int_0^{\tau} \int_{\Omega} \left( \widehat{p}_h - p'(\varrho)(\widehat{\varrho}_h-\varrho)-p(\varrho) \right) \nabla_x \cdot \boldsymbol{u} \dx{} \dt{}, \\
    R_4^E &=& - \int_0^{\tau} \int_{\Omega} (\widehat{\varrho}_h \widehat{\boldsymbol{f}}_h - \varrho \boldsymbol{f}) \cdot (\boldsymbol{u}-\widehat{\boldsymbol{u}}_h) \dx{} \dt{},
\end{eqnarray}
and 
\begin{multline*}
    B_h(\widehat{\boldsymbol{u}}_h - \boldsymbol{u},\widehat{\boldsymbol{u}}
    _h - \boldsymbol{u}) = \sumK{}  \int_{\mathcal{K}}  \mathbb{S}(\nabla_x (\widehat{\boldsymbol{u}}_h - \boldsymbol{u})):\nabla_x (\widehat{\boldsymbol{u}}_h - \boldsymbol{u})  \ \dx{} \\ 
    + \sumintall{} \int_{\sigma} 2 \diff{\widehat{\boldsymbol{u}}_h-\boldsymbol{u}} \cdot \avg{\mathbb{S}(\nabla_x(\widehat{\boldsymbol{u}}_h-\boldsymbol{u}))} \cdot \boldsymbol{n}  \ds{} 
    + \sumintall{} \int_{\sigma} \frac{\eta}{h}  \diff{\widehat{\boldsymbol{u}}_h - \boldsymbol{u}} \cdot \diff{\widehat{\boldsymbol{u}}_h - \boldsymbol{u}} \ds{} \\ \geq
    K(\mu,\lambda, d) \left( \norm{\nabla_x (\widehat{\boldsymbol{u}}_h - \boldsymbol{u})}_{L^2(\Omega)}^2 + \norm{\widehat{\boldsymbol{u}}_h - \boldsymbol{u}}_{J^2(\Omega)}^2 \right)  - C_B\,h^{2k}\norm{\boldsymbol{u}}_{W^{k+1,\infty}(\Omega)}^2. 
\end{multline*}
The endpoint terms at $t=0,\tau$, which come from the time derivative terms, are of size $h^{k+1}$, and all other terms are time integrals of size $h^k$.
Let us note that
\begin{multline*}
    \int_\Omega (1+\widehat{\varrho}_h) (\widehat{\boldsymbol{u}}_h - I_\delta[\boldsymbol{u}]) \cdot (\widehat{\boldsymbol{u}}_h-\boldsymbol{u}) \dx{} = \norm{\widehat{\boldsymbol{u}}_h-\boldsymbol{u}}_{L^2(\Omega)}^2 + \int_\Omega \widehat{\varrho}_h |\widehat{\boldsymbol{u}}_h-\boldsymbol{u}|^2 \dx{} \\ + \int_\Omega (1+\widehat{\varrho}_h) (\boldsymbol{u}-I_\delta[\boldsymbol{u}]) \cdot (\widehat{\boldsymbol{u}}_h-\boldsymbol{u}) \dx{}, 
\end{multline*}
\begin{multline*}
    \int_\Omega  \left( P(\widehat{\varrho}_h) - P'(\varrho)(\widehat{\varrho}_h - I_\delta[\varrho]) - P(I_\delta[\varrho]) \right) \dx{} = \int_\Omega \left( P(\widehat{\varrho}_h) - P'(\varrho)(\widehat{\varrho}_h - \varrho) - P(\varrho) \right)  \dx{}  \\
    - \int_\Omega \left( P(I_\delta[\varrho]) - P'(\varrho)(I_\delta[\varrho] - \varrho ) - P(\varrho) \right) \dx{},
\end{multline*}
\begin{multline*}
    \int_\Omega \Lambda_{\boldsymbol{u}} (1+\widehat{\varrho}_h) (\widehat{\boldsymbol{u}}_h - I_\delta[\boldsymbol{u}]) \cdot (\widehat{\boldsymbol{u}}_h-\boldsymbol{u}) \dx{} + \int_\Omega \Lambda_\varrho \left( P(\widehat{\varrho}_h) - P'(\varrho)(\widehat{\varrho}_h - I_\delta[\varrho]) - P(I_\delta[\varrho]) \right) \dx{} \\
    \geq \int_{\Omega} \Lambda_\varrho E(\widehat{\varrho}_h,\widehat{\boldsymbol{u}}_h|\varrho,\boldsymbol{u}) \dx{} + \Lambda_{\boldsymbol{u}} \norm{\widehat{\boldsymbol{u}}_h-\boldsymbol{u}}_{L^2(\Omega)}^2 + \int_\Omega \frac{\Lambda_{\boldsymbol{u}}}{2} \widehat{\varrho}_h |\widehat{\boldsymbol{u}}_h-\boldsymbol{u}|^2 \dx{} \\ + \int_\Omega \Lambda_{\boldsymbol{u}} (1+\widehat{\varrho}_h) (\boldsymbol{u}-I_\delta[\boldsymbol{u}]) \cdot (\widehat{\boldsymbol{u}}_h-\boldsymbol{u}) \dx{} 
    - \int_\Omega \Lambda_\varrho \left( P(I_\delta[\varrho]) - P'(\varrho)(I_\delta[\varrho] - \varrho ) - P(\varrho) \right) \dx{} \\ \text{ since } \Lambda_{\boldsymbol{u}} \geq \Lambda_\varrho,
\end{multline*}
\begin{multline*}
    \int_\Omega \frac{\Lambda_\varrho}{2} (I_\delta[\varrho]-\widehat{\varrho}_h) (\boldsymbol{u}+\widehat{\boldsymbol{u}}_h) \cdot (\boldsymbol{u} -\widehat{\boldsymbol{u}}_h) \dx{} 
    = \int_\Omega \frac{\Lambda_\varrho}{2} (\widehat{\varrho}_h-I_\delta[\varrho]) |\widehat{\boldsymbol{u}}_h - \boldsymbol{u}|^2 \dx{} \\ + \int_\Omega \Lambda_\varrho  (I_\delta[\varrho]-\widehat{\varrho}_h) \boldsymbol{u} \cdot (\boldsymbol{u} -\widehat{\boldsymbol{u}}_h) \dx{} 
    \leq \int_\Omega \frac{\Lambda_\varrho}{2} \widehat{\varrho}_h |\widehat{\boldsymbol{u}}_h - \boldsymbol{u}|^2 \dx{} \\ + \frac{\Lambda_\varrho}{2} \norm{\varrho}_{L^\infty (\Omega)} \norm{\widehat{\boldsymbol{u}}_h - \boldsymbol{u}}_{L^2(\Omega)}^2 + \int_\Omega \Lambda_\varrho  (I_\delta[\varrho]-\widehat{\varrho}_h) \boldsymbol{u} \cdot (\boldsymbol{u} -\widehat{\boldsymbol{u}}_h) \dx{}.
\end{multline*}
Inserting the above calculations into the relative energy inequality \eqref{proof_re_ineq1}, we obtain
\begin{multline}
\label{proof_re_ineq2}
    \left[\int_{\Omega}E(\widehat{\varrho}_h,\widehat{\boldsymbol{u}}_h|\varrho,\boldsymbol{u}) \dx{}\right]_{t=0}^{\tau} + \int_0^{\tau}B_h(\widehat{\boldsymbol{u}}_h - \boldsymbol{u},\widehat{\boldsymbol{u}}
    _h - \boldsymbol{u})  \dt{} + \int_0^\tau \mathbbm{1}_{t \in [0,T]} \int_\Omega \Lambda_\varrho E(\widehat{\varrho}_h,\widehat{\boldsymbol{u}}_h|\varrho,\boldsymbol{u}) \dx{} \dt{} \\
    + \int_0^\tau \mathbbm{1}_{t \in [0,T]} \left( \Lambda_{\boldsymbol{u}} - \frac{\Lambda_\varrho}{2} \norm{\varrho}_{L^\infty (\Omega)}  \right) \norm{\widehat{\boldsymbol{u}}_h - \boldsymbol{u}}_{L^2(\Omega)}^2 \dt{} + \int_0^\tau \mathbbm{1}_{t \in [0,T]} \frac{\Lambda_{\boldsymbol{u}} - \Lambda_\varrho}{2} \int_\Omega \widehat{\varrho}_h |\widehat{\boldsymbol{u}}_h - \boldsymbol{u}|^2 \dx{} \dt{}\\
     \leq  e_{\widehat{S}} + \sum_{i=1}^4 R_i^E 
    + \int_0^\tau \mathbbm{1}_{t \in [0,T]} \Lambda_\varrho \int_\Omega   \underbrace{(I_\delta[\varrho]-\widehat{\varrho}_h)}_{(I_\delta[\varrho]-\varrho) + (\varrho - \widehat{\varrho}_h)} \boldsymbol{u} \cdot (\boldsymbol{u} -\widehat{\boldsymbol{u}}_h) \dx{} \dt{} \\
    + \int_0^\tau \mathbbm{1}_{t \in [0,T]} \Lambda_\varrho \int_\Omega \left( P(I_\delta[\varrho]) - P'(\varrho)(I_\delta[\varrho] - \varrho ) - P(\varrho) \right) \dx{} \dt{} \\
    + \int_0^\tau \mathbbm{1}_{t \in [0,T]} \Lambda_{\boldsymbol{u}} \int_\Omega (1+\widehat{\varrho}_h) (I_\delta[\boldsymbol{u}] - \boldsymbol{u}) \cdot (\widehat{\boldsymbol{u}}_h-\boldsymbol{u}) \dx{} \dt{}. 
\end{multline}
The terms $R_i^E$ for $i=1,2,3,4$ are estimated in \Cref{Proof_thm: sync prop}. The term $\int_0^\tau \mathbbm{1}_{t \in [0,T]} \Lambda_\varrho \int_\Omega (\widehat{\varrho}_h-\varrho) \boldsymbol{u} \cdot (\widehat{\boldsymbol{u}}_h - \boldsymbol{u} ) \dx{} \dt{}$ is estimated below, by following calculations analogous to the proof of \Cref{Lem: (rho_h-rho)(u_h-u)}: 
\begin{multline*}
    \left|  \int_0^\tau \mathbbm{1}_{t \in [0,T]} \Lambda_\varrho \int_\Omega (\widehat{\varrho}_h-\varrho) \boldsymbol{u} \cdot (\widehat{\boldsymbol{u}}_h - \boldsymbol{u} ) \dx{} \dt{} \right| \\ 
    \leq C_5 \left[ \int_0^{\tau} \mathbbm{1}_{t \in [0,T]} \Lambda_\varrho \int_{\Omega} 1_{ess} (\widehat{\varrho}_h) \frac{1}{2} \left(  \frac{(\widehat{\varrho}_h-\varrho)^2}{\theta} + \theta \modL{\widehat{\boldsymbol{u}}_h-\boldsymbol{u}}^2 \right) \dx{} \dt{} \right. \\
    \left. + \int_0^{\tau} \mathbbm{1}_{t \in [0,T]} \Lambda_\varrho \int_{\Omega} 1_{\widehat{\varrho}_h < \underline{r}} \frac{1}{2} \left(  \frac{\overline{r}^2}{\theta} +  \theta \modL{\widehat{\boldsymbol{u}}_h-\boldsymbol{u}}^2 \right) \dx{} \dt{} \right. \\
    \left. + \int_0^{\tau} \mathbbm{1}_{t \in [0,T]} \Lambda_\varrho \int_{\Omega} 1_{\widehat{\varrho}_h > \overline{r}} \frac{1}{2} \left(  \frac{\widehat{\varrho}_h}{\theta} + \theta\widehat{\varrho}_h \modL{\widehat{\boldsymbol{u}}_h-\boldsymbol{u}}^2  \right) \dx{} \dt{} \right] \\
    \leq C_5 \left[ \int_0^{\tau} \mathbbm{1}_{t \in [0,T]} \frac{\Lambda_\varrho}{2\theta} \int_{\Omega}E(\widehat{\varrho}_h,\widehat{\boldsymbol{u}}_h|\varrho,\boldsymbol{u}) \dx{} \dt{} +  \int_0^{\tau} \mathbbm{1}_{t \in [0,T]} \frac{\Lambda_\varrho \theta}{2}  \int_\Omega \left( \modL{\widehat{\boldsymbol{u}}_h-\boldsymbol{u}}^2 + \widehat{\varrho}_h \modL{\widehat{\boldsymbol{u}}_h-\boldsymbol{u}}^2 \right) \dx{} \dt{} \right], 
\end{multline*}
where $C_5=\norm{\boldsymbol{u}}_{L^\infty ((0,T)\times \Omega)}$. Let us choose $\theta = \Lambda_\varrho$; here, $C_0^*$ also denotes the constant of \Cref{Lem: ess-res bound by relative energy} in the term with $C_5$.
Inserting the above as well as the estimates of $|R_i^E|$ for $i=1,2,3,4$ from \Cref{Proof_thm: sync prop} into \eqref{proof_re_ineq2}, for $\tau \leq T$, it yields
\begin{multline}
\label{proof_re_ineq3}
    \left[\int_{\Omega}E(\widehat{\varrho}_h,\widehat{\boldsymbol{u}}_h|\varrho,\boldsymbol{u}) \dx{}\right]_{t=0}^{\tau} + K(\mu,\lambda,d) \int_0^{\tau} \left(\norm{\nabla_x (\widehat{\boldsymbol{u}}_h - \boldsymbol{u})}_{L^2(\Omega)}^2 + \norm{\widehat{\boldsymbol{u}}_h - \boldsymbol{u}}_{J^2(\Omega)}^2 \right) \dt{} \\ + \int_0^\tau \mathbbm{1}_{t \in [0,T]} \int_\Omega \Lambda_\varrho E(\widehat{\varrho}_h,\widehat{\boldsymbol{u}}_h|\varrho,\boldsymbol{u}) \dx{} \dt{} \\
    + \int_0^\tau \mathbbm{1}_{t \in [0,T]} \left( \Lambda_{\boldsymbol{u}} - \frac{\Lambda_\varrho}{2} \norm{\varrho}_{L^\infty (\Omega)} - \frac{\Lambda_\varrho^2}{2} \norm{\boldsymbol{u}}_{L^\infty (\Omega)} - (C_1+C_4)\xi - \frac{C_4'\widehat{\xi}}{2} \right) \norm{\widehat{\boldsymbol{u}}_h - \boldsymbol{u}}_{L^2(\Omega)}^2 \dt{} \\
    + \int_0^\tau \mathbbm{1}_{t \in [0,T]} \frac{\Lambda_{\boldsymbol{u}} - \Lambda_\varrho - \Lambda_\varrho^2 \norm{\boldsymbol{u}}_{L^\infty (\Omega)}}{2} \int_\Omega \widehat{\varrho}_h |\widehat{\boldsymbol{u}}_h - \boldsymbol{u}|^2 \dx{} \dt{} \\
    \leq e_{\widehat{S}} + \left( C_2+C_3 + (C_1+C_4+ C_5/2)C_0^* \right) \int_0^{\tau} \int_{\Omega} E(\widehat{\varrho}_h,\widehat{\boldsymbol{u}}_h|\varrho,\boldsymbol{u}) \dx{} \dt{} + h^{2k} \\
    + \int_0^\tau \mathbbm{1}_{t \in [0,T]} \Lambda_\varrho \int_\Omega (I_\delta[\varrho]-\varrho)  \boldsymbol{u} \cdot (\boldsymbol{u} -\widehat{\boldsymbol{u}}_h) \dx{} \dt{} \\ 
    + \int_0^\tau \mathbbm{1}_{t \in [0,T]} \Lambda_\varrho \int_\Omega \left( P(I_\delta[\varrho]) - P'(\varrho)(I_\delta[\varrho] - \varrho ) - P(\varrho) \right) \dx{} \dt{} \\
    + \int_0^\tau \mathbbm{1}_{t \in [0,T]} \Lambda_{\boldsymbol{u}} \int_\Omega (1+\widehat{\varrho}_h) (I_\delta[\boldsymbol{u}] - \boldsymbol{u}) \cdot (\widehat{\boldsymbol{u}}_h-\boldsymbol{u}) \dx{} \dt{}.
\end{multline}
Let us now estimate the last three terms on the RHS of \eqref{proof_re_ineq3}, using \Cref{lem:averaging} for the interpolation errors $I_\delta[\varrho]-\varrho$ and $I_\delta[\boldsymbol{u}]-\boldsymbol{u}$, together with Taylor's theorem for the first term. 
\begin{equation*}
    \left| \int_0^\tau \mathbbm{1}_{t \in [0,T]} \Lambda_\varrho \int_\Omega \left( P(I_\delta[\varrho]) - P'(\varrho)(I_\delta[\varrho] - \varrho ) - P(\varrho) \right) \dx{} \dt{} \right| \lesssim \delta^2 \Lambda_\varrho, 
\end{equation*}
\begin{multline*}
    \left| \int_0^\tau \mathbbm{1}_{t \in [0,T]} \Lambda_\varrho \int_\Omega (I_\delta[\varrho]-\varrho)  \boldsymbol{u} \cdot (\boldsymbol{u} -\widehat{\boldsymbol{u}}_h) \dx{} \dt{} \right|  \\
    \leq \Lambda_\varrho \norm{\boldsymbol{u}}_{L^\infty ((0,T)\times \Omega)} \norm{I_\delta [\varrho]-\varrho}_{L^\infty ((0,T)\times \Omega)} \norm{\widehat{\boldsymbol{u}}_h-\boldsymbol{u}}_{L^2L^2} \\
    \leq \frac{\Lambda_\varrho}{2\vartheta} \norm{\boldsymbol{u}}_{L^\infty ((0,T)\times \Omega)}^2 \norm{I_\delta [\varrho]-\varrho}_{L^\infty ((0,T)\times \Omega)}^2 + \frac{\Lambda_\varrho \vartheta}{2}  \norm{\widehat{\boldsymbol{u}}_h-\boldsymbol{u}}_{L^2L^2}^2 
    \lesssim \frac{\Lambda_\varrho \delta^2}{\vartheta} + \frac{\Lambda_\varrho \vartheta}{2}  \norm{\widehat{\boldsymbol{u}}_h-\boldsymbol{u}}_{L^2L^2}^2,
\end{multline*}
\begin{multline*}
    \left| \int_0^\tau \mathbbm{1}_{t \in [0,T]} \Lambda_{\boldsymbol{u}} \int_\Omega (1+\widehat{\varrho}_h) (I_\delta[\boldsymbol{u}] - \boldsymbol{u}) \cdot (\widehat{\boldsymbol{u}}_h-\boldsymbol{u}) \dx{} \dt{} \right| \leq \frac{\Lambda_{\boldsymbol{u}}}{2\vartheta} \norm{I_\delta[\boldsymbol{u}] - \boldsymbol{u}}_{L^\infty L^\infty}^2 \\ + \frac{\Lambda_{\boldsymbol{u}} \vartheta}{2} \norm{\widehat{\boldsymbol{u}}_h-\boldsymbol{u}}_{L^2L^2}^2 
    + \Lambda_{\boldsymbol{u}} \int_0^\tau \mathbbm{1}_{t \in [0,T]} \norm{I_\delta[\boldsymbol{u}] - \boldsymbol{u}}_{L^\infty (\Omega)} \norm{\widehat{\varrho}_h}_{L^1(\Omega)}^{1/2} \norm{\widehat{\varrho}_h|\widehat{\boldsymbol{u}}_h - \boldsymbol{u}|^2}_{L^1(\Omega)}^{1/2} \dt{}  \\
    \leq \frac{\Lambda_{\boldsymbol{u}}}{2\vartheta} \norm{I_\delta[\boldsymbol{u}] - \boldsymbol{u}}_{L^\infty L^\infty}^2 \left(1+ \norm{\widehat{\varrho}_h}_{L^1L^1}\right) + \frac{\Lambda_{\boldsymbol{u}} \vartheta}{2} \norm{\widehat{\boldsymbol{u}}_h-\boldsymbol{u}}_{L^2L^2}^2 \\ + \frac{\Lambda_{\boldsymbol{u}} \vartheta}{2} \int_0^\tau \mathbbm{1}_{t \in [0,T]} \int_\Omega \widehat{\varrho}_h |\widehat{\boldsymbol{u}}_h-\boldsymbol{u}|^2 \dx{} \dt{} 
    \lesssim \frac{\Lambda_{\boldsymbol{u}} \delta^2}{\vartheta} + \frac{\Lambda_{\boldsymbol{u}} \vartheta}{2} \norm{\widehat{\boldsymbol{u}}_h-\boldsymbol{u}}_{L^2L^2}^2 \\ + \frac{\Lambda_{\boldsymbol{u}} \vartheta}{2} \int_0^\tau \mathbbm{1}_{t \in [0,T]} \int_\Omega \widehat{\varrho}_h |\widehat{\boldsymbol{u}}_h-\boldsymbol{u}|^2 \dx{} \dt{}.
\end{multline*}
Inserting the above estimates into the relative energy inequality \eqref{proof_re_ineq3}, we obtain
\begin{multline}
\label{proof_re_ineq4}
    \left[\int_{\Omega}E(\widehat{\varrho}_h,\widehat{\boldsymbol{u}}_h|\varrho,\boldsymbol{u}) \dx{}\right]_{t=0}^{\tau} + K(\mu,\lambda,d) \int_0^{\tau} \left(\norm{\nabla_x (\widehat{\boldsymbol{u}}_h - \boldsymbol{u})}_{L^2(\Omega)}^2 + \norm{\widehat{\boldsymbol{u}}_h - \boldsymbol{u}}_{J^2(\Omega)}^2 \right) \dt{} \\ + \int_0^\tau \mathbbm{1}_{t \in [0,T]} \int_\Omega \Lambda_\varrho E(\widehat{\varrho}_h,\widehat{\boldsymbol{u}}_h|\varrho,\boldsymbol{u}) \dx{} \dt{} \\
    + \int_0^\tau \mathbbm{1}_{t \in [0,T]} \left( \Lambda_{\boldsymbol{u}} - \frac{\Lambda_\varrho}{2} \norm{\varrho}_{L^\infty (\Omega)} - \frac{\Lambda_\varrho^2}{2} \norm{\boldsymbol{u}}_{L^\infty (\Omega)} - \frac{(\Lambda_\varrho + \Lambda_{\boldsymbol{u}}) \vartheta}{2} - (C_1+C_4)\xi - \frac{C_4'\widehat{\xi}}{2} \right) \norm{\widehat{\boldsymbol{u}}_h - \boldsymbol{u}}_{L^2(\Omega)}^2 \dt{} \\ + \int_0^\tau \mathbbm{1}_{t \in [0,T]} \left( \frac{\Lambda_{\boldsymbol{u}} - \Lambda_\varrho - \Lambda_\varrho^2 \norm{\boldsymbol{u}}_{L^\infty (\Omega)}}{2} -\frac{\Lambda_{\boldsymbol{u}} \vartheta}{2} \right) \int_\Omega \widehat{\varrho}_h |\widehat{\boldsymbol{u}}_h - \boldsymbol{u}|^2 \dx{} \dt{}\\
    \lesssim e_{\widehat{S}} + C \int_0^{\tau} \int_{\Omega} E(\widehat{\varrho}_h,\widehat{\boldsymbol{u}}_h|\varrho,\boldsymbol{u}) \dx{} \dt{} + h^{2k} + \left(1+\frac{1}{\vartheta}\right) \delta^2 \Lambda_\varrho + \frac{\delta^2}{\vartheta} \Lambda_{\boldsymbol{u}}.
\end{multline}
Here, $C$ is the constant equal to $\left( C_2+C_3 + (C_1+C_4+ C_5/2)C_0^* \right)$. \\
Since $\Lambda_{\boldsymbol{u}} > (\Lambda_\varrho + \Lambda_\varrho^2) \max\{ 1, \norm{\varrho}_{L^\infty ((0,T)\times \Omega)}, \norm{\boldsymbol{u}}_{L^\infty ((0,T)\times\Omega)} \}$ for a given $\Lambda_\varrho$, choosing \\
$0<\vartheta \leq \min \left\{ \frac{\Lambda_{\boldsymbol{u}} - \Lambda_\varrho - \Lambda_\varrho^2 \norm{\boldsymbol{u}}_{L^\infty (\Omega)}}{\Lambda_{\boldsymbol{u}}}, \frac{2 \Lambda_{\boldsymbol{u}}-\Lambda_\varrho \norm{\varrho}_{L^\infty (\Omega)} - \Lambda_\varrho^2 \norm{\boldsymbol{u}}_{L^\infty (\Omega)} }{2(\Lambda_\varrho + \Lambda_{\boldsymbol{u}})} \right\}$ yields $\Lambda_{\boldsymbol{u}} - \frac{\Lambda_\varrho}{2} \norm{\varrho}_{L^\infty (\Omega)} - \frac{\Lambda_\varrho^2}{2} \norm{\boldsymbol{u}}_{L^{\infty}(\Omega)} - \frac{(\Lambda_\varrho + \Lambda_{\boldsymbol{u}}) \vartheta}{2} \geq \frac{\Lambda_{\boldsymbol{u}}}{4}$ and $\Lambda_{\boldsymbol{u}} - \Lambda_\varrho - \Lambda_\varrho^2 \norm{\boldsymbol{u}}_{L^\infty (\Omega)} -\Lambda_{\boldsymbol{u}} \vartheta \geq 0$. Similarly, choosing $\xi$ and $\widehat{\xi}$ such that $(C_1+C_4)\xi + \frac{C_4'}{2}\widehat{\xi} \leq \min\left\{ \frac{\Lambda_{\boldsymbol{u}}}{4}, \frac{K(\mu,\lambda,d)}{2\widehat{C}} \right\}$ yields that the coefficient of $\norm{\widehat{\boldsymbol{u}}_h - \boldsymbol{u}}_{L^2(\Omega)}^2$ in \eqref{proof_re_ineq4} is non-negative. Thus, for $\tau \leq T$, the relative energy inequality \eqref{proof_re_ineq4} implies:
\begin{multline*}
    \left[\int_{\Omega}E(\widehat{\varrho}_h,\widehat{\boldsymbol{u}}_h|\varrho,\boldsymbol{u}) \dx{}\right]_{t=0}^{\tau} + \int_0^\tau \mathbbm{1}_{t \in [0,T]} \int_\Omega \Lambda_\varrho E(\widehat{\varrho}_h,\widehat{\boldsymbol{u}}_h|\varrho,\boldsymbol{u}) \dx{} \dt{} \\ \lesssim e_{\widehat{S}} + C \int_0^{\tau} \int_{\Omega} E(\widehat{\varrho}_h,\widehat{\boldsymbol{u}}_h|\varrho,\boldsymbol{u}) \dx{} \dt{} + h^{2k} + \delta^2 \Lambda_\varrho + \delta^2 \Lambda_{\boldsymbol{u}}.
\end{multline*}
Applying the differential form of the Gronwall inequality yields \eqref{Thm: Sync prop 1} for $\tau \leq T$. \\
Since the nudging terms are not active anymore, for $\tau > T$, \eqref{proof_re_ineq2}, the estimates of $|R_i^E|$, and \Cref{Lem: norm of u_h-u} yield
\begin{multline}
\label{proof_re_ineq5}
    \left[\int_{\Omega}E(\widehat{\varrho}_h,\widehat{\boldsymbol{u}}_h|\varrho,\boldsymbol{u}) \dx{}\right]_{t=T}^{\tau} + \frac{K(\mu,\lambda,d)}{2} \int_T^{\tau} \left( \norm{\nabla_x (\widehat{\boldsymbol{u}}_h - \boldsymbol{u})}_{L^2(\Omega)}^2 + \norm{\widehat{\boldsymbol{u}}_h - \boldsymbol{u}}_{J^2(\Omega)}^2 \right) \dt{} \\ \lesssim e_{\widehat{S}} + C\int_T^{\tau} \int_{\Omega} E(\widehat{\varrho}_h,\widehat{\boldsymbol{u}}_h|\varrho,\boldsymbol{u}) \dx{} \dt{} + h^{2k},
\end{multline}
with $C = C_2+C_3 + (C_1+C_4)C_0^* + \left( (C_1+C_4)\xi + \frac{C_4'}{2}\widehat{\xi} \right) \widehat{C}$, where $\widehat{C}$ depends on $c_M=\min\{\norm{\widehat{\varrho}_h^0}_{L^1(\Omega)},\norm{\varrho^0}_{L^1(\Omega)}\}$ and on $c_E$, which is bounded in terms of $\int_\Omega E(t=T)$, $\norm{\boldsymbol{f}}_{L^\infty}$ and $\tau-T$ by \eqref{Syn energy_main - nudge} on $(T,\tau)$. Gronwall's inequality yields \eqref{Thm: Sync prop 2}.
\end{proof}

\begin{corollary}
Under the assumptions of \Cref{thm: sync prop}, the following estimates hold.
    \begin{gather}
       \left. \begin{matrix} \norm{\widehat{\varrho}_h - \varrho}_{L^{\infty} (T,2T;L^{\gamma}(\Omega))} & \text{ if } \gamma \leq 2 \\ \norm{\widehat{\varrho}_h - \varrho}_{L^{\infty}(T,2T;L^2(\Omega))} & \text{ if } \gamma > 2
       \end{matrix}  \right\} \lesssim \esssup_{t\in[T, 2T]}  \left(\int_{\Omega}E(\widehat{\varrho}_h,\widehat{\boldsymbol{u}}_h|\varrho,\boldsymbol{u}) \dx{}\right)^{1/2}, \\
        \norm{\widehat{\varrho}_h \widehat{\boldsymbol{u}}_h - \varrho \boldsymbol{u}}_{L^{\infty}\left(T,2T;L^{\frac{2\gamma}{\gamma+1}}(\Omega)\right)} \lesssim \esssup_{t\in[T, 2T]} \left(\int_{\Omega}E(\widehat{\varrho}_h,\widehat{\boldsymbol{u}}_h|\varrho,\boldsymbol{u}) \dx{}\right)^{1/2}, \label{error_syn_mom} \\
        \norm{\widehat{\boldsymbol{u}}_h - \boldsymbol{u}}_{L^2(T,2T;L^2(\Omega))} \lesssim \esssup_{t\in[T, 2T]} \left(\int_{\Omega}E(\widehat{\varrho}_h,\widehat{\boldsymbol{u}}_h|\varrho,\boldsymbol{u}) \dx{}\right)^{1/2} + h^{k/2}. 
    \end{gather} 
\end{corollary}
\begin{proof}
    The first two estimates follow as in Lemma C.1 of \cite{FeiLukShe2023}. For the third, we apply \eqref{proof_re_ineq5} with $\tau=2T$ and obtain $\int_T^{2T} \left( \norm{\nabla_x (\widehat{\boldsymbol{u}}_h - \boldsymbol{u})}_{L^2(\Omega)}^2 + \norm{\widehat{\boldsymbol{u}}_h - \boldsymbol{u}}_{J^2(\Omega)}^2 \right) \dt{} \lesssim h^k + \esssup_{t\in[T,2T]} \int_\Omega E \dx{}$. The claim follows from \Cref{Lem: norm of u_h-u}.
\end{proof}

\section{Numerical examples}\label{se:ex}
In this section, we present several numerical experiments to demonstrate the performance of the CDA method. 
A piecewise linear polynomial basis is applied for spatial discretisation. In time, we employ a second-order IMEX-RK method \cite{pareschi2000implicit} with the double Butcher tableau given by
\begin{equation*}
    \begin{array}{c|ccc}
        0 & 0 &0 & 0 \\[3pt]
        \omega & \omega & 0 & 0 \\[3pt]
        1 & \nu & 1-\nu & 0 \\ 
        \hline\\[-8pt]
            & \nu & 1-\nu & 0
        \end{array}
    \quad\quad
    \begin{array}{c|ccc}
        0 & 0 &0 & 0 \\[3pt]
        \omega & 0 &\omega &  0 \\[3pt]
        1 & 0& 1-\omega & \omega  \\ 
        \hline\\[-8pt]
            & 0& 1-\omega & \omega, 
        \end{array}
\end{equation*} 
where $\omega = 1-\frac{1}{\sqrt{2}}$, $\nu = 1-\frac{1}{2\omega}$.
In all numerical experiments, we set the CFL number 0.3.  The time step constraint is given by
\begin{equation*}
    \Delta t \leq \dfrac{\text{CFL}}{d}\dfrac{\min_{\mathcal{K}} h_{\mathcal{K}}}{\max_{\mathcal{K}}(|\boldsymbol{u}_{\mathcal{K}}| + c_{\mathcal{K}})},
\end{equation*}
where $d$ is the dimension and $\boldsymbol{u}_{\mathcal{K}}, c_\mathcal{K}$ are the velocity and speed of sound associated with the element $\mathcal{K}$. The penalty parameter is taken to be $\eta=10$, 
$\alpha$ in the Lax-Friedrichs numerical flux \eqref{LF_flux} is taken as
\begin{equation*}
    \alpha = \max\left\{|\boldsymbol{u}^-\cdot \boldsymbol{n}|+\sqrt{p^{'}(\varrho^-)},\ |\boldsymbol{u}^+\cdot \boldsymbol{n}|+\sqrt{p^{'}(\varrho^+)} \right\}.
\end{equation*}

\subsection{One-dimensional test}\label{data_1d}

\subsubsection{Influence of the nudging parameter}\label{sub:nu}
\begin{figure}[!ht]
    \centering
    \begin{subfigure}{0.4\textwidth}
        \includegraphics[width=\textwidth]{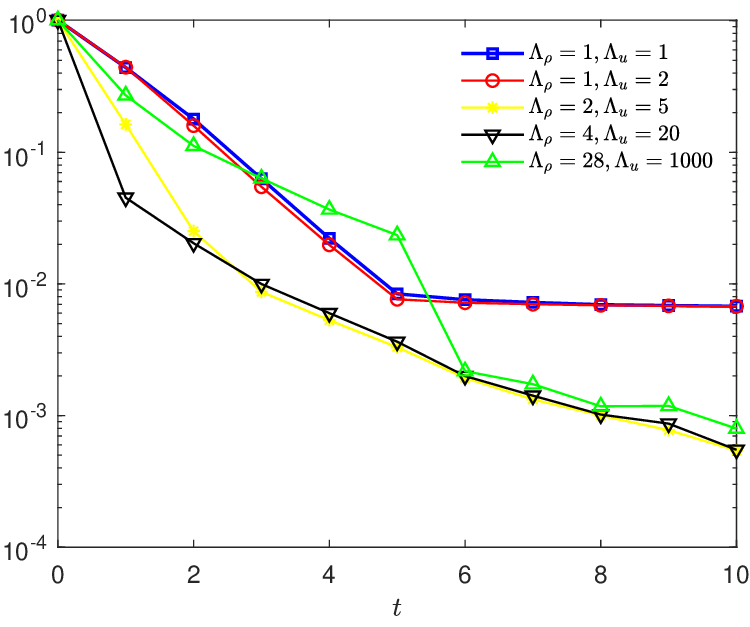}
        \caption{ $T=5$} 
    \end{subfigure} 
    \hfill
    \begin{subfigure}{0.4\textwidth}
        \includegraphics[width=\textwidth]{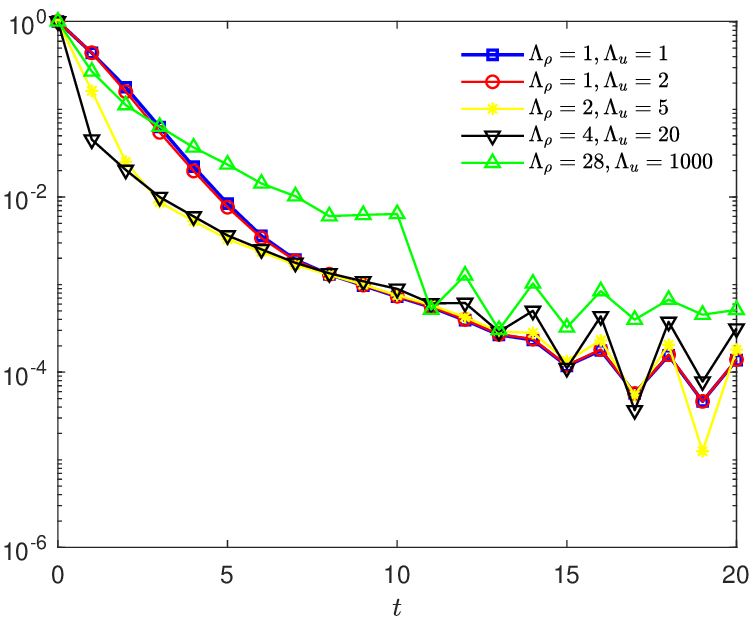}
        \caption{ $T=10$} 
    \end{subfigure} 
  
    \begin{subfigure}{0.4\textwidth}
        \includegraphics[width=\textwidth]{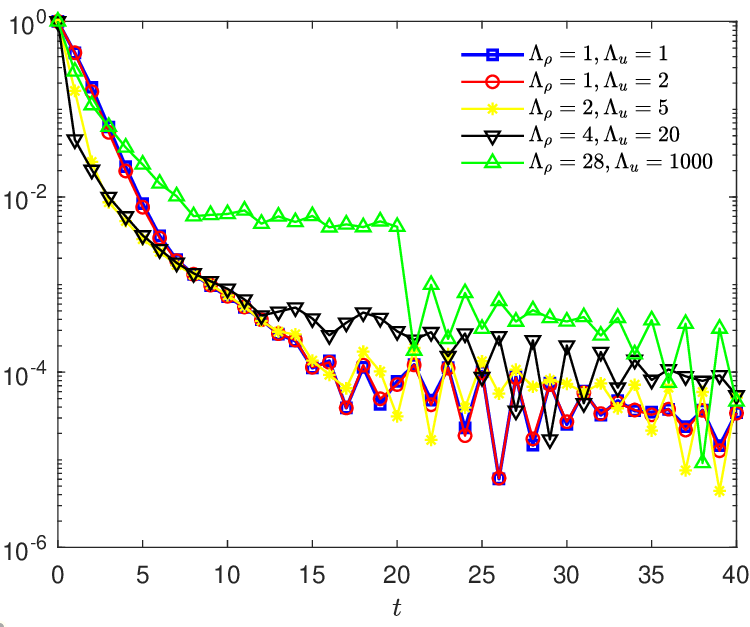}
        \caption{ $T=20$} 
    \end{subfigure}  
    \hfill
    \begin{subfigure}{0.4\textwidth}
        \includegraphics[width=\textwidth]{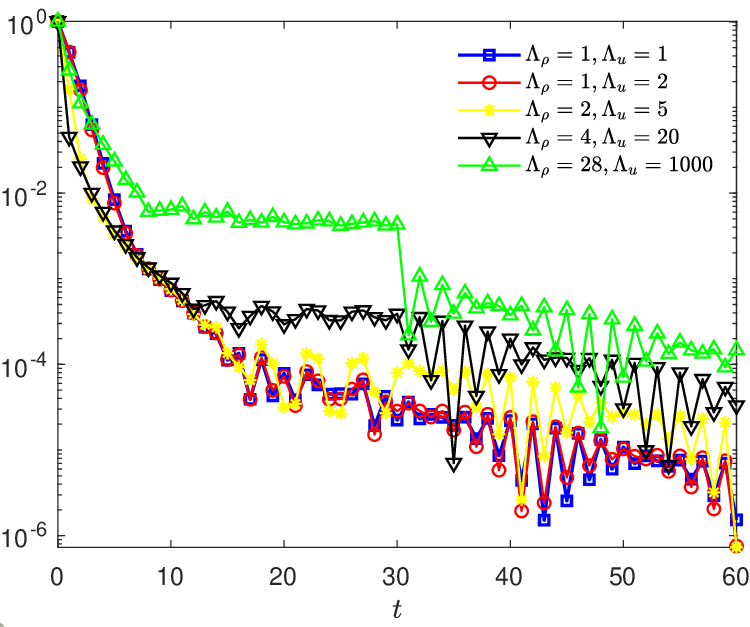}
        \caption{ $T=30$} 
    \end{subfigure} 
    \captionsetup{justification=centering}
    \caption{Example \ref{data_1d}: Time evolution of $||\varrho-\widehat{\varrho}||_{L^2}$ using a mesh with $N=160$ elements and  different choices of $\Lambda_\varrho,\Lambda_u$, $\delta=1/10$.  }
    \label{fig:da1d}
\end{figure}

\begin{figure}[!ht]
    \centering
    \begin{subfigure}{0.36\textwidth} 
        \includegraphics[width=\textwidth]{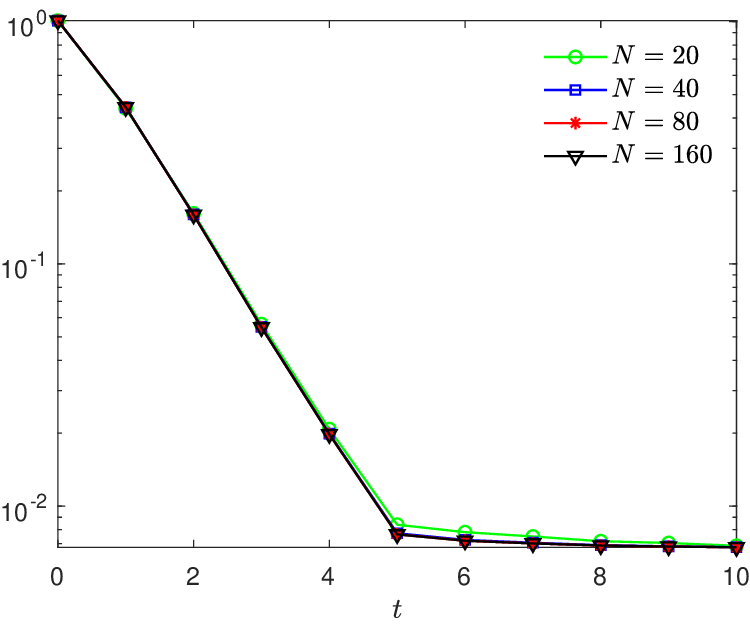}
        \caption{$T=5$} 
    \end{subfigure} 
    \qquad
    \begin{subfigure}{0.36\textwidth} 
        \includegraphics[width=\textwidth]{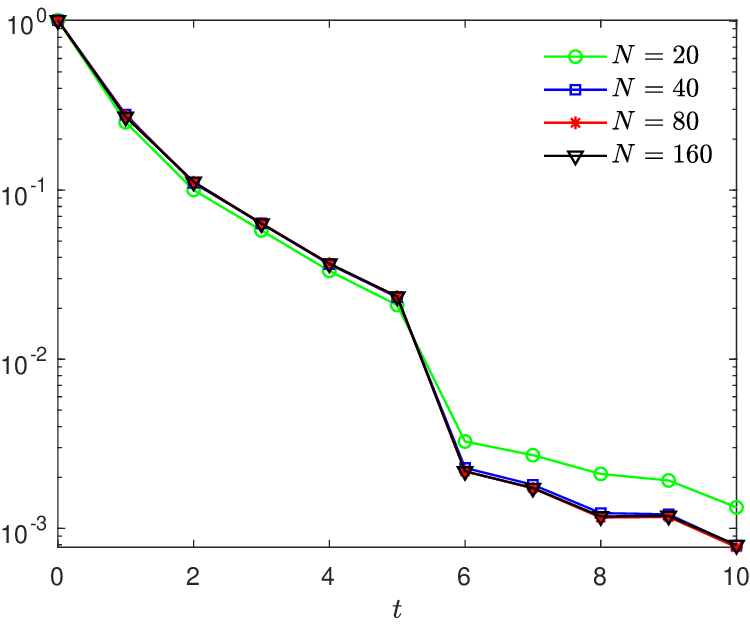}
        \caption{$T=5$} 
    \end{subfigure}  
    
    \begin{subfigure}{0.36\textwidth}
        \includegraphics[width=\textwidth]{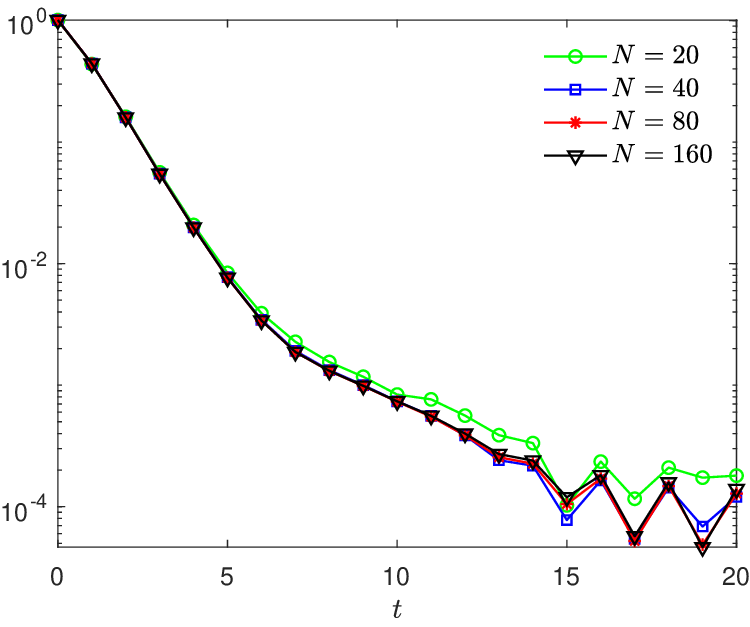}
        \caption{$T=10$} 
    \end{subfigure} 
    \qquad
    \begin{subfigure}{0.36\textwidth}
        \includegraphics[width=\textwidth]{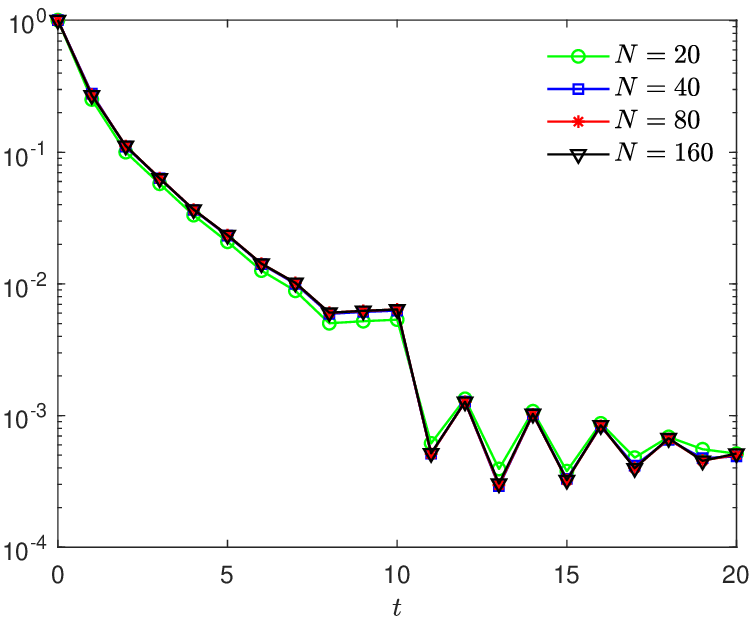}
        \caption{$T=10$} 
    \end{subfigure} 
  
    \begin{subfigure}{0.36\textwidth}
        \includegraphics[width=\textwidth]{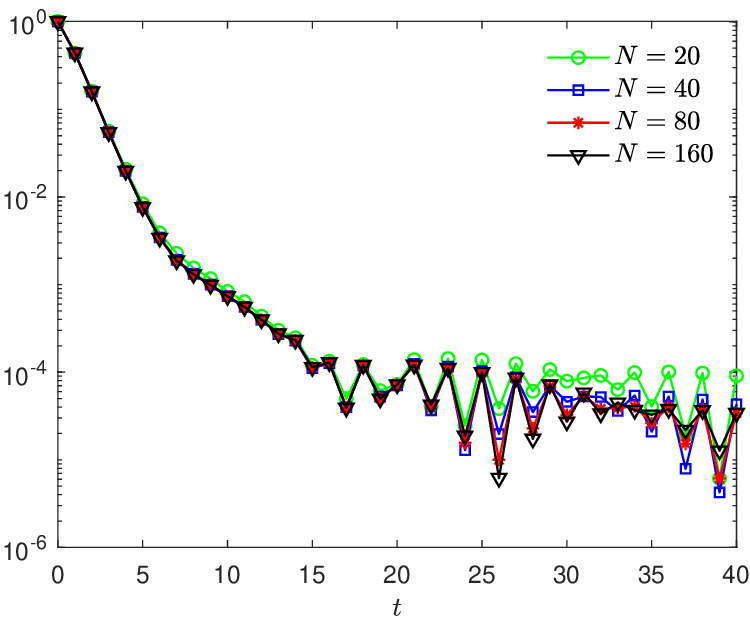}
        \caption{ $T=20$} 
    \end{subfigure} 
    \qquad
    \begin{subfigure}{0.36\textwidth}
        \includegraphics[width=\textwidth]{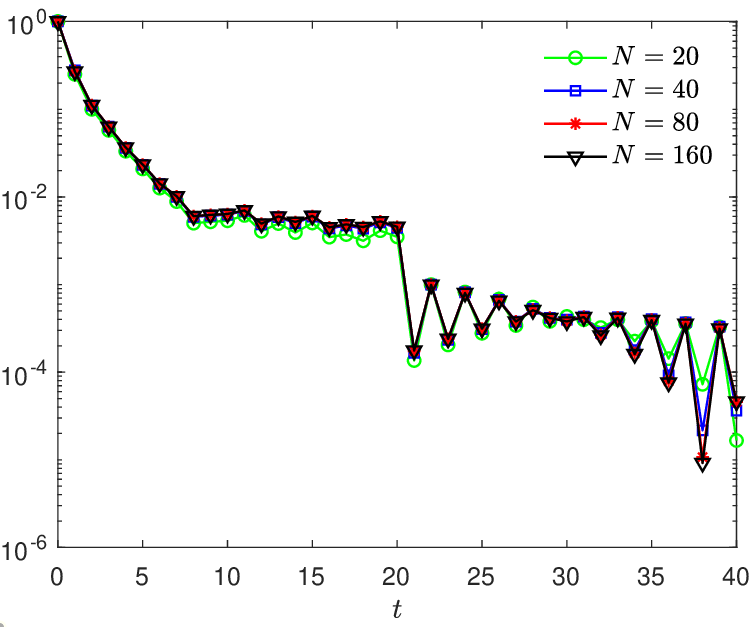}
        \caption{ $T=20$} 
    \end{subfigure} 
    
    \begin{subfigure}{0.36\textwidth}
        \includegraphics[width=\textwidth]{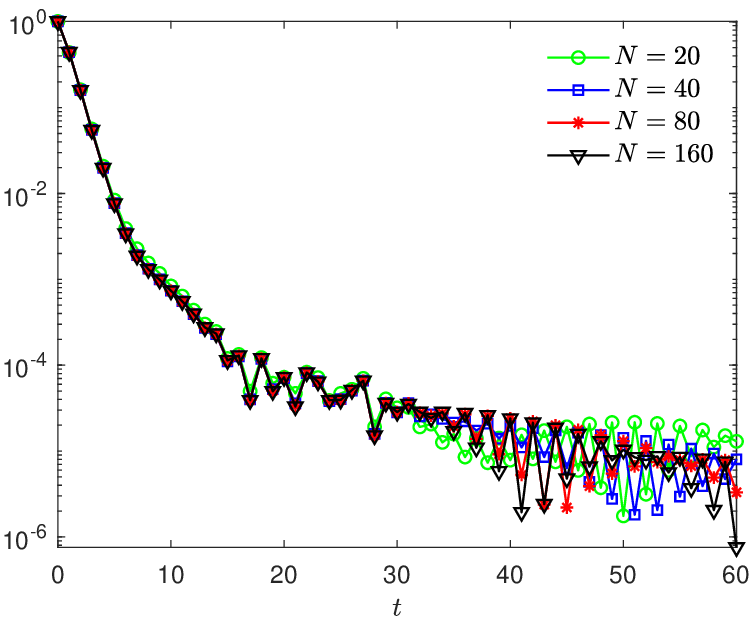}
        \caption{ $T=30$} 
    \end{subfigure} 
    \qquad
    \begin{subfigure}{0.36\textwidth}
        \includegraphics[width=\textwidth]{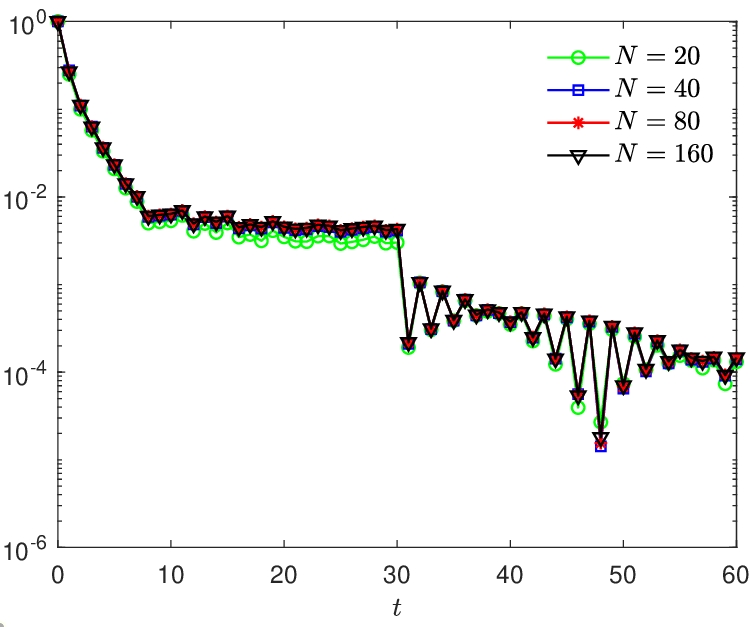}
        \caption{ $T=30$} 
    \end{subfigure} 
    \captionsetup{justification=centering}
    \caption{Example \ref{data_1d}: Time evolution of $||\varrho-\widehat{\varrho}||_{L^2}$ using meshes with $N$ elements. Left: $\Lambda_\varrho=1,\Lambda_u=2$, right: $\Lambda_\varrho=28,\Lambda_u=1000$, $\delta=1/10$. }
    \label{fig:L21d}
\end{figure}

The computational domain is set to be $\Omega = [0,1]$. The initial conditions of the observed system are given by
\begin{equation}\label{data_u_t1d} 
\varrho(x,0) = 11+0.2\sin(2\pi x), \quad u(x,0) = \sin(2\pi x), \quad f(x)=1.
\end{equation}
For the synchronised system, we take 
\begin{equation}\label{data_u1d}
    \widehat{\varrho}(x,0)  = 10, \quad \widehat u(x,0) = 0, \quad \widehat{f}(x)=1.
\end{equation}
We impose no-slip boundary conditions on the velocity, that is $u|_{\partial\Omega} = 0$. We compute the observed solution using SIPG method proposed in Section \ref{se:dg} on a refined mesh $N=320.$ 
We take the viscous parameter $\mu=10^{-1}$, interpolation parameter $\delta=1/10$, and test different choices of nudging parameters $\Lambda_\varrho,\Lambda_u$,
\begin{align*}
    & \Lambda_\varrho=1,\Lambda_u =1,\\
    & \Lambda_\varrho=1,\Lambda_u =2,\\
    & \Lambda_\varrho=2,\Lambda_u =5,\\
    & \Lambda_\varrho=4,\Lambda_u =20,\\
    & \Lambda_\varrho=28,\Lambda_u =1000.
\end{align*}
We calculate the synchronised system over $[0,T^+]$, whereas the nudging term is active only over $[0,T]$. We set $T^+=2T$ and calculate the errors of  $||\varrho-\widehat{\varrho}||_{L^{\infty}(T,2T;L^2(\Omega))}, ||\varrho u-\widehat{\varrho} \widehat{u}||_{L^{\infty}(T,2T;L^2(\Omega))}$ for different choices of $\Lambda_\varrho,\Lambda_u$. The corresponding results for different $T$ are listed in Table \ref{ta:da1d}. Fig.~\ref{fig:da1d} shows the $L^2$ errors of density over time $[0,2T]$ with different choices of nudging parameters $\Lambda_\varrho,\Lambda_u$. The $L^2$ errors of density with different mesh sizes are displayed in Fig. \ref{fig:L21d}. 

We observe that even if the initial values are completely different, the synchronised solution is successfully driven toward the observed solution through the nudging term. Furthermore, as shown in Fig.~\ref{fig:da1d}, the error between the synchronised and observed solutions over the assimilation interval $[0,T]$ increases with the nudging parameters $\Lambda_\varrho,\Lambda_u$. Nevertheless, after the nudging term is switched off at time $T$, the synchronised solution still approximates the observed solution,  indicating that synchronisation is preserved even without further nudging. This synchronisation behaviour demonstrates the efficiency of the CDA procedure.

\begin{table}[htb!]
    \centering 
    \footnotesize
    \caption{Example \ref{data_1d}: $L^{\infty}(T,2T;L^2(\Omega))$ norm of  the errors for the density and momentum, $\delta=1/10$. }\label{ta:da1d}
    \begin{tabular}{c c c c c c c c c c}
    \toprule
    \multirow{2}{*}{$\Lambda$} &\multirow{2}{*}{$N$}  & \multicolumn{2}{c}{$T=5$} & \multicolumn{2}{c}{$T=10$} & \multicolumn{2}{c}{$T=20$} &  \multicolumn{2}{c}{$T=30$}\\
     \cmidrule(lr){3-4}  \cmidrule(lr){5-6} \cmidrule(lr){7-8} \cmidrule(lr){9-10}
     ~ & ~ &   \multicolumn{1}{c}{$\varrho$}&\multicolumn{1}{c}{$ \varrho u $} & \multicolumn{1}{c}{$\varrho$}&\multicolumn{1}{c}{$ \varrho u $}& \multicolumn{1}{c}{$\varrho$}&\multicolumn{1}{c}{$ \varrho u $} & \multicolumn{1}{c}{$\varrho$}&\multicolumn{1}{c}{$ \varrho u $}\\
     \midrule 
     \multirow{4}{*}{\makecell{$\Lambda_\varrho=1$\\$\Lambda_u =1$}}&  20  & 9.67E-03 & 2.75E-02 & 9.57E-04 & 4.49E-03 & 1.61E-04 & 6.93E-04 & 4.62E-05 & 2.84E-04 \\
     & 40  & 8.68E-03 & 2.20E-02 & 7.50E-04 & 3.53E-03 & 1.50E-04 & 6.49E-04 & 4.94E-05 & 3.06E-04 \\
     & 80  & 8.53E-03 & 2.12E-02 & 7.33E-04 & 3.45E-03 & 1.49E-04 & 6.45E-04 & 4.96E-05 & 3.08E-04 \\
     & 160 & 8.50E-03 & 2.11E-02 & 7.38E-04 & 3.48E-03 & 1.50E-04 & 6.48E-04 & 4.93E-05 & 3.08E-04\\  
     \midrule 
     \multirow{4}{*}{\makecell{$\Lambda_\varrho=1$\\$\Lambda_u =2$}}&  20  & 8.46E-03 & 2.30E-02 & 8.98E-04 & 4.20E-03 & 1.53E-04 & 6.67E-04 & 4.69E-05 & 2.85E-04 \\
     & 40  & 7.73E-03 & 1.66E-02 & 7.53E-04 & 3.55E-03 & 1.46E-04 & 6.35E-04 & 4.91E-05 & 3.04E-04 \\
     & 80  & 7.65E-03 & 1.59E-02 & 7.42E-04 & 3.50E-03 & 1.45E-04 & 6.32E-04 & 4.93E-05 & 3.06E-04 \\
     & 160 & 7.64E-03 & 1.59E-02 & 7.46E-04 & 3.52E-03 & 1.46E-04 & 6.34E-04 & 4.91E-05 & 3.06E-04 \\  
     \midrule 
     \multirow{4}{*}{\makecell{$\Lambda_\varrho=2$\\$\Lambda_u =5$}}& 20  & 4.12E-03 & 2.14E-02 & 8.58E-04 & 4.03E-03 & 2.12E-04 & 1.03E-03 & 1.35E-04 & 6.91E-04 \\
     & 40  & 3.41E-03 & 1.75E-02 & 7.84E-04 & 3.73E-03 & 2.09E-04 & 1.03E-03 & 1.37E-04 & 7.17E-04 \\
     & 80  & 3.31E-03 & 1.72E-02 & 7.78E-04 & 3.71E-03 & 2.08E-04 & 1.03E-03 & 1.37E-04 & 7.21E-04 \\
     & 160 & 3.30E-03 & 1.72E-02 & 7.80E-04 & 3.72E-03 & 2.08E-04 & 1.03E-03 & 1.37E-04 & 7.21E-04 \\  
     \midrule 
     \multirow{4}{*}{\makecell{$\Lambda_\varrho=4$\\$\Lambda_u =20$}}& 20  & 3.93E-03 & 2.04E-02 & 9.04E-04 & 4.48E-03 & 3.97E-04 & 1.79E-03 & 4.28E-04 & 1.94E-03 \\
     & 40  & 3.68E-03 & 1.83E-02 & 8.93E-04 & 4.39E-03 & 3.94E-04 & 1.78E-03 & 4.29E-04 & 1.95E-03 \\
     & 80  & 3.65E-03 & 1.82E-02 & 8.93E-04 & 4.39E-03 & 3.94E-04 & 1.78E-03 & 4.30E-04 & 1.95E-03 \\
     & 160 & 3.64E-03 & 1.82E-02 & 8.94E-04 & 4.39E-03 & 3.93E-04 & 1.78E-03 & 4.30E-04 & 1.95E-03\\  
     \midrule 
     \multirow{4}{*}{\makecell{$\Lambda_\varrho=28$\\$\Lambda_u =1000$}}& 20  & 2.12E-02 & 5.19E-02 & 5.35E-03 & 1.34E-02 & 3.51E-03 & 8.83E-03 & 3.02E-03 & 8.50E-03 \\
     & 40  & 2.35E-02 & 8.09E-02 & 6.28E-03 & 2.14E-02 & 4.43E-03 & 1.47E-02 & 4.14E-03 & 1.31E-02 \\
     & 80  & 2.37E-02 & 8.38E-02 & 6.40E-03 & 2.26E-02 & 4.56E-03 & 1.57E-02 & 4.29E-03 & 1.43E-02 \\
     & 160 & 2.37E-02 & 8.42E-02 & 6.40E-03 & 2.27E-02 & 4.57E-03 & 1.58E-02 & 4.31E-03 & 1.44E-02 \\  
    \bottomrule
    \end{tabular}
\end{table}

\subsubsection{Influence of the interpolation parameter}\label{sub:in}
\begin{figure}[!ht]
    \centering
    \begin{subfigure}{0.32\textwidth}
        \includegraphics[width=\textwidth]{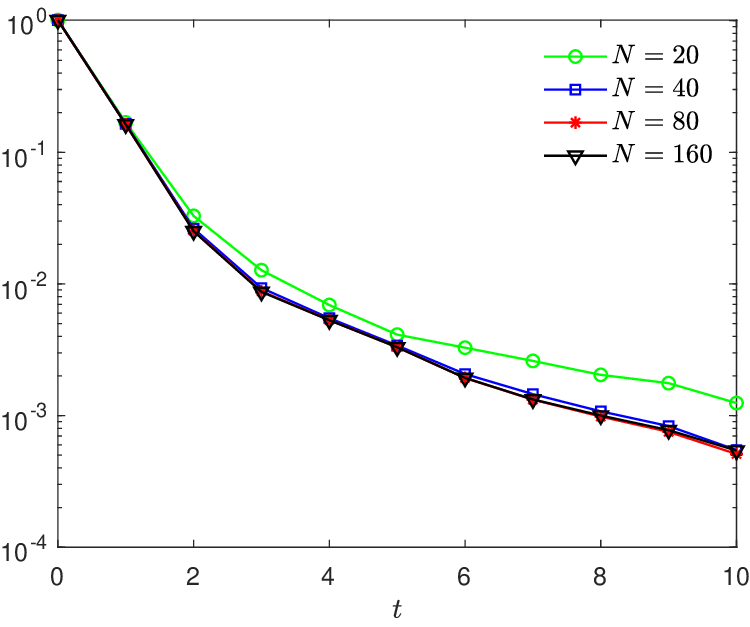}
        \caption{$\delta=1/10$, $T=5$} 
    \end{subfigure} 
    \hfill
    \begin{subfigure}{0.32\textwidth}
        \includegraphics[width=\textwidth]{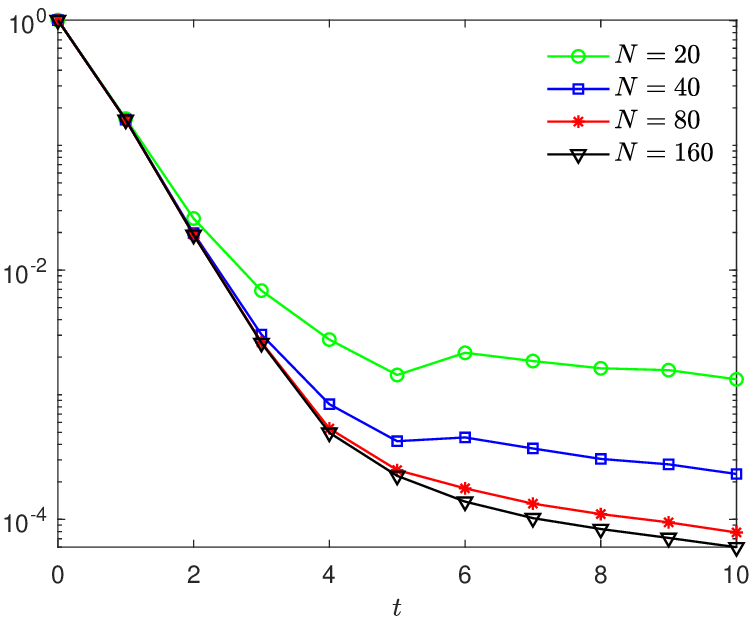}
        \caption{$\delta=1/40$, $T=5$} 
    \end{subfigure} 
    \hfill
    \begin{subfigure}{0.32\textwidth}
        \includegraphics[width=\textwidth]{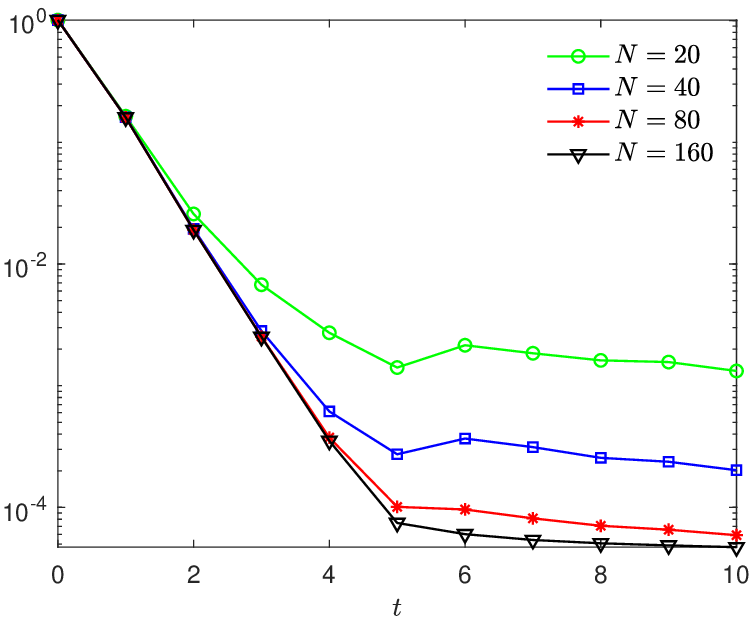}
        \caption{$\delta=1/80$, $T=5$} 
    \end{subfigure}  

    \begin{subfigure}{0.32\textwidth}
        \includegraphics[width=\textwidth]{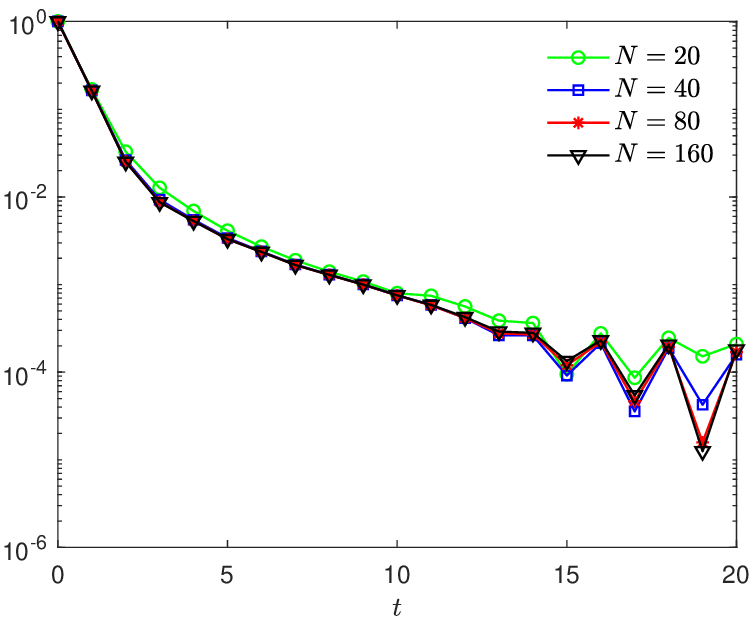}
        \caption{$\delta=1/10$, $T=10$} 
    \end{subfigure} 
    \hfill
    \begin{subfigure}{0.32\textwidth}
        \includegraphics[width=\textwidth]{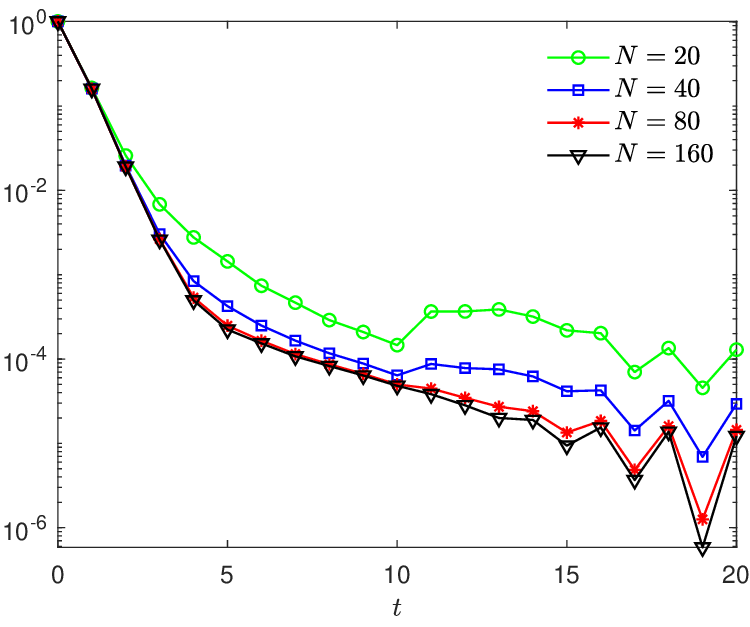}
        \caption{$\delta=1/40$, $T=10$} 
    \end{subfigure} 
    \hfill
    \begin{subfigure}{0.32\textwidth}
        \includegraphics[width=\textwidth]{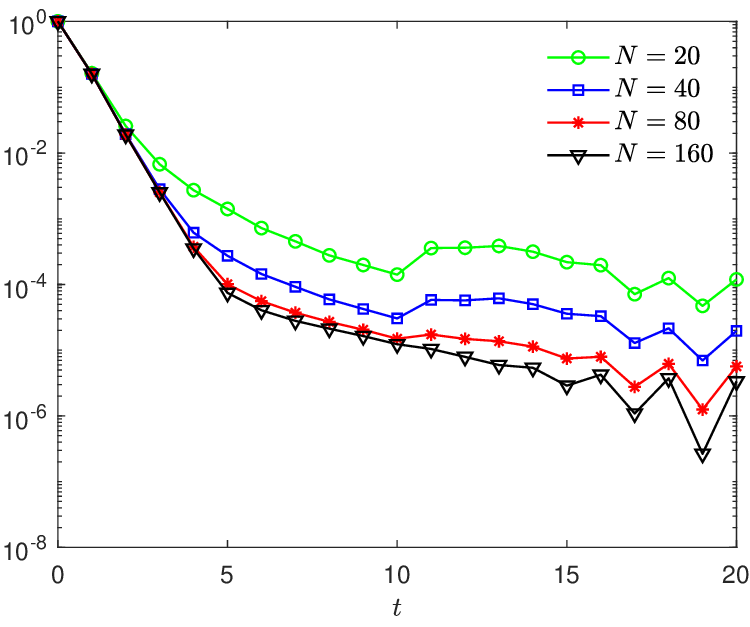}
        \caption{$\delta=1/80$, $T=10$} 
    \end{subfigure} 
  
    \begin{subfigure}{0.32\textwidth}
        \includegraphics[width=\textwidth]{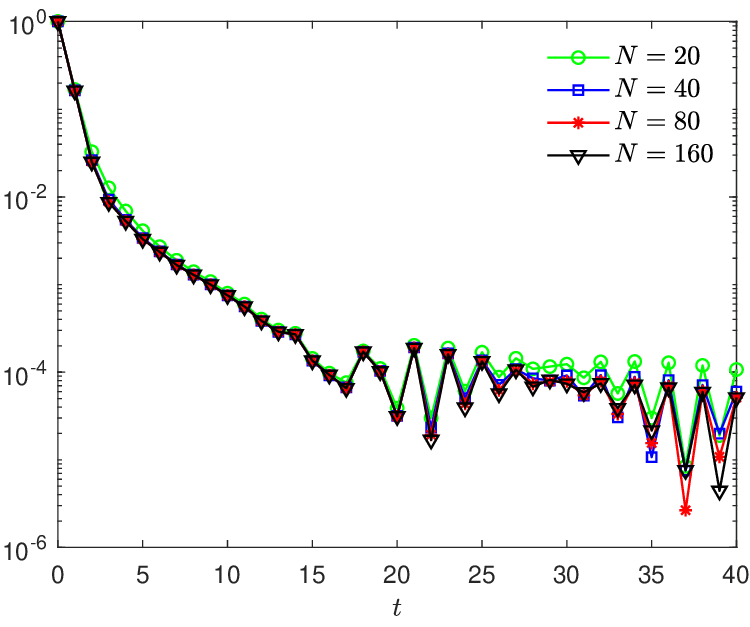}
        \caption{$\delta=1/10$, $T=20$} 
    \end{subfigure} 
    \hfill
    \begin{subfigure}{0.32\textwidth}
        \includegraphics[width=\textwidth]{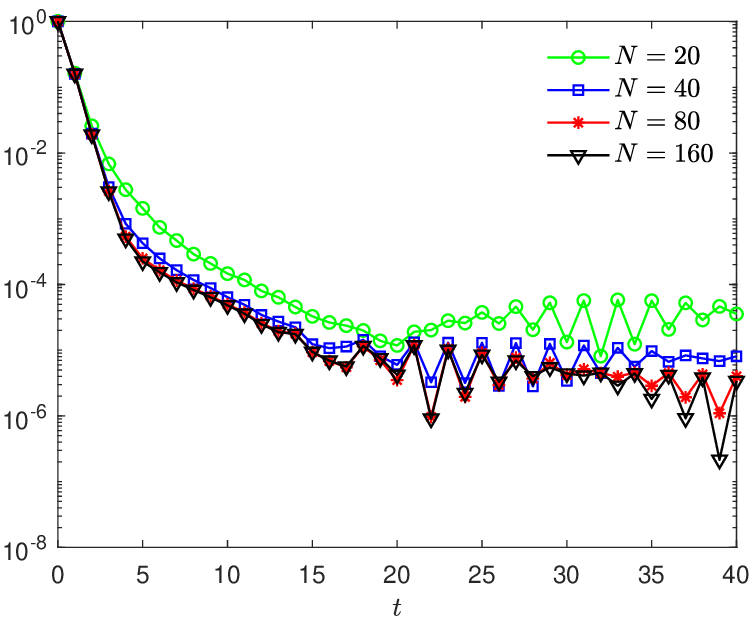}
        \caption{$\delta=1/40$, $T=20$} 
    \end{subfigure} 
    \hfill
    \begin{subfigure}{0.32\textwidth}
        \includegraphics[width=\textwidth]{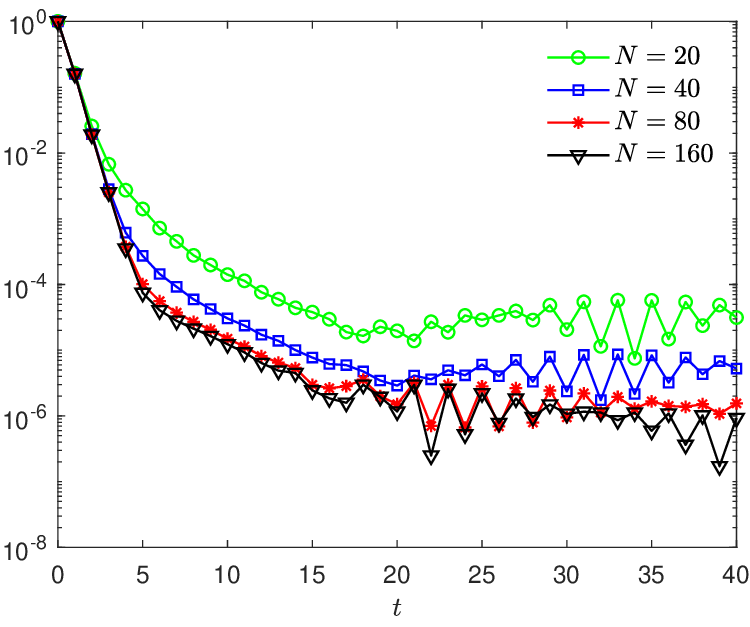}
        \caption{$\delta=1/80$, $T=20$} 
    \end{subfigure} 

    \begin{subfigure}{0.32\textwidth}
        \includegraphics[width=\textwidth]{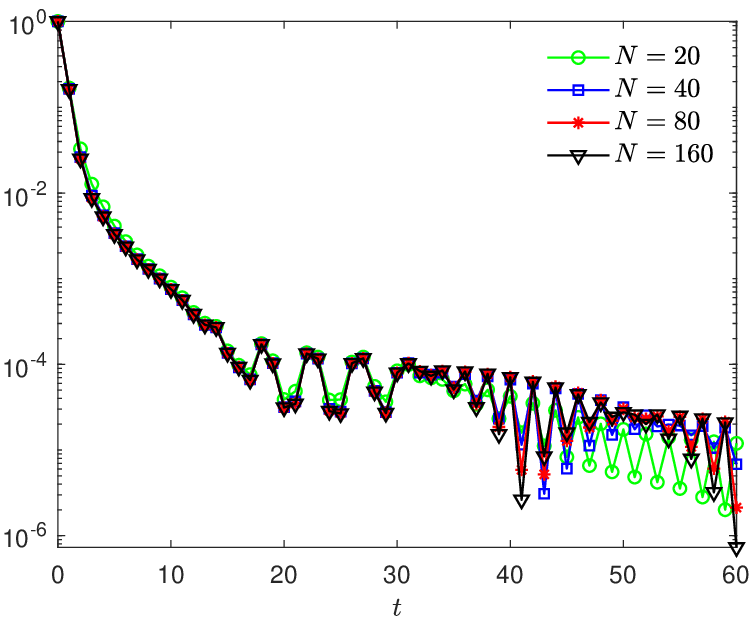}
        \caption{$\delta=1/10$, $T=30$} 
    \end{subfigure} 
    \hfill
    \begin{subfigure}{0.32\textwidth}
        \includegraphics[width=\textwidth]{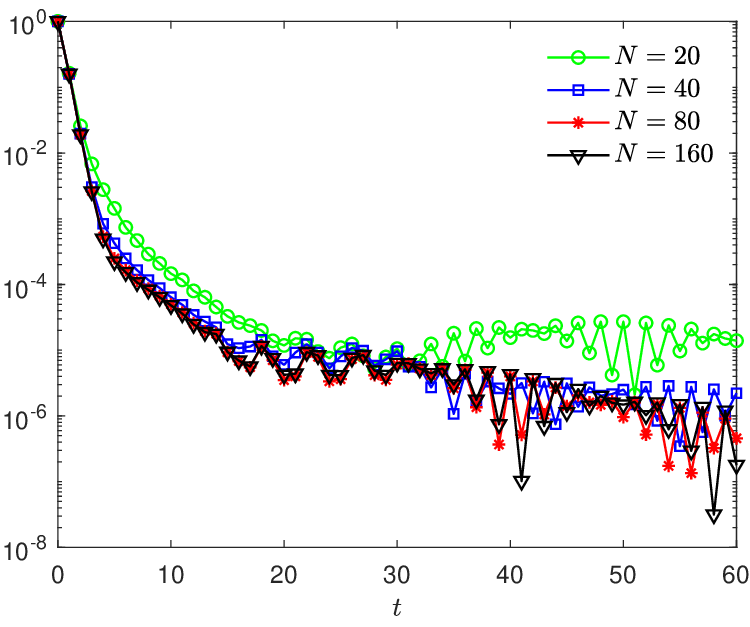}
        \caption{$\delta=1/40$, $T=30$} 
    \end{subfigure} 
    \hfill
    \begin{subfigure}{0.32\textwidth}
        \includegraphics[width=\textwidth]{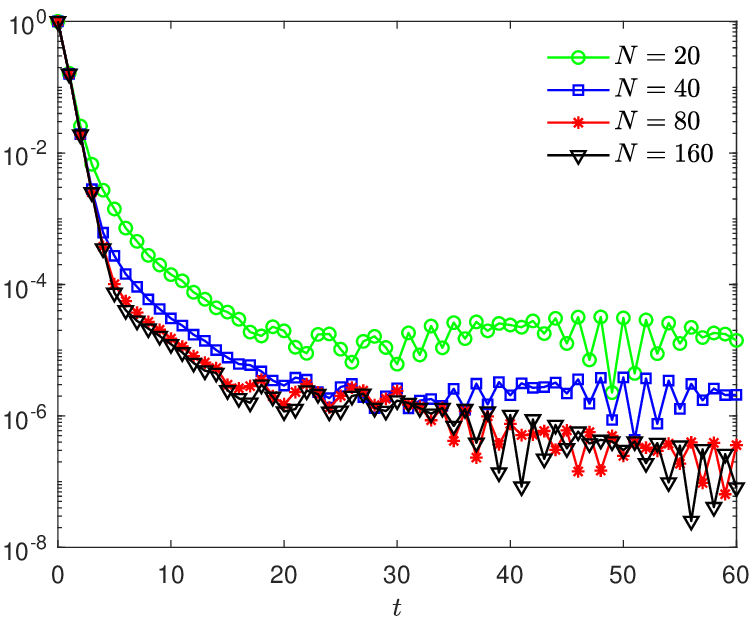}
        \caption{$\delta=1/80$, $T=30$} 
    \end{subfigure} 
    \captionsetup{justification=centering}
    \caption{Example \ref{data_1d}: Time evolution of $||\varrho-\widehat{\varrho}||_{L^2}$ using meshes with $N$ elements. Left: $\delta = 1/10$, middle: $\delta=1/40$, right: $\delta=1/80$, $\Lambda_\varrho=2,\Lambda_u=5$.}
    \label{fig:L5decom1d}
\end{figure}

In this series of numerical experiments, we study how the interpolation parameter affects error decay. We use the same setup and initial conditions as in the previous experiment, and, in addition to $\delta=1/10$, we also compare the results with $\delta=1/40$ and $ \delta=1/80$. We take the nudging parameters $\Lambda_\varrho=2,\Lambda_u =5$; the errors of $||\varrho-\widehat{\varrho}||_{L^{\infty}(T,2T;L^2(\Omega))}, ||\varrho u-\widehat{\varrho}\widehat{u}||_{L^{\infty}(T,2T;L^2(\Omega))}$ are listed in Table \ref{d_com}. We also illustrate the $L^2$ errors of the density over time for different interpolation parameters $\delta$; the corresponding results with different mesh sizes are displayed in Fig. \ref{fig:L5decom1d}. We observe that the synchronisation error decreases as the interpolation parameter $\delta$ decreases. This behaviour shows that finer resolution of observation improves  the quality of the assimilated information and leads to a more accurate synchronisation with the observed solution.

\begin{table}[htb!]
        \centering
        \footnotesize
        \caption{Example \ref{data_1d}: $\Lambda_\varrho=2,\Lambda_u =5$, $L^{\infty}(T,2T;L^2(\Omega))$ norm of the errors for the density and momentum. }\label{d_com}
        \begin{tabular}{c c c c c c c c c c}
        \toprule
        \multirow{2}{*}{$\delta$} &\multirow{2}{*}{$N$}  & \multicolumn{2}{c}{$T=5$} & \multicolumn{2}{c}{$T=10$} & \multicolumn{2}{c}{$T=20$} &  \multicolumn{2}{c}{$T=30$}\\
         \cmidrule(lr){3-4}  \cmidrule(lr){5-6} \cmidrule(lr){7-8} \cmidrule(lr){9-10}
         ~ & ~ &   \multicolumn{1}{c}{$\varrho$}&\multicolumn{1}{c}{$ \varrho u $} & \multicolumn{1}{c}{$\varrho$}&\multicolumn{1}{c}{$ \varrho u $}& \multicolumn{1}{c}{$\varrho$}&\multicolumn{1}{c}{$ \varrho u $} & \multicolumn{1}{c}{$\varrho$}&\multicolumn{1}{c}{$ \varrho u $}\\
         \midrule  
         \multirow{4}{*}{$1/10$}& 20  & 4.12E-03 & 2.14E-02 & 8.58E-04 & 4.03E-03 & 2.12E-04 & 1.03E-03 & 1.35E-04 & 6.91E-04 \\
         & 40  & 3.41E-03 & 1.75E-02 & 7.84E-04 & 3.73E-03 & 2.09E-04 & 1.03E-03 & 1.37E-04 & 7.17E-04 \\
         & 80  & 3.31E-03 & 1.72E-02 & 7.78E-04 & 3.71E-03 & 2.08E-04 & 1.03E-03 & 1.37E-04 & 7.21E-04 \\
         & 160 & 3.30E-03 & 1.72E-02 & 7.80E-04 & 3.72E-03 & 2.08E-04 & 1.03E-03 & 1.37E-04 & 7.21E-04 \\  
         \midrule
         \multirow{4}{*}{$1/40$}&  20  & 2.56E-03 & 1.25E-02 & 4.75E-04 & 2.17E-03 & 5.85E-05 & 2.62E-04 & 2.83E-05 & 1.27E-04 \\
         & 40  & 5.34E-04 & 2.67E-03 & 9.32E-05 & 4.34E-04 & 1.37E-05 & 6.40E-05 & 9.66E-06 & 3.91E-05 \\
         & 80  & 2.49E-04 & 1.26E-03 & 5.25E-05 & 2.49E-04 & 1.30E-05 & 6.28E-05 & 8.53E-06 & 4.14E-05 \\
         & 160 & 2.24E-04 & 1.12E-03 & 4.98E-05 & 2.37E-04 & 1.30E-05 & 6.41E-05 & 8.54E-06 & 4.42E-05 \\ 
         \midrule 
         \multirow{4}{*}{$1/80$}& 20  & 2.54E-03 & 1.24E-02 & 4.70E-04 & 2.14E-03 & 5.78E-05 & 2.59E-04 & 3.41E-05 & 1.53E-04 \\
         & 40  & 4.43E-04 & 2.15E-03 & 7.26E-05 & 3.33E-04 & 8.66E-06 & 3.88E-05 & 4.01E-06 & 1.80E-05 \\
         & 80  & 1.09E-04 & 5.06E-04 & 1.76E-05 & 8.29E-05 & 3.40E-06 & 1.58E-05 & 2.41E-06 & 9.82E-06 \\
         & 160 & 7.46E-05 & 2.95E-04 & 1.28E-05 & 6.11E-05 & 3.25E-06 & 1.55E-05 & 2.13E-06 & 1.00E-05  \\  
         \bottomrule
    \end{tabular}
\end{table}

\subsection{Two-dimensional test}\label{data_2d}
\begin{figure}[!ht]
    \centering
    \begin{subfigure}{0.325\textwidth}
        \includegraphics[width=\textwidth]{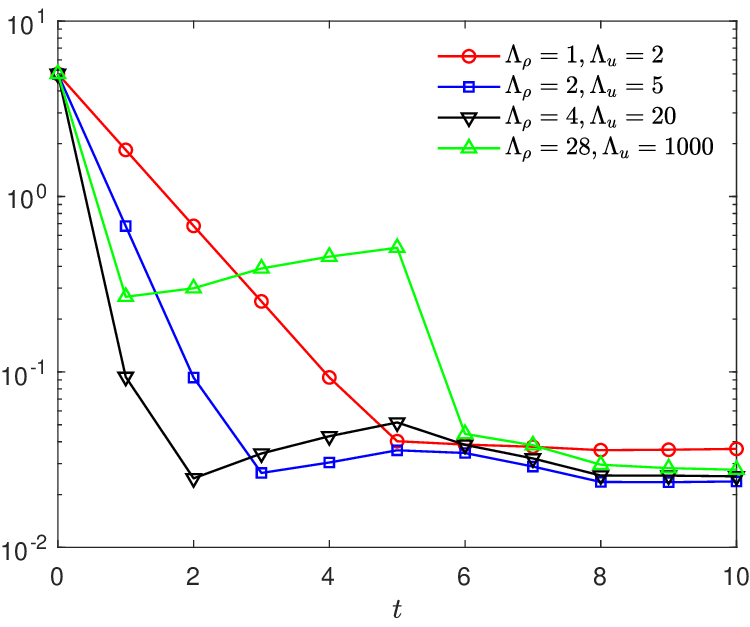}
        \caption{ $T=5$} 
    \end{subfigure}
    \hfill
    \begin{subfigure}{0.325\textwidth}
        \includegraphics[width=\textwidth]{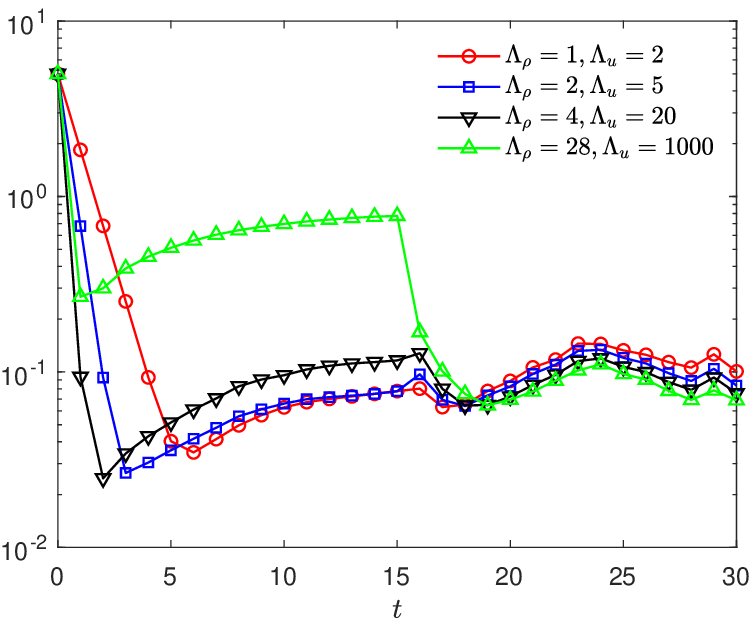}
        \caption{ $T=15$} 
    \end{subfigure}
    \hfill
    \begin{subfigure}{0.325\textwidth}
        \includegraphics[width=\textwidth]{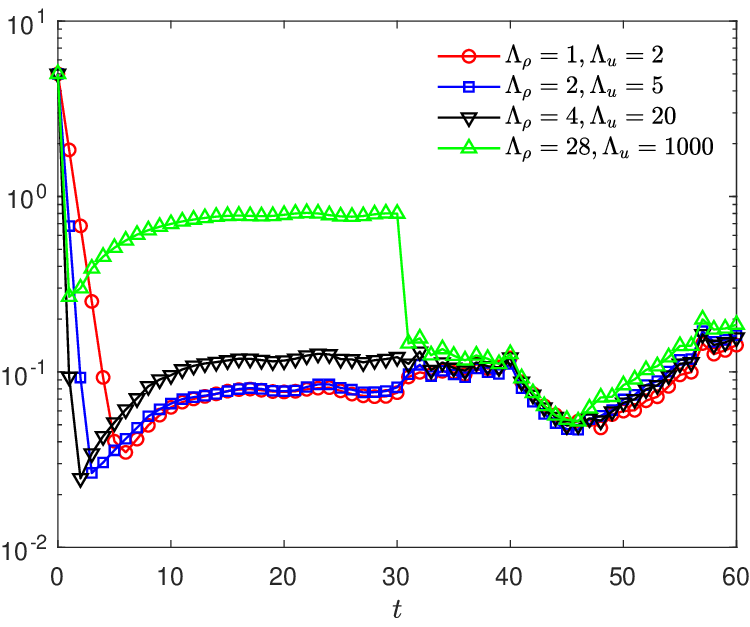}
        \caption{$T=30$} 
    \end{subfigure} 
   
    \captionsetup{justification=centering}
    \caption{Example \ref{data_2d}: Time evolution of $||\varrho-\widehat{\varrho}||_{L^2}$ using a mesh with $N_x=N_y=160$ elements and different choices of $\Lambda_\varrho,\Lambda_{\boldsymbol{u}}$. }
    \label{fig:da2d_f}
\end{figure}

\begin{figure}[!ht]
    \centering
    \begin{subfigure}{0.4\textwidth}
        \includegraphics[width=\textwidth]{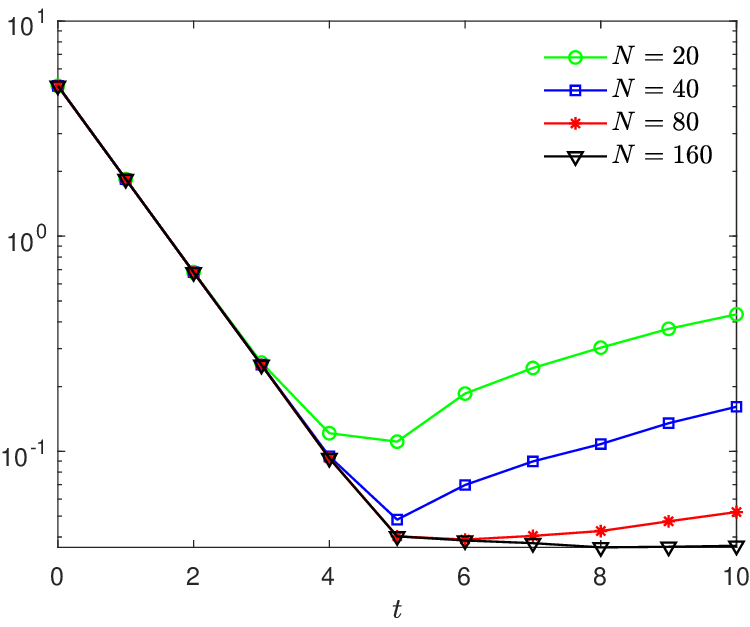}
        \caption{$T=5$} 
    \end{subfigure}
    \hfill
    \begin{subfigure}{0.4\textwidth}
        \includegraphics[width=\textwidth]{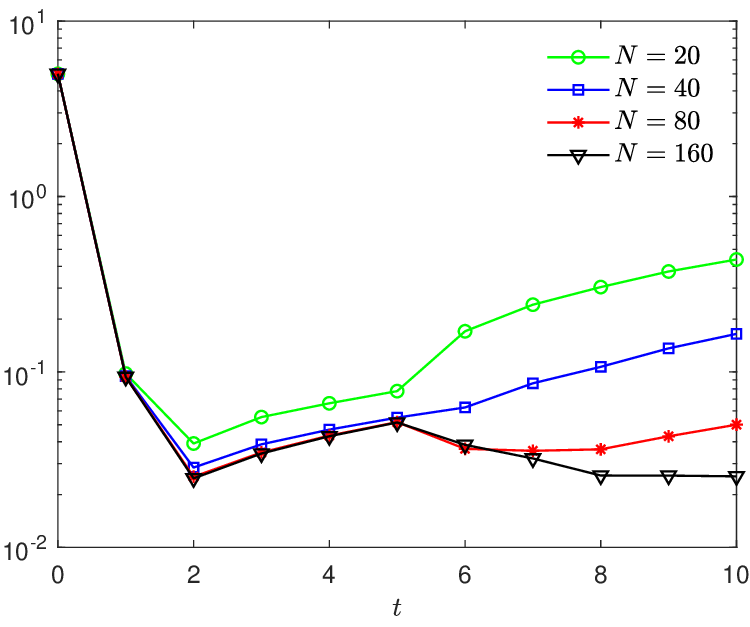}
        \caption{$T=5$} 
    \end{subfigure}

    \begin{subfigure}{0.4\textwidth}
        \includegraphics[width=\textwidth]{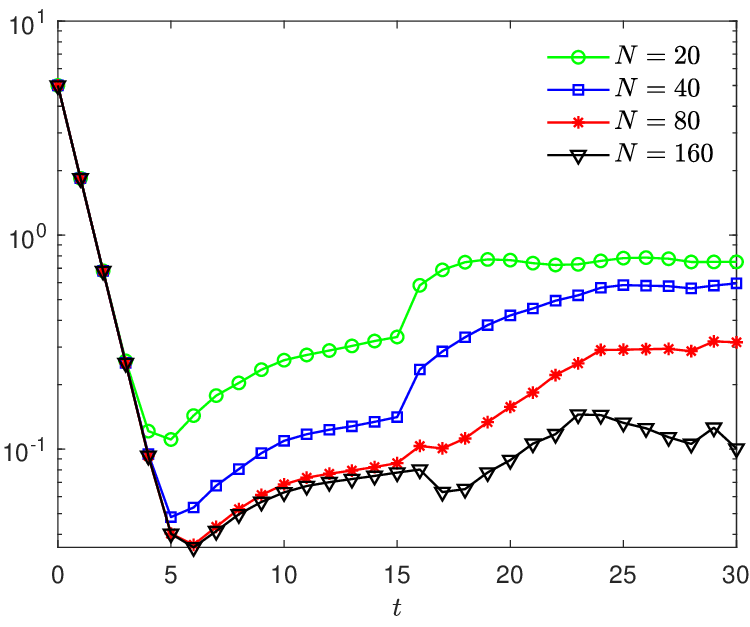}
        \caption{$T=15$} 
    \end{subfigure}
    \hfill
    \begin{subfigure}{0.4\textwidth}
        \includegraphics[width=\textwidth]{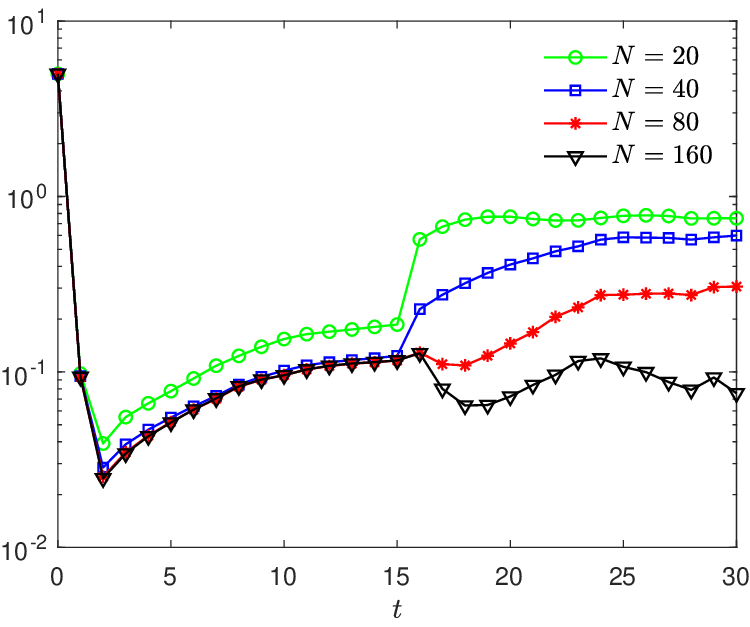}
        \caption{$T=15$} 
    \end{subfigure}

    \begin{subfigure}{0.4\textwidth}
        \includegraphics[width=\textwidth]{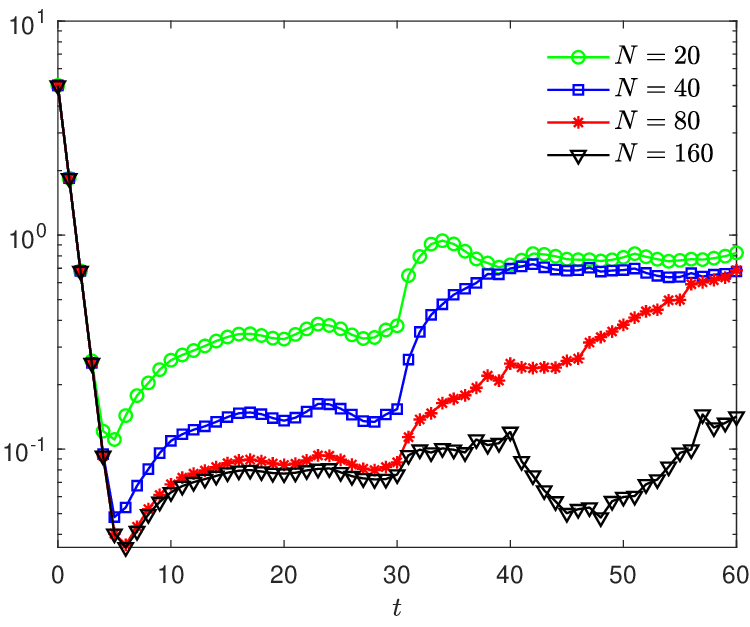}
        \caption{$T=30$}
    \end{subfigure}
    \hfill
    \begin{subfigure}{0.4\textwidth}
        \includegraphics[width=\textwidth]{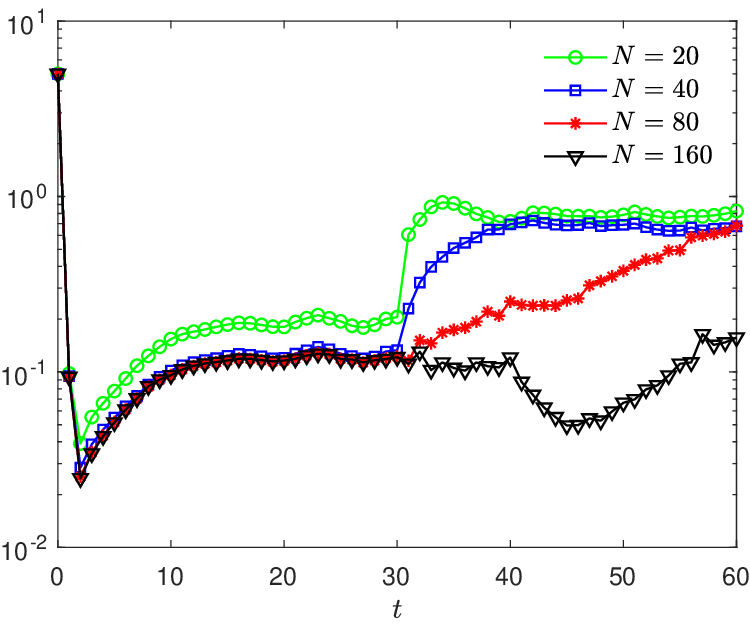}
        \caption{$T=30$} 
    \end{subfigure}
    \captionsetup{justification=centering}
    \caption{Example \ref{data_2d}: Time evolution of $||\varrho-\widehat{\varrho}||_{L^2}$ using meshes with $N$ elements. Left: $\Lambda_\varrho=1,\Lambda_{\boldsymbol{u}}=2$, right: $\Lambda_\varrho=4,\Lambda_{\boldsymbol{u}}=20$.  }
    \label{fig:L2d_f}
\end{figure}

In this experiment, we consider two-dimensional data for the observed system with a non-zero external force $\boldsymbol f(x,y)=(-y,x)$. The observed system is initialised by
\begin{equation}\label{data_u_t2d_force}
    \begin{aligned}
        &\varrho(x,y,0) = 5+0.2\sin(2\pi x)\sin(2\pi y), \quad f_1(x,y)=-y,\ f_2(x,y)=x, \\
        &u(x,y,0) = (\sin(2\pi x))^2\sin(2\pi y)\cos(2\pi y),\ v(x,y,0) = -\sin(2\pi x)\cos(2\pi x)(\sin(2\pi y))^2,   
    \end{aligned}
\end{equation}
whereas the synchronised system starts from the distinct initial conditions 
\begin{equation}\label{data_u2d_force}
        \widehat{\varrho}(x,y,0)  = 10, \ \widehat{f}_1(x,y)=-y, \ \widehat{f}_2(x,y)=x, \ \widehat u(x,y,0) = x(1-x)y(1-y),\ \widehat v(x,y,0) = 0.
\end{equation}
No-slip boundary conditions for the velocity are imposed on the boundary of the computational domain $\Omega = [0,1]\times[0,1]$. The observed solution is calculated on a refined mesh $N_x=N_y=320$.
We take the viscous parameters $\mu=0.01, \lambda = \mu/3$ and the interpolation parameter $\delta=1/10$.  The following choices of nudging parameters $\Lambda_\varrho$, $\Lambda_{\boldsymbol{u}}$ are considered: 
\begin{align*}
    & \Lambda_\varrho=1,\Lambda_{\boldsymbol{u}} =2,\\
    & \Lambda_\varrho=2,\Lambda_{\boldsymbol{u}} =5,\\
    & \Lambda_\varrho=4,\Lambda_{\boldsymbol{u}} =20,\\
    & \Lambda_\varrho=28,\Lambda_{\boldsymbol{u}} =1000.
\end{align*}
We simulate the synchronised system over time interval $[0,2T]$. The time $T$ coincides with the end of the assimilation interval $[0,T]$, during which the nudging term is active. In the time interval $[T,2T]$ we compute the system behaviour after the nudging is withdrawn. The errors of  $||\varrho-\widehat{\varrho}||_{L^{\infty}(T,2T;L^2(\Omega))}, ||\varrho \boldsymbol{u}-\widehat{\varrho} \widehat{\boldsymbol{u}}||_{L^{\infty}(T,2T;L^2(\Omega))}$ under different choices of $\Lambda_\varrho,\Lambda_{\boldsymbol{u}}$ are presented in Table \ref{ta:da2d_f}. Time evolution of the $L^2$ errors of the density for different nudging parameters and mesh sizes are shown in Figs.\ref{fig:da2d_f} and \ref{fig:L2d_f}, respectively. As in the one-dimensional case, the two-dimensional simulations show that data assimilation substantially reduces the initial discrepancy, while the subsequent error evolution depends on the nudging parameters. Larger nudging parameters do not necessarily yield smaller errors and can produce even larger density errors.

\begin{figure}[!ht]
    \centering
    \begin{subfigure}{0.31\textwidth} 
        \includegraphics[width=\textwidth]{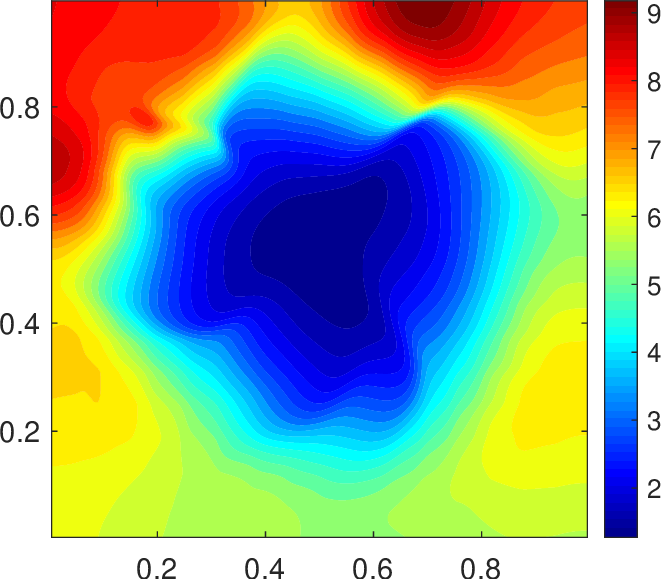}
        \caption{density} 
    \end{subfigure} 
    \begin{subfigure}{0.325\textwidth} 
        \includegraphics[width=\textwidth]{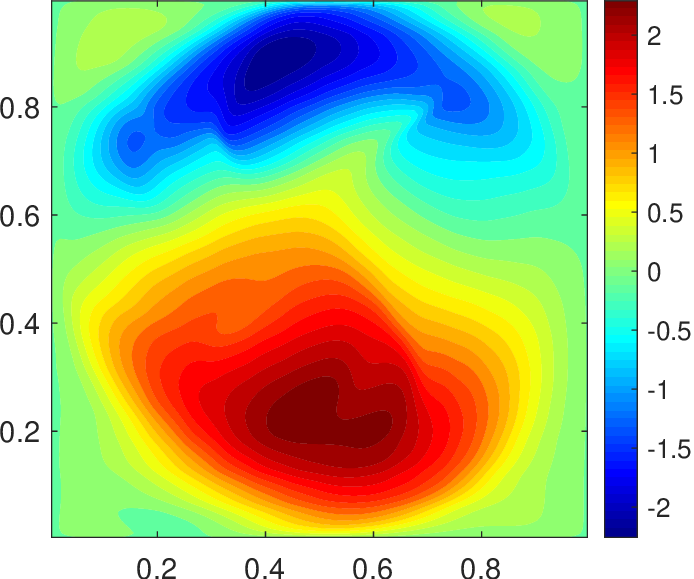}
        \caption{velocity $u$} 
    \end{subfigure} 
    \begin{subfigure}{0.325\textwidth} 
        \includegraphics[width=\textwidth]{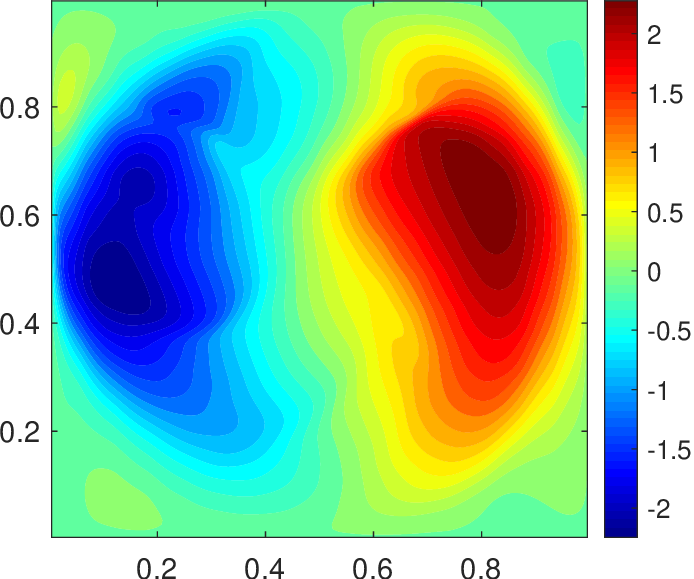}
        \caption{velocity $v$} 
    \end{subfigure}
 
    \begin{subfigure}{0.325\textwidth}
        \includegraphics[width=\textwidth]{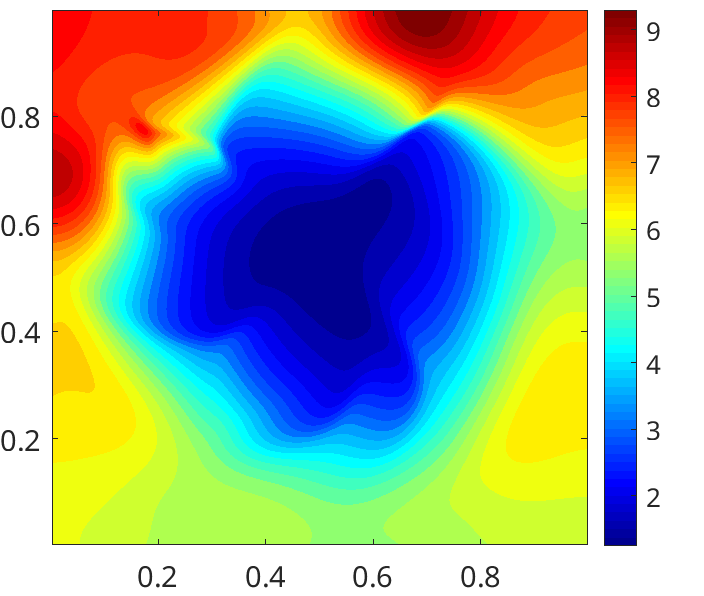}
        \caption{density} 
    \end{subfigure} 
    \begin{subfigure}{0.325\textwidth}
        \includegraphics[width=\textwidth]{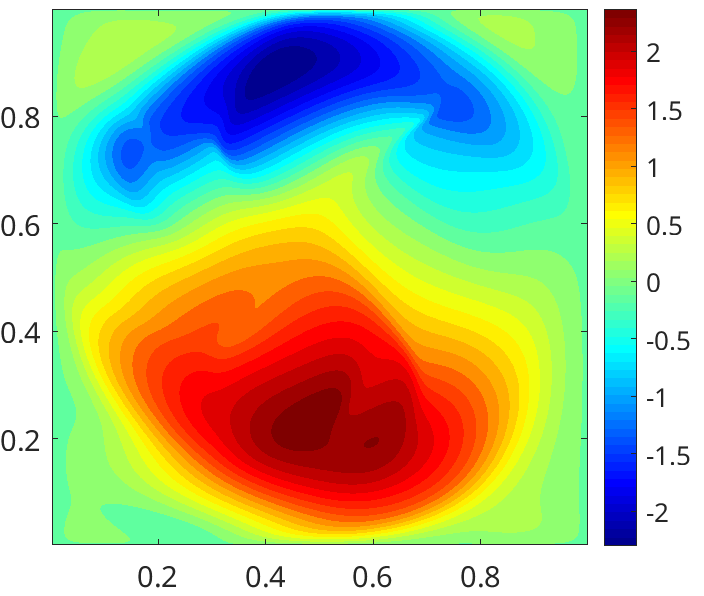}
        \caption{velocity $u$} 
    \end{subfigure} 
    \begin{subfigure}{0.325\textwidth}
        \includegraphics[width=\textwidth]{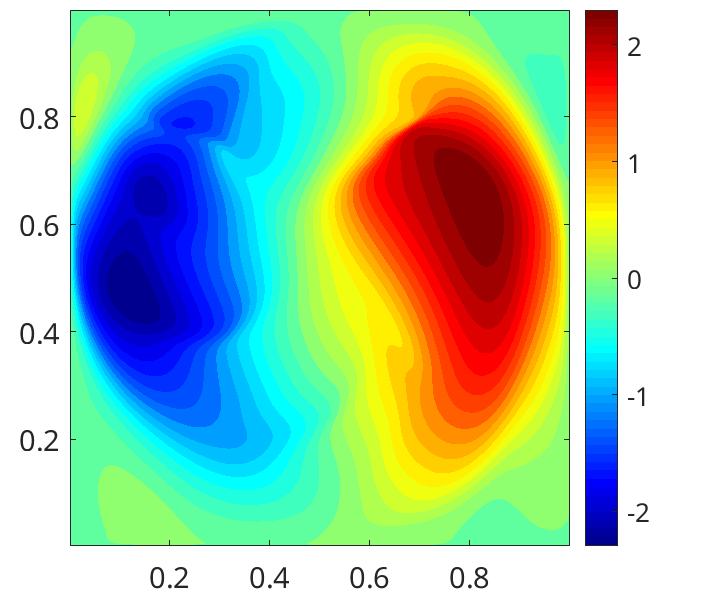}
        \caption{velocity $v$} 
    \end{subfigure}
    \captionsetup{justification=centering}
    \caption{Example \ref{data_2d}: Numerical solutions for the density and velocity at $T=30$. Top row: synchronised solution with $\Lambda_\varrho=1,\Lambda_{\boldsymbol{u}}=2$, bottom row: reference solutions of the observed system.}
    \label{fig:c2_30s_f}
\end{figure}

\begin{figure}[!ht]
    \centering
    \begin{subfigure}{0.31\textwidth}
        \includegraphics[width=\textwidth]{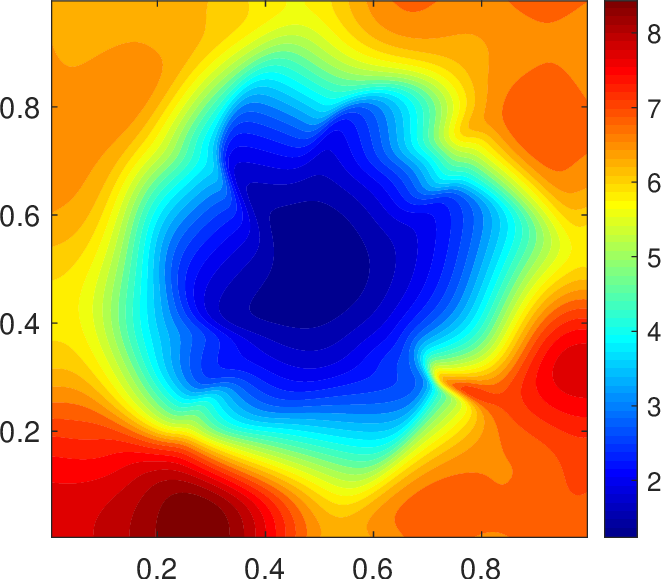}
        \caption{density} 
    \end{subfigure} 
    \begin{subfigure}{0.325\textwidth}
        \includegraphics[width=\textwidth]{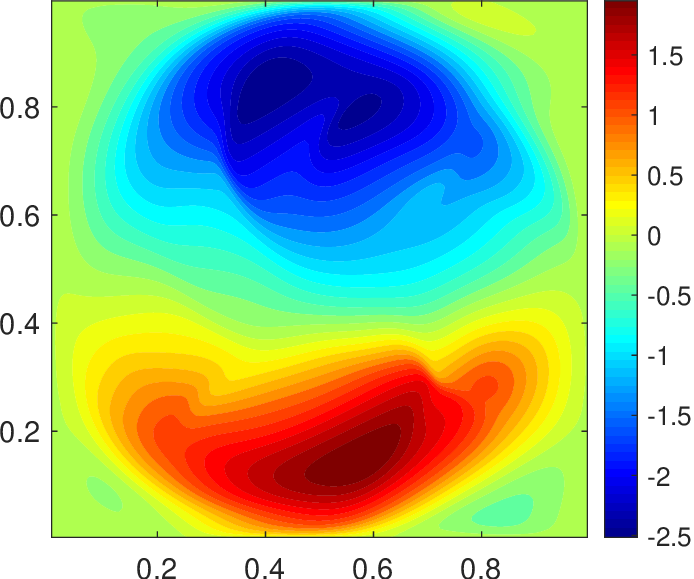}
        \caption{velocity $u$} 
    \end{subfigure} 
    \begin{subfigure}{0.315\textwidth}
        \includegraphics[width=\textwidth]{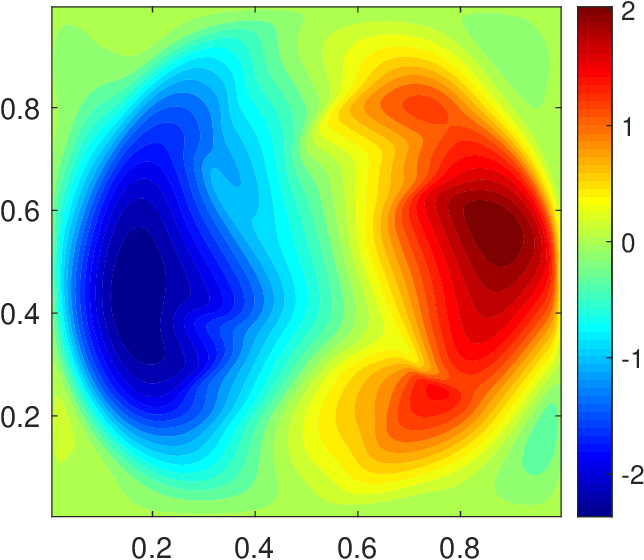}
        \caption{velocity $v$} 
    \end{subfigure}

    \begin{subfigure}{0.325\textwidth}
        \includegraphics[width=\textwidth]{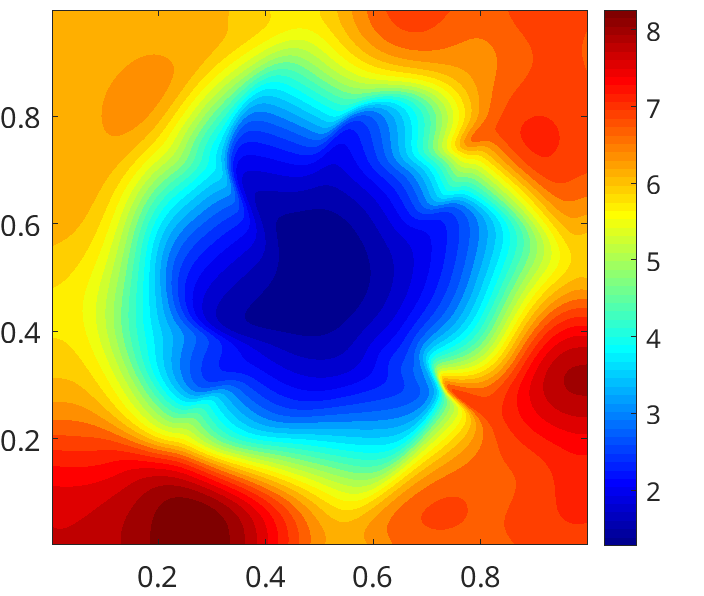}
        \caption{density} 
    \end{subfigure} 
    \begin{subfigure}{0.325\textwidth}
        \includegraphics[width=\textwidth]{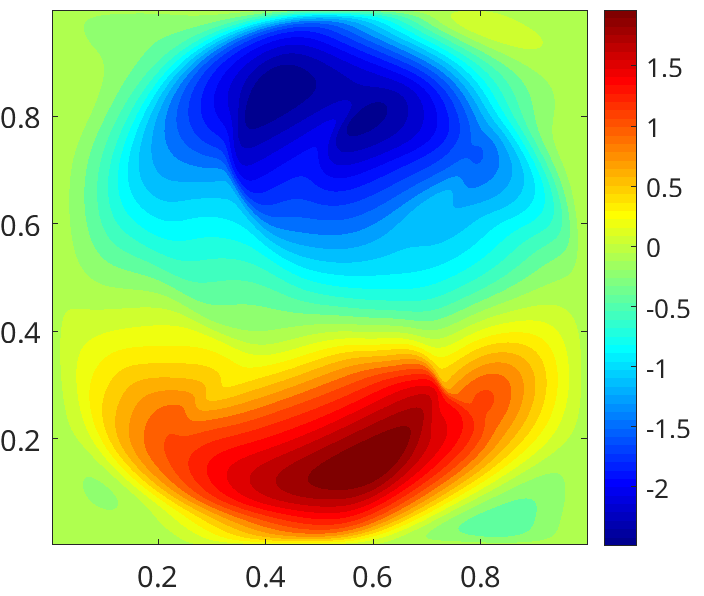}
        \caption{velocity $u$} 
    \end{subfigure} 
    \begin{subfigure}{0.325\textwidth}
        \includegraphics[width=\textwidth]{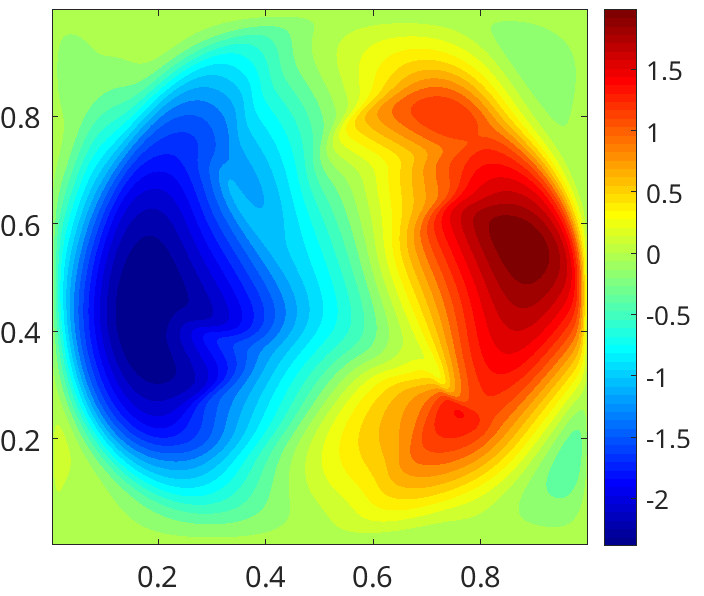}
        \caption{velocity $v$} 
    \end{subfigure}
    \captionsetup{justification=centering}
    \caption{Example \ref{data_2d}: Numerical solutions for the density and velocity at $2T$. Top row: synchronised solution with $\Lambda_\varrho=1,\Lambda_{\boldsymbol{u}}=2$, bottom row: reference solutions of the observed system.}
    \label{fig:c2_60s_f}
\end{figure}

To visualise the synchronisation behaviour and the subsequent predictive evolution after the nudging term is removed more clearly, we compare the synchronised density and velocity fields with those of the observed system. The results at $T=30$ and $2T=60$ are presented in Figs. \ref{fig:c2_30s_f} and \ref{fig:c2_60s_f}, respectively. The contour plots show similar spatial patterns at both times, indicating that the synchronised solution captures the main flow structures and their subsequent evolution after the nudging terms are removed.

\begin{table}[htb!]
    \centering 
    \caption{Example \ref{data_2d}: $L^{\infty}(T,2T;L^2(\Omega))$ norm of the errors for the density and momentum, $\delta=1/10$. }\label{ta:da2d_f}
    \begin{tabular}{c c c c c c c c }
    \toprule
    \multirow{2}{*}{$\Lambda$} &\multirow{2}{*}{$N_x\times N_y$}  & \multicolumn{2}{c}{$T=5$} & \multicolumn{2}{c}{$T=15$} &   \multicolumn{2}{c}{$T=30$}\\
     \cmidrule(lr){3-4}  \cmidrule(lr){5-6} \cmidrule(lr){7-8} 
     ~ & ~ &   \multicolumn{1}{c}{$\varrho$}&\multicolumn{1}{c}{$ \varrho \boldsymbol{u} $} & \multicolumn{1}{c}{$\varrho$}&\multicolumn{1}{c}{$ \varrho \boldsymbol{u} $}& \multicolumn{1}{c}{$\varrho$}&\multicolumn{1}{c}{$ \varrho \boldsymbol{u} $} \\
     \midrule
     \multirow{4}{*}{\makecell{$\Lambda_\varrho=1$\\$\Lambda_u =2$}}& 20$\times$20  &  4.33E-01 & 1.85E+00 & 8.08E-01 & 2.74E+00 & 9.65E-01 & 2.95E+00\\
     & 40$\times$40  & 1.61E-01 & 6.40E-01 & 6.11E-01 & 1.83E+00 & 7.34E-01 & 2.13E+00 \\
     & 80$\times$80  & 5.22E-02 & 1.47E-01 & 3.43E-01 & 8.60E-01 & 7.01E-01 & 2.03E+00 \\
     & 160$\times$160 & 4.16E-02 & 1.37E-01 & 1.63E-01 & 3.69E-01 & 1.81E-01 & 4.01E-01 \\  
     \midrule 
     \multirow{4}{*}{\makecell{$\Lambda_\varrho=2$\\$\Lambda_u =5$}}& 20$\times$20  & 4.37E-01 & 1.87E+00  & 8.08E-01 & 2.74E+00 & 9.65E-01 & 2.95E+00 \\
     & 40$\times$40  & 1.64E-01 & 6.75E-01 & 6.13E-01 & 1.84E+00 & 7.34E-01 & 2.13E+00 \\
     & 80$\times$80  & 4.85E-02 & 2.23E-01 & 3.38E-01 & 8.43E-01 & 7.03E-01 & 2.03E+00\\
     & 160$\times$160 & 4.04E-02 & 2.25E-01 & 1.47E-01 & 3.70E-01 & 2.06E-01 & 4.61E-01 \\  
     \midrule 
     \multirow{4}{*}{\makecell{$\Lambda_\varrho=4$\\$\Lambda_u =20$}}& 20$\times$20    & 4.37E-01 & 1.87E+00 & 8.08E-01 & 2.74E+00 & 9.64E-01 & 2.95E+00 \\
     & 40$\times$40  & 1.65E-01 & 6.77E-01 & 6.15E-01 & 1.85E+00 & 7.34E-01 & 2.13E+00\\
     & 80$\times$80  & 5.17E-02 & 3.47E-01 & 3.30E-01 & 8.71E-01 & 6.97E-01 & 2.01E+00\\
     & 160$\times$160 & 5.25E-02 & 3.69E-01 & 1.81E-01 & 5.88E-01 & 2.00E-01 & 5.88E-01\\  
     \midrule 
     \multirow{4}{*}{\makecell{$\Lambda_\varrho=28$\\$\Lambda_u =1000$}}& 20$\times$20    & 4.37E-01 & 1.87E+00 & 8.08E-01 & 2.74E+00 & 9.63E-01 & 2.95E+00\\
     & 40$\times$40  & 4.79E-01 & 7.43E-01 & 7.13E-01 & 1.85E+00 & 7.34E-01 & 2.13E+00 \\
     & 80$\times$80  & 5.16E-01 & 7.86E-01 & 7.77E-01 & 1.23E+00 & 7.99E-01 & 2.04E+00 \\
     & 160$\times$160 & 5.13E-01 & 8.21E-01 & 7.79E-01 & 1.31E+00 & 8.02E-01 & 1.32E+00  \\  
    \bottomrule
    \end{tabular}
\end{table}

\section{Conclusion}\label{se:co}
In this paper, we studied the CDA technique for the compressible Navier-Stokes equations. Through rigorous theoretical analysis, we proved that the numerical solutions of the semi-discrete DG scheme for the synchronised system get close to the regular solution of the observed system, the Navier-Stokes equations. To this end, suitably chosen nudging parameters satisfying \eqref{cond nudging} are considered. Numerical simulations based on SIPG spatial discretisation together with IMEX-RK temporal discretisation further illustrate the synchronisation behaviour and demonstrate the effectiveness of the proposed CDA algorithm. 

\appendix
\section{Preliminary estimates}
In this section, we present the results required in our rigorous analysis of the DG scheme. The relevant literature is cited wherever applicable, and we provide proofs for results that are not available in the literature for the DG methods. Analogous results are available in the first-order finite-volume context; see \cite{FeiLukMizShe}. 
\begin{proposition}[Discrete trace inequality]
    For $r_h \in \mathcal{W}_h^k$, $\mathcal{K} \in \mathcal{T}_h$, 
        \begin{equation}
        \label{disc trace ineq}
            \norm{r_h}_{L^p(\partial \mathcal{K})} \lesssim h^{-1/p} \norm{r_h}_{L^p(\mathcal{K})}, \quad 1 \leq p \leq \infty.
        \end{equation}
    \end{proposition}
    \begin{proof}
        See Lemma 1.52 in \cite{DiPietroErn}.
    \end{proof}
    \begin{proposition}[Weighted discrete Poincar\'{e} inequality]
    Let $f$ be piecewise $H^1$ on a quasi-uniform mesh, and let $\varrho_h \geq 0$ with $\int_\Omega \varrho_h \dx{} \geq c_M>0$ and $\int_\Omega \varrho_h^\gamma \dx{} \leq c_E$, $\gamma>1$. Then
    \begin{equation}
    \label{disc Poincare}
        \norm{f}_{L^2(\Omega)}^2 \leq c \left( \norm{\nabla_x f}_{L^2(\Omega)}^2 + \norm{f}_{J^2(\Omega)}^2 + \int_\Omega \varrho_h |f|^2 \dx{} \right), 
    \end{equation}
    where $c$ depends only on $|\Omega|, d, \gamma, c_M, c_E$, and the mesh regularity parameter.
    \end{proposition}
    \begin{proof}
    Let $c_f = |\Omega|^{-1}\int_\Omega f \dx{}$. The jumps of $f-c_f$ and $f$ coincide and $h_\sigma \simeq h$, so (1.9) in \cite{Brenner2003} gives $\norm{f-c_f}_{L^2(\Omega)}^2 \lesssim \norm{\nabla_x f}_{L^2(\Omega)}^2 + \norm{f}_{J^2(\Omega)}^2$ (for $d=1$ this follows from the fundamental theorem of calculus). Set $a = (2c_E/c_M)^{1/(\gamma-1)}$ and $T_a(\varrho_h)=\min\{\varrho_h,a\}$, cf. Theorem 17 in \cite{FeiLukMizShe}. Since $\varrho_h \le a^{1-\gamma}\varrho_h^\gamma$ on $\{\varrho_h\ge a\}$,
    \begin{equation*}
        \int_\Omega T_a(\varrho_h)\dx{} \ge c_M - a^{1-\gamma}\int_\Omega \varrho_h^\gamma \dx{} \ge \frac{c_M}{2}.
    \end{equation*}
    Using $T_a(\varrho_h)\le \varrho_h$ and $T_a(\varrho_h)\le a$, we obtain
    \begin{equation*}
        \frac{c_M}{2}|c_f| \le \Big|\int_\Omega T_a(\varrho_h) f \dx{}\Big| + \int_\Omega T_a(\varrho_h)|f-c_f|\dx{} \le (a|\Omega|)^{1/2}\Big(\int_\Omega \varrho_h|f|^2\dx{}\Big)^{1/2} + a|\Omega|^{1/2}\norm{f-c_f}_{L^2(\Omega)}.
    \end{equation*}
    The claim follows from $\norm{f}_{L^2(\Omega)}^2 \le 2\norm{f-c_f}_{L^2(\Omega)}^2 + 2|\Omega|c_f^2$.
\end{proof}
    
    \begin{definition}[Interpolation operator]
        Define the interpolation operator $\Pi_h$ as: $\Pi_h u = \sum_{i=1}^{n_k} N_i(u) \phi_i$ with $n_k=\dim\mathcal{P}^k(\mathcal{K})$, where $\phi_i \in W^{k+1,\infty}(\mathcal{K}) \subset W^{k+1,p}(\mathcal{K})$ denote the polynomial bases and $N_i(u)$ represent the nodal values of $u$.
    \end{definition}
    
    \begin{proposition}[Approximation property of the interpolation operator]
        Let $\mathcal{K} \in \mathcal{T}_h$ be shape regular. Suppose $1 \leq p \leq \infty$. Then for $0 \leq i \leq k$, and $u \in W^{k+1,p}(\mathcal{K})$, we have
        \begin{equation}
        \label{Approx prop - Sobolev norm}
            \norm{\Pi_h u - u}_{W^{i,p}(\mathcal{K})} \lesssim h^{k+1-i} \norm{u}_{W^{k+1,p}(\mathcal{K})}.
        \end{equation}
    \end{proposition}
    \begin{proof}
        See Equation 4.18 in \cite{Arnold2002}, Theorem 1.103 in \cite{ErnGuermond}, and Theorem 4.4.4 in \cite{BrennerScott}. 
    \end{proof}
    
    \begin{proposition}[Approximation property of the interpolation operator in the jump semi-norm]
        Suppose $1 \leq p \leq \infty$. Then for $u \in W^{k+1,p}(\Omega)$, we have
        \begin{equation}
        \label{Approx prop - jump semi norm}
            \norm{\Pi_h u - u}_{J^{p}(\Omega)} \lesssim h^{k} \norm{u}_{W^{k+1,p}(\Omega)}.
        \end{equation}
    \end{proposition}
    \begin{proof}
        See Section 4.3 in \cite{Arnold2002} for $p=2$. Here, let us prove for the generic case, $1\leq p \leq \infty$. 
        \par On a fixed $\sigma=K|L \in \mathcal{E}_h$ between the cells $K,L \in \mathcal{T}_h$, we have $\diff{\Pi_h u - u}_{\sigma=K|L} = (\Pi_{L} u - u)|_{\sigma} - (\Pi_{K} u - u)|_{\sigma}$. Hence, we have the following for $1\leq p \leq \infty$:
        \begin{multline*}
            \norm{\diff{\Pi_h u - u}_{\sigma=K|L}}_{L^p(\sigma)} \\ \lesssim h^{-1/p} \left(\norm{\Pi_h u - u}_{L^p(L)} + h\norm{\nabla_x(\Pi_h u - u)}_{L^p(L)} + \norm{\Pi_h u - u}_{L^p(K)} + h\norm{\nabla_x(\Pi_h u - u)}_{L^p(K)}\right), \\ \text{ by triangle inequality, } \text{and by the continuous trace inequality, since } \Pi_h u - u \text{ is not a polynomial} \\
            \lesssim h^{k+1-1/p} \left( \norm{u}_{W^{k+1,p}(L)} + \norm{u}_{W^{k+1,p}(K)} \right), \text{ by approximation property \eqref{Approx prop - Sobolev norm}} 
        \end{multline*}
        Thus, for $1\leq p < \infty$,
        \begin{equation}
            \sum_{\sigma\in\mathcal{E}_h}h^{1-p}\,\|\diff{\Pi_h u - u} \|_{L^p(\sigma)}^p \lesssim (h^{k})^p \norm{u}_{W^{k+1,p}(\Omega)}^p,
        \end{equation}
        and for $p=\infty$,
        \begin{equation}
             \max_{\sigma \in \mathcal{E}_h} \ (h^{-1} \|\diff{\Pi_h u - u} \|_{L^{\infty}(\sigma)}) \lesssim h^{k} \norm{u}_{W^{k+1,\infty}(\Omega)}. 
        \end{equation}
    \end{proof}

\begin{lemma}
\label{Lem: norm of u_h-u}
For $\widehat{\boldsymbol{u}}_h \in {\mathcal{V}}_h^k$ and $\boldsymbol{u} \in W^{1,2}(\Omega;\mathbb{R}^{d})$, with $\int_\Omega \widehat\varrho_h \dx{} \geq c_M$ and $\int_\Omega \widehat\varrho_h^\gamma \dx{} \leq c_E$, we have the following:
    \begin{equation}
        \norm{\widehat{\boldsymbol{u}}_h - \boldsymbol{u}}_{L^2(\Omega)}^2 \leq \widehat{C} \left( \norm{\nabla_x (\widehat{\boldsymbol{u}}_h - \boldsymbol{u})}_{L^2(\Omega)}^2 + \norm{\widehat{\boldsymbol{u}}_h - \boldsymbol{u}}_{J^2(\Omega)}^2 + \int_\Omega E(\widehat\varrho_h,\widehat{\boldsymbol{u}}_h|\varrho,\boldsymbol{u}) \dx{} \right),
    \end{equation}
    where $\widehat{C}$ depends only on $|\Omega|, d, \gamma, c_M, c_E$. 
\end{lemma}
\begin{proof}
Setting $f = \widehat{\boldsymbol{u}}_h - \boldsymbol{u}$ and $\varrho_h = \widehat\varrho_h$ in \eqref{disc Poincare}, and using $\widehat\varrho_h |\widehat{\boldsymbol{u}}_h - \boldsymbol{u}|^2 \leq 2 E$, we obtain the claim.
\end{proof}

\begin{lemma} 
\label{Lem: ess-res bound by relative energy}
    Let $\gamma>1$, $\underline{r} = \frac{1}{2} \min_{t,x} \varrho>0$ and $\overline{r}=2\max_{t,x} \varrho$. Then there exists $C(\underline{r},\overline{r})>0$ such that,
    \begin{equation}
        (\widehat\varrho_h - \varrho)^2 1_{ess}(\widehat\varrho_h) + (1+ \widehat\varrho_h^{\gamma}) 1_{res} (\widehat\varrho_h) \leq C (P(\widehat\varrho_h) - P'(\varrho) (\widehat\varrho_h - \varrho) - P(\varrho))
    \end{equation}
    \begin{equation}
        (1_{ess}(\widehat\varrho_h),1_{res}(\widehat\varrho_h)) = \left\{ \begin{matrix}
            (1,0) & \text{if } \widehat\varrho_h \in [\underline{r},\overline{r}], \\
            (0,1) & \text{if } \widehat\varrho_h \in \mathbb{R}^+ \setminus [\underline{r},\overline{r}]
        \end{matrix} \right..
    \end{equation}
\end{lemma}
\begin{proof}
    See \cite{FeiLukMizShe}. 
\end{proof}

\begin{lemma}
\label{Lem: (rho_h-rho)(u_h-u)}
    \begin{multline}
        \int_0^{\tau} \int_{\Omega} \modL{(\widehat\varrho_h-\varrho)(\widehat{\boldsymbol{u}}_h-\boldsymbol{u})} \dx{} \dt{} \leq C_0^* \int_0^{\tau} \int_{\Omega} E(\widehat\varrho_h,\widehat{\boldsymbol{u}}_h|\varrho,\boldsymbol{u}) \dx{} \dt{} \\
        + \xi \int_0^{\tau} \norm{\widehat{\boldsymbol{u}}_h-\boldsymbol{u}}_{L^2(\Omega)}^2 \dt{},
    \end{multline}
    where $C_0^*$ depends on $\underline{r},\overline{r},\xi, \gamma$. 
\end{lemma}
\begin{proof}
    From \Cref{Lem: ess-res bound by relative energy}, we obtain (see \cite{FeiLukShe2023})
    \begin{equation}
        \int_0^{\tau} \int_{\Omega} 1_{res}(\widehat\varrho_h) \widehat\varrho_h \dx{} \dt{} \leq C \int_0^{\tau} \int_{\Omega} E(\widehat\varrho_h,\widehat{\boldsymbol{u}}_h|\varrho,\boldsymbol{u}) \dx{} \dt{}
    \end{equation}
    where $C=C(\underline{r},\overline{r})$ is given in \Cref{Lem: ess-res bound by relative energy}.
    Further, we obtain the following by using the triangle inequality, Young's inequality, the above estimate, and \Cref{Lem: ess-res bound by relative energy},
    \begin{multline}
        \int_0^{\tau} \int_{\Omega} \modL{(\widehat\varrho_h-\varrho)(\widehat{\boldsymbol{u}}_h-\boldsymbol{u})} \dx{} \dt{}  \\
        \leq \int_0^{\tau} \int_{\Omega} 1_{ess} (\widehat\varrho_h) \modL{(\widehat\varrho_h-\varrho)(\widehat{\boldsymbol{u}}_h-\boldsymbol{u})} \dx{} \dt{} + \int_0^{\tau} \int_{\Omega} 1_{\widehat\varrho_h < \underline{r}} \overline{r} \modL{(\widehat{\boldsymbol{u}}_h-\boldsymbol{u})} \dx{} \dt{} \\
        + \int_0^{\tau} \int_{\Omega} 1_{\widehat\varrho_h > \overline{r}} \widehat\varrho_h \modL{(\widehat{\boldsymbol{u}}_h-\boldsymbol{u})} \dx{} \dt{} \\
        \leq \int_0^{\tau} \int_{\Omega} 1_{ess} (\widehat\varrho_h) \frac{1}{2} \left( (\widehat\varrho_h-\varrho)^2 + \widehat\varrho_h \modL{\widehat{\boldsymbol{u}}_h-\boldsymbol{u}}^2/\underline{r} \right) \dx{} \dt{} + \int_0^{\tau} \int_{\Omega} 1_{\widehat\varrho_h < \underline{r}} \frac{1}{2} \left( \frac{\overline{r}^2}{\xi} + \xi \modL{\widehat{\boldsymbol{u}}_h-\boldsymbol{u}}^2 \right) \dx{} \dt{} \\ + \int_0^{\tau} \int_{\Omega} 1_{\widehat\varrho_h > \overline{r}} \frac{1}{2} \left( \widehat\varrho_h + \widehat\varrho_h \modL{\widehat{\boldsymbol{u}}_h-\boldsymbol{u}}^2  \right) \dx{} \dt{} 
        \leq C_0^* \int_0^{\tau} \int_{\Omega} E(\widehat\varrho_h,\widehat{\boldsymbol{u}}_h|\varrho,\boldsymbol{u}) \dx{} \dt{} \\
        + \xi \int_0^{\tau} \norm{\widehat{\boldsymbol{u}}_h-\boldsymbol{u}}_{L^2(\Omega)}^2 \dt{}.
    \end{multline}
\end{proof}

\section{Supplementary numerical analysis}\label{app:energy}
The aim of this section is to investigate discrete energy stability of DG method \eqref{scheme:DG}. Furthermore, we prove coercivity of viscous term, a priori estimates, consistency, and relative energy estimates. 

The energy inequality is obtained by testing \eqref{scheme:DG} with the entropy variables $(\zeta_h,\widehat{\boldsymbol{u}}_h)$, where $\zeta_h:=P'(\widehat{\varrho}_h)-\frac{1}{2}|\widehat{\boldsymbol{u}}_h|^2$.
Since $\zeta_h\notin\mathcal{W}_h^k$ in general, we test with $(\mathsf{P}_h\zeta_h,\widehat{\boldsymbol{u}}_h)\in{\mathcal{V}}_h^k$, where $\mathsf{P}_h$ is the $L^2$-projection onto $\mathcal{W}_h^k$. This gives rise to the remainder
\begin{equation}\label{remainder S}
    \mathcal{S}_h := \sumK{}\int_{\mathcal{K}} \divx{}(\widehat{\varrho}_h\widehat{\boldsymbol{u}}_h)\,(\zeta_h-\mathsf{P}_h\zeta_h) \dx{} + \sumK{}\int_{\partial\mathcal{K}} \left(\widetilde{F}^{[1]} - \widehat{\varrho}_h^{-}\widehat{\boldsymbol{u}}_h^{-}\cdot\boldsymbol{n}\right)(\zeta_h-\mathsf{P}_h\zeta_h) \ds{},
\end{equation}
where $\widetilde{F}^{[1]}$ is the first component of the numerical flux $\widetilde{\boldsymbol{F}}$ and $(\cdot)^-$ denotes the trace from inside $\mathcal{K}$.
We assume the following condition holds
\begin{equation}\label{energy cond}
    \int_0^\tau \mathcal{S}_h \dt{} \le \int_0^\tau D^{num} \dt{}, \quad \tau\in[0,T^+],
\end{equation}
where $D^{num}\geq0$ is the numerical dissipation defined in the proof of \Cref{lem: energy ineq} below. This condition concerns the numerical solution only and can be checked a posteriori. Moreover, $\mathcal{S}_h$ is small in terms of $h$: if $\widehat{\varrho}_h$ is bounded away from zero and $\widehat{\varrho}_h,\widehat{\boldsymbol{u}}_h$ are bounded in $W^{r,\infty}$ uniformly in $h$ for some $1\le r\le k$, then, by the approximation property of $\mathsf{P}_h$ and the inverse inequality, $\norm{\zeta_h-\mathsf{P}_h\zeta_h}_{L^\infty(\Omega)}\lesssim h^{r+1}$, while $\divx{}(\widehat{\varrho}_h\widehat{\boldsymbol{u}}_h)$ and $\widetilde{F}^{[1]} - \widehat{\varrho}_h^{-}\widehat{\boldsymbol{u}}_h^{-}\cdot\boldsymbol{n}$ are bounded uniformly in $h$. Since $\sum_{\mathcal{K}}|\partial\mathcal{K}|\lesssim h^{-1}$, we obtain from \eqref{remainder S} that $|\mathcal{S}_h|\lesssim h^{r+1}(1+h^{-1})\lesssim h^{r}$. For $k=0$ we have $\zeta_h\in\mathcal{W}_h^0$, hence $\mathcal{S}_h=0$ and \eqref{energy cond} is satisfied. In practice, \eqref{energy cond} can be guaranteed by choosing $\alpha$ large enough. 

\begin{proof}[Proof of \Cref{lem: energy ineq}]
\label{Proof_lem: energy ineq}
 Taking $\boldsymbol{\varphi} = [\mathsf{P}_h\zeta_h \quad \widehat{\boldsymbol{u}}_h]^T\in{\mathcal{V}}_h^k$ in \eqref{scheme:DG}, we use that $\partial_t\widehat{\varrho}_h\in\mathcal{W}_h^k$ and $\zeta_h-\mathsf{P}_h\zeta_h\perp\mathcal{W}_h^k$, so that $(\partial_t\widehat{\varrho}_h,\mathsf{P}_h\zeta_h)=(\partial_t\widehat{\varrho}_h,\zeta_h)$. Moreover, $\widehat{\varrho}_h-I_\delta[\varrho]\in\mathcal{W}_h^k$, since $I_\delta[\varrho]$ is constant on each coarse cell, so the nudging term in the first equation is also tested with $\zeta_h$. The remaining terms are treated as for the test function $(\zeta_h,\widehat{\boldsymbol{u}}_h)$, while the difference in the flux term is the remainder $\mathcal{S}_h$ in \eqref{remainder S}. Simplifying, we obtain
    \begin{multline}
    \left[ \int_{\Omega} \left( \frac{1}{2} \widehat{\varrho}_h \modL{\widehat{\boldsymbol{u}}_h}^2 + P(\widehat{\varrho}_h) \right) \dx{} \right]_{t=0}^{t=\tau} + \int_0^{\tau} B_h(\widehat{\boldsymbol{u}}_h,\widehat{\boldsymbol{u}}_h) \dt{} + \int_0^{\tau} (D^{num}-\mathcal{S}_h) \dt{} \\ + \Lambda_\varrho \int_0^{\tau} \mathbbm{1}_{t \in [0,T]} \int_\Omega I_\delta[\varrho] \frac{|\widehat{\boldsymbol{u}}_h|^2}{2} \dx{} \dt{} 
    + \Lambda_{\boldsymbol{u}} \int_0^\tau \mathbbm{1}_{t \in [0,T]} \int_\Omega |\widehat{\boldsymbol{u}}_h|^2 \dx{} \dt{} \\ + (\Lambda_{\boldsymbol{u}} - \Lambda_\varrho) \int_0^\tau \mathbbm{1}_{t \in [0,T]} \int_\Omega \widehat{\varrho}_h |\widehat{\boldsymbol{u}}_h|^2 \dx{} \dt{}  + \frac{\Lambda_\varrho}{2} \int_0^\tau \mathbbm{1}_{t \in [0,T]} \int_\Omega \widehat{\varrho}_h |\widehat{\boldsymbol{u}}_h|^2 \dx{} \dt{}
    \\ + \Lambda_\varrho \int_0^\tau \mathbbm{1}_{t \in [0,T]} \int_\Omega P'(\widehat{\varrho}_h) (\widehat{\varrho}_h- I_{\delta}[\varrho]) \dx{} \dt{}   = \int_{0}^{\tau} \int_{\Omega} \widehat{\varrho}_h \widehat{\boldsymbol{u}}_h \cdot \widehat{\boldsymbol{f}}_h \dx{} \dt{} 
    \\ + \Lambda_{\boldsymbol{u}} \int_{0}^{\tau} \mathbbm{1}_{t \in [0,T]} \int_{\Omega} (1+\widehat{\varrho}_h) I_{\delta}[\boldsymbol{u}] \cdot \widehat{\boldsymbol{u}}_h  \dx{} \dt{}, 
\end{multline}
where $D^{num}$ obtained analogously as in \cite{AnaLuk2025} is given by:
    \begin{multline*}
        D^{num} = \sumK{} \int_{\partial \mathcal{K}}  P''(\varrho^*) \frac{\diff{\widehat\varrho_h}^2}{2} \frac{(-\widehat{\boldsymbol{u}}_h^{out} \cdot \boldsymbol{n})}{2}  \ds{} + \sumintall{} \int_{\sigma} {\alpha} \underbrace{\diff{P'(\widehat\varrho_h)} \diff{\widehat\varrho_h}}_{>0} \ds{} \\
        - \sumintall{} \int_{\sigma} \frac{|\diff{\widehat{\boldsymbol{u}}_h}|^2}{4} \diff{\widehat\varrho_h \widehat{\boldsymbol{u}}_h}\cdot \boldsymbol{n} \ds{} + \sumintall{} \int_{\sigma} \alpha \underbrace{\avg{\widehat\varrho_h} |\diff{\widehat{\boldsymbol{u}}_h}|^2}_{>0} \ds{}, \text{ where } \varrho^* \in [\widehat\varrho_h^{in}|_{\sigma},\widehat\varrho_h^{out}|_{\sigma}] \\
        \geq \sum_{\sigma=K|L \in \mathcal{E}_h} \int_\sigma \left( \alpha - \frac{1}{2} |c| \right) \diffL{\widehat{\boldsymbol{U}}_h}_\sigma \cdot \diffL{\widehat{\boldsymbol{V}}_h}_\sigma \ds{}, \text{ with } |c| = \max \left\{ \sigma\left(\frac{\partial\boldsymbol{F}}{\partial \boldsymbol{U}}\Big|_K\right), \sigma\left(\frac{\partial\boldsymbol{F}}{\partial \boldsymbol{U}}\Big|_L\right) \right\} \\
        \geq 0, \text{ for } \alpha \text{ chosen based on Lax-Friedrichs scheme}.
    \end{multline*}
    The proof is complete by using $\int_0^\tau (D^{num}-\mathcal{S}_h)\dt{}\ge0$ from \eqref{energy cond} and the Fenchel-Young inequality $P'(\widehat{\varrho}_h)(\widehat{\varrho}_h- I_{\delta}[\varrho])=P(\widehat{\varrho}_h) + P^*(P'(\widehat{\varrho}_h))-P'(\widehat{\varrho}_h)I_\delta[\varrho] \geq P(\widehat{\varrho}_h)-P(I_\delta[\varrho])$, where $P^*$ denotes the conjugate of $P$. 
\end{proof}

\begin{proof}[Proof of \Cref{lem: disc coerc}]
    \label{Proof_lem: disc coerc}
Since $\diff{\boldsymbol{u}}=0$, we have $\diff{\boldsymbol{w}}=\diff{\widehat{\boldsymbol{u}}_h}$, and
\begin{equation*}
    B_h(\boldsymbol{w},\boldsymbol{w}) = \sumK{}\int_K\mathbb{S}(\nabla_x\boldsymbol{w}):\nabla_x\boldsymbol{w}\dx{}
    + 2\sumintall{}\int_\sigma\avg{\mathbb{S}(\nabla_x\boldsymbol{w})\boldsymbol{n}}\cdot\diff{\boldsymbol{w}}\ds{}
    + \sumintall{}\int_\sigma\frac{\eta}{h_\sigma}\left|\diff{\boldsymbol{w}}\right|^2\ds{}.
\end{equation*}

We have $\mathbb{S}(\nabla_x\boldsymbol{w}) = 2\mu\,\mathcal{E}(\nabla_x\boldsymbol{w}) + \left(\lambda-\frac{2\mu}{d}\right)\divx{}\boldsymbol{w}\,\mathbb{I}$, where $\mathcal{E}(\nabla_x\boldsymbol{w})=\frac12\left(\nabla_x\boldsymbol{w}+\nabla_x\boldsymbol{w}^T\right)$. Since $\mathbb{S}$ is symmetric and $(\divx{}\boldsymbol{w})^2\le d|\mathcal{E}(\nabla_x\boldsymbol{w})|^2$, we obtain in every cell
\begin{equation*}
    \mathbb{S}(\nabla_x\boldsymbol{w}):\nabla_x\boldsymbol{w} = 2\mu|\mathcal{E}(\nabla_x\boldsymbol{w})|^2 + \left(\lambda-\frac{2\mu}{d}\right)(\divx{}\boldsymbol{w})^2 \ge c_S\,|\mathcal{E}(\nabla_x\boldsymbol{w})|^2, \ c_S:=\min\{2\mu,\,d\lambda\}>0 .
\end{equation*}
By using Korn's inequality for piecewise $H^1$ vector fields \cite[Theorem 3.1, estimate (3.7)]{Brenner2004}, which applies on the torus since the only periodic rigid motions are constants, we have $\norm{\nabla_x\boldsymbol{w}}_{L^2(\Omega)}^2\le C_K\left(\norm{\mathcal{E}(\nabla_x\boldsymbol{w})}_{L^2(\Omega)}^2+\norm{\boldsymbol{w}}_{J^2(\Omega)}^2\right)$ with $C_K$ depending on the shape regularity of $\mathcal{T}_h$, and thus
\begin{equation}\label{coerc vol}
    \sumK{}\int_K\mathbb{S}(\nabla_x\boldsymbol{w}):\nabla_x\boldsymbol{w}\dx{} \ge \frac{c_S}{C_K}\norm{\nabla_x\boldsymbol{w}}_{L^2(\Omega)}^2 - c_S\norm{\boldsymbol{w}}_{J^2(\Omega)}^2.
\end{equation}

For the face term, let $\boldsymbol{w}_h=\widehat{\boldsymbol{u}}_h-\Pi_h\boldsymbol{u}\in{\mathcal{V}}_h^k$ and $\boldsymbol{\iota}=\Pi_h\boldsymbol{u}-\boldsymbol{u}$, so that $\boldsymbol{w}=\boldsymbol{w}_h+\boldsymbol{\iota}$. Since $\mathbb{S}(\nabla_x\boldsymbol{w}_h)$ is piecewise polynomial, the Cauchy-Schwarz inequality and the discrete trace inequality \eqref{disc trace ineq} give
\begin{equation*}
    \Big|\sumintall{}\int_\sigma\avg{\mathbb{S}(\nabla_x\boldsymbol{w}_h)\boldsymbol{n}}\cdot\diff{\boldsymbol{w}}\ds{}\Big| \lesssim \norm{\nabla_x\boldsymbol{w}_h}_{L^2(\Omega)}\norm{\boldsymbol{w}}_{J^2(\Omega)} .
\end{equation*}
The function $\boldsymbol{\iota}$ is not a polynomial. By \eqref{Approx prop - Sobolev norm} with $p=\infty$ and $\sum_\sigma h|\sigma|\lesssim|\Omega|$,
\begin{gather*}
    \norm{\nabla_x\boldsymbol{\iota}}_{L^2(\Omega)}\le|\Omega|^{1/2}\norm{\nabla_x\boldsymbol{\iota}}_{L^\infty(\Omega)}\lesssim h^k\norm{\boldsymbol{u}}_{W^{k+1,\infty}(\Omega)}, \\
    \Big(\sumintall{}h\norm{\avg{\mathbb{S}(\nabla_x\boldsymbol{\iota})\boldsymbol{n}}}_{L^2(\sigma)}^2\Big)^{1/2}\lesssim \norm{\nabla_x\boldsymbol{\iota}}_{L^\infty(\Omega)}\Big(\sumintall{}h|\sigma|\Big)^{1/2}\lesssim h^k\norm{\boldsymbol{u}}_{W^{k+1,\infty}(\Omega)} .
\end{gather*}
Since $\norm{\nabla_x\boldsymbol{w}_h}_{L^2}\le\norm{\nabla_x\boldsymbol{w}}_{L^2}+\norm{\nabla_x\boldsymbol{\iota}}_{L^2}$, there is $\beta$, depending on $\mu$, $\lambda$, $d$, $k$, $|\Omega|$ and the shape regularity parameter, such that
\begin{equation*}
    2\Big|\sumintall{}\int_\sigma\avg{\mathbb{S}(\nabla_x\boldsymbol{w})\boldsymbol{n}}\cdot\diff{\boldsymbol{w}}\ds{}\Big| \le 2\beta\left(\norm{\nabla_x\boldsymbol{w}}_{L^2(\Omega)}+h^k\norm{\boldsymbol{u}}_{W^{k+1,\infty}(\Omega)}\right)\norm{\boldsymbol{w}}_{J^2(\Omega)} .
\end{equation*}
By Young's inequality,
\begin{equation}\label{coerc face}
    2\sumintall{}\int_\sigma\avg{\mathbb{S}(\nabla_x\boldsymbol{w})\boldsymbol{n}}\cdot\diff{\boldsymbol{w}}\ds{} \ge -\frac{c_S}{2C_K}\norm{\nabla_x\boldsymbol{w}}_{L^2(\Omega)}^2 - \left(\frac{2C_K\beta^2}{c_S}+1\right)\norm{\boldsymbol{w}}_{J^2(\Omega)}^2 - \beta^2h^{2k}\norm{\boldsymbol{u}}_{W^{k+1,\infty}(\Omega)}^2 .
\end{equation}
Adding \eqref{coerc vol}, \eqref{coerc face} and the penalty term, which is bounded below by $\eta\norm{\boldsymbol{w}}_{J^2(\Omega)}^2$ since $h_\sigma\le h$,
\begin{equation*}
    B_h(\boldsymbol{w},\boldsymbol{w}) \ge \frac{c_S}{2C_K}\norm{\nabla_x\boldsymbol{w}}_{L^2(\Omega)}^2 + \left(\eta-c_S-\frac{2C_K\beta^2}{c_S}-1\right)\norm{\boldsymbol{w}}_{J^2(\Omega)}^2 - \beta^2h^{2k}\norm{\boldsymbol{u}}_{W^{k+1,\infty}(\Omega)}^2 .
\end{equation*}
For $\eta\ge c_S+\frac{2C_K\beta^2}{c_S}+2$ this gives \eqref{coercivity w} with $K=\min\{\frac{c_S}{2C_K},1\}$ and $C_B=\beta^2$. For $\boldsymbol{u}=0$ we have $\boldsymbol{\iota}=0$, $\boldsymbol{w}=\widehat{\boldsymbol{u}}_h$ and the last term vanishes, which gives \eqref{coercivity u_h}.
\end{proof}

\begin{proof}[Proof of \Cref{lem: a priori estimates}]
\label{Proof_lem: a priori estimates}
    Let us estimate the right-hand side of \eqref{Syn energy_main - nudge}. We know that 
    \begin{equation*}
        \modL{\int_{\Omega} \widehat{\varrho}_h \widehat{\boldsymbol{u}}_h \cdot \widehat{\boldsymbol{f}}_h \dx{}} \lesssim \norm{\widehat{\boldsymbol{f}}}_{L^{\infty}(\Omega)} \norm{\widehat{\varrho}_h}_{L^1(\Omega)} + \norm{\widehat{\boldsymbol{f}}}_{L^{\infty}(\Omega)} \norm{\widehat{\varrho}_h |\widehat{\boldsymbol{u}}_h|^2}_{L^1(\Omega)}.
    \end{equation*}
    Further, 
    \begin{equation*}
        \left| \int_\Omega \Lambda_\varrho  (P(\widehat{\varrho}_h) - P(I_\delta[\varrho])) \dx{} \right| \leq \Lambda_\varrho \int_\Omega |P(\widehat{\varrho}_h)| \dx{} + \Lambda_\varrho \norm{\varrho}_{L^{\gamma}(\Omega)}^\gamma \lesssim \Lambda_\varrho \int_\Omega |P(\widehat{\varrho}_h)| \dx{} + 1
    \end{equation*}
    \begin{multline*}
        \left|  \int_{\Omega} \Lambda_{\boldsymbol{u}} (1+\widehat{\varrho}_h) I_{\delta}[\boldsymbol{u}] \cdot \widehat{\boldsymbol{u}}_h  \dx{} \right| \lesssim \Lambda_{\boldsymbol{u}} \norm{\boldsymbol{u}}_{L^\infty(\Omega)} \left( \norm{\widehat{\boldsymbol{u}}_h}_{L^1(\Omega)} + \norm{\widehat{\varrho}_h}_{L^1(\Omega)} + \norm{\widehat{\varrho}_h |\widehat{\boldsymbol{u}}_h|^2}_{L^1(\Omega)} \right) \\
        \leq \frac{\Lambda_{\boldsymbol{u}}}{2} \norm{\widehat{\boldsymbol{u}}_h}_{L^2(\Omega)}^2 + \Lambda_{\boldsymbol{u}} \norm{\boldsymbol{u}}_{L^\infty(\Omega)} \left( \frac{|\Omega| \norm{\boldsymbol{u}}_{L^\infty(\Omega)}}{2} + \norm{\widehat{\varrho}_h}_{L^1(\Omega)} + \norm{\widehat{\varrho}_h |\widehat{\boldsymbol{u}}_h|^2}_{L^1(\Omega)} \right).
    \end{multline*}
    Here, $\int_\Omega P(I_\delta[\varrho]) \dx{} \leq \int_\Omega P(\varrho) \dx{}$ by Jensen's inequality, and the first term on the right-hand side of the last estimate is absorbed by the term $\Lambda_{\boldsymbol{u}} \int_0^\tau \mathbbm{1}_{t \in [0,T]} \int_\Omega |\widehat{\boldsymbol{u}}_h|^2 \dx{} \dt{}$ on the left-hand side of \eqref{Syn energy_main - nudge}. Combining the above, the inequality \eqref{Syn energy_main - nudge} implies
    \begin{multline*}
         \left[ \int_{\Omega} \left( \frac{1}{2} \widehat{\varrho}_h \modL{\widehat{\boldsymbol{u}}_h}^2 + P(\widehat{\varrho}_h) \right) \dx{} \right]_{t=0}^{t=\tau} 
         + K(\mu,\lambda,d) \int_0^{\tau} \left(\norm{\nabla_x \widehat{\boldsymbol{u}}_h}_{L^2(\Omega)}^2 + \norm{\widehat{\boldsymbol{u}}_h}_{J^2(\Omega)}^2 \right) \dt{}\\  
    \lesssim C_{\text{ap}}\tau + \int_0^{\tau}  \left( \norm{\widehat{\boldsymbol{f}}}_{L^\infty(\Omega)} + \left( \left| \Lambda_{\boldsymbol{u}} - \frac{\Lambda_\varrho}{2}  \right| + \Lambda_{\boldsymbol{u}} \norm{\boldsymbol{u}}_{L^\infty(\Omega)} \right) \mathbbm{1}_{t \in [0,T]} \right) \norm{\widehat{\varrho}_h |\widehat{\boldsymbol{u}}_h|^2}_{L^1(\Omega)}  \dt{} \\
    + \int_0^{\tau} 1_{t\in[0,T]} \Lambda_\varrho \int_\Omega P(\widehat{\varrho}_h) \dx{} \dt{}, 
    \end{multline*}
    where $C_{\text{ap}}=C_{\text{ap}}\left(\norm{\widehat{\boldsymbol{f}}}_{L^{\infty}(\Omega)}, \Lambda_\varrho, \norm{\varrho}_{L^\gamma(\Omega)},|\Omega|, \Lambda_{\boldsymbol{u}}, \norm{\boldsymbol{u}}_{L^\infty(\Omega)},  \norm{\widehat{\varrho}_h^0}_{L^1(\Omega)}, \norm{\varrho^0}_{L^1(\Omega)},T\right)$, and we conclude by applying Gronwall's lemma.
    \end{proof}

\begin{proof}[Proof of \Cref{lem: Consistency}] 
\label{Proof_lem: Consistency} 
\textbf{Consistency analysis for the mass update} \\
For $\Psi \in W^{1,\infty}([0,\tau];W^{k+1,\infty}(\Omega))$, we have the following:
\begin{eqnarray}
    \left[\int_{\Omega} \widehat\varrho_h \Pi_h\Psi \dx{} \right]_{t=0}^{\tau} &=& \int_{0}^{\tau} \frac{d}{dt} \sumK{} \int_{\mathcal{K}} \widehat\varrho_h \Pi_h\Psi \dx{} \dt{} \nonumber \\
    &=& \int_{0}^{\tau} \sumK{} \int_{\mathcal{K}} \partial_t\widehat\varrho_h \Pi_h \Psi \dx{} \dt{} + \int_{0}^{\tau} \sumK{} \int_{\mathcal{K}} \widehat\varrho_h \partial_t \Pi_h \Psi \dx{} \dt{}. \label{cons-mass_sub} 
\end{eqnarray}
Let us simplify the terms in \eqref{cons-mass_sub}. 
\begin{equation*}
    \left[\int_{\Omega} \widehat\varrho_h \Pi_h\Psi \dx{} \right]_{t=0}^{\tau} = \left[\int_{\Omega} \widehat\varrho_h \Psi \dx{} \right]_{t=0}^{\tau} + \left[\int_{\Omega} \widehat\varrho_h (\Pi_h\Psi-\Psi) \dx{} \right]_{t=0}^{\tau},
\end{equation*}
and 
\begin{eqnarray*}
    \left[\int_{\Omega} \widehat\varrho_h (\Pi_h\Psi-\Psi) \dx{} \right]_{t=0}^{\tau} &\lesssim& \left[ \sumK{} \norm{\widehat\varrho_h}_{L^1(K)} \norm{\Pi_h \Psi - \Psi}_{L^{\infty}(K)}  \right]_{t=0}^{\tau} \\
    &\lesssim& \left[ \sumK{} \norm{\widehat\varrho_h}_{L^1(K)} h^{k+1} \norm{\Psi}_{W^{k+1,\infty}(K)}  \right]_{t=0}^{\tau} \\
    &\lesssim& h^{k+1} \norm{\widehat\varrho_h}_{L^{\infty}(0,\tau;L^1(\Omega))} \norm{\Psi}_{L^{\infty}(0,\tau;W^{k+1,\infty}(\Omega))}. 
\end{eqnarray*}
Similarly,
\begin{multline*}
    \int_{0}^{\tau} \sumK{} \int_{\mathcal{K}} \widehat\varrho_h \partial_t \Pi_h \Psi \dx{} \dt{} = \int_{0}^{\tau} \sumK{} \int_{\mathcal{K}} \widehat\varrho_h \partial_t \Psi \dx{} \dt{} + \int_{0}^{\tau} \sumK{} \int_{\mathcal{K}} \widehat\varrho_h \partial_t (\Pi_h \Psi - \Psi) \dx{} \dt{} \\
    \lesssim  \int_{0}^{\tau} \sumK{} \int_{\mathcal{K}} \widehat\varrho_h \partial_t \Psi \dx{} \dt{} + h^{k+1}  \norm{\widehat\varrho_h}_{L^{1}(0,\tau;L^1(\Omega))} \norm{\Psi}_{W^{1,\infty}(0,\tau;W^{k+1,\infty}(\Omega))}. 
\end{multline*}
Further, by using $\Pi_h \Psi$ as test function in the first equation of \eqref{scheme:DG}, we have the following terms corresponding to the term $\int_{0}^{\tau} \sumK{} \int_{\mathcal{K}} \partial_t\widehat\varrho_h \Pi_h \Psi \dx{} \dt{}$ in \eqref{cons-mass_sub}, and they are simplified as follows:\\
\textbf{Mass convection} \\
\begin{multline*}
    \int_0^{\tau} \sumK{} \int_{\mathcal{K}} (\widehat\varrho_h\widehat{\boldsymbol{u}}_h ) \cdot \nabla_x \Pi_h \Psi \dx{} \dt{} =  \int_0^{\tau} \sumK{} \int_{\mathcal{K}} (\widehat\varrho_h\widehat{\boldsymbol{u}}_h ) \cdot \nabla_x \Psi  \dx{} \dt{} \\ +  \int_0^{\tau} \sumK{} \int_{\mathcal{K}} (\widehat\varrho_h\widehat{\boldsymbol{u}}_h ) \cdot \nabla_x (\Pi_h \Psi - \Psi)  \dx{} \dt{} 
    =  \int_0^{\tau} \sumK{} \int_{\mathcal{K}} (\widehat\varrho_h\widehat{\boldsymbol{u}}_h ) \cdot \nabla_x \Psi  \dx{} \dt{} \\ + h^k \norm{\widehat\varrho_h \widehat{\boldsymbol{u}}_h}_{L^{1}(0,\tau;L^1(\Omega))} \norm{\Psi}_{L^{\infty}(0,\tau;W^{k+1,\infty}(\Omega))},
\end{multline*}
\begin{multline*}
    \int_0^{\tau} \sumK{} \int_{\partial \mathcal{K}}  \avg{\widehat\varrho_h\widehat{\boldsymbol{u}}_h}\cdot \boldsymbol{n}  \Pi_h \Psi \ds{} \dt{} =  \int_0^{\tau} \underbrace{\sumK{} \int_{\partial \mathcal{K}}  \avg{\widehat\varrho_h\widehat{\boldsymbol{u}}_h}\cdot \boldsymbol{n} \Psi \ds{}}_{=0 \text{ (by periodic BC)}} \dt{} \\ + \int_0^{\tau} \sumK{} \int_{\partial \mathcal{K}}  \avg{\widehat\varrho_h\widehat{\boldsymbol{u}}_h}\cdot \boldsymbol{n}  (\Pi_h \Psi-\Psi) \ds{} \dt{} 
    = - \int_0^{\tau} \sumintall{} \int_{\sigma}  \avg{\widehat\varrho_h\widehat{\boldsymbol{u}}_h}\cdot \boldsymbol{n}  \diff{\Pi_h \Psi-\Psi} \ds{} \dt{}\\
    \lesssim \int_0^{\tau} \left( \sumK{} h \norm{\widehat\varrho_h\widehat{\boldsymbol{u}}_h}_{L^1(\partial K)} \right) \underbrace{\max_{\sigma \in \mathcal{E}_h} \ (h^{-1} \norm{\diff{\Pi_h \Psi-\Psi}}_{L^{\infty (\sigma)}})}_{\norm{\Pi_h \Psi-\Psi}_{J^{\infty}(\Omega)}} \dt{}  \\
    \lesssim h^k \norm{\widehat\varrho_h\widehat{\boldsymbol{u}}_h}_{L^1(0,\tau;L^{1}(\Omega))} \norm{\Psi}_{L^{\infty}(0,\tau;W^{k+1,\infty}(\Omega))},  
\end{multline*} 
\begin{multline*}
    \int_0^{\tau} \sumK{} \int_{\partial \mathcal{K}}  -\frac{\alpha}{2}\diff{\widehat\varrho_h} \Pi_h \Psi \ds{} \dt{} =  \int_0^{\tau} \underbrace{\sumK{} \int_{\partial \mathcal{K}}  -\frac{\alpha}{2}\diff{\widehat\varrho_h} \Psi \ds{}}_{=0 \text{ (by periodic BC)}} \dt{} \\ - \int_0^{\tau} \sumK{} \int_{\partial \mathcal{K}}  \frac{\alpha}{2}\diff{\widehat\varrho_h} (\Pi_h \Psi-\Psi) \ds{} \dt{} 
    = \int_0^{\tau} \sumintall{} \int_{\sigma}  \frac{\alpha}{2}\diff{\widehat\varrho_h} \diff{\Pi_h \Psi-\Psi} \ds{} \dt{}\\
    \lesssim \overline{\alpha} \int_0^{\tau} \left( \sumK{} h \norm{\widehat\varrho_h}_{L^1(\partial K)} \right) \underbrace{\max_{\sigma \in \mathcal{E}_h} \ (h^{-1} \norm{\diff{\Pi_h \Psi-\Psi}}_{L^{\infty (\sigma)}})}_{\norm{\Pi_h \Psi-\Psi}_{J^{\infty}(\Omega)}} \dt{}  \\
    \lesssim h^k \overline{\alpha} \norm{\widehat\varrho_h}_{L^1(0,\tau;L^{1}(\Omega))} \norm{\Psi}_{L^{\infty}(0,\tau;W^{k+1,\infty}(\Omega))},  
\end{multline*} 
\textbf{Nudging term} \\
\begin{multline*}
        - \int_{0}^{\tau} \mathbbm{1}_{t \in [0,T]} \int_{\Omega}\Lambda_\varrho (\widehat{\varrho}_h- I_{\delta}[\varrho]) \cdot \Pi_h \Psi  \dx{} \dt{} = - \int_{0}^{\tau} \mathbbm{1}_{t \in [0,T]} \int_{\Omega}\Lambda_\varrho (\widehat{\varrho}_h- I_{\delta}[\varrho]) \cdot \Psi  \dx{} \dt{} \\ - \int_{0}^{\tau} \mathbbm{1}_{t \in [0,T]} \int_{\Omega}\Lambda_\varrho (\widehat{\varrho}_h- I_{\delta}[\varrho]) \cdot (\Pi_h \Psi - \Psi)  \dx{} \dt{} \\
        \lesssim - \int_{0}^{\tau} \mathbbm{1}_{t \in [0,T]} \int_{\Omega}\Lambda_\varrho (\widehat{\varrho}_h- I_{\delta}[\varrho]) \cdot \Psi  \dx{} \dt{} + \Lambda_\varrho \left( \norm{\widehat{\varrho}_h}_{L^1L^1} + \norm{ \varrho}_{L^1L^1}  \right) h^{k+1} \norm{\Psi}_{L^{\infty}W^{k+1,\infty}}. 
    \end{multline*}
\par Inserting these in \eqref{cons-mass_sub}, we obtain the mass consistency \eqref{Syn cons-mass - nudge2} with $e_{\widehat{\varrho}} (\tau,|\Omega|,\Lambda_\varrho, h, \Psi) = C(|\Omega|,\norm{\Psi}_{W^{1,\infty}W^{k+1,\infty}}, \norm{\widehat\varrho_h \widehat{\boldsymbol{u}}_h}_{L^1L^1},\norm{\widehat\varrho_h }_{L^{\infty}L^1}, \norm{\varrho}_{L^{1}L^1},\overline{\alpha}) h^k$. \\
\textbf{Consistency analysis for the momentum update} \\
The momentum flux term with the Lax-Friedrichs numerical flux is treated analogously as in the mass update. Here, we present only the details corresponding to the viscous and the nudging terms. For $\boldsymbol{\Phi} \in W^{1,\infty}([0,\tau];W^{k+1,\infty}(\Omega;\mathbb{R}^d))$, we have the following: \\
\textbf{Viscous term} $\int_0^{\tau} B_h(\widehat{\boldsymbol{u}}_h, \Pi_h \boldsymbol{\Phi}) \dt{}$ \\
\begin{multline*}
    \int_0^{\tau} \sumK{}  \int_{\mathcal{K}} \mathbb{S} (\nabla_x \widehat{\boldsymbol{u}}_h) : \nabla_x \Pi_h \boldsymbol{\Phi} \dx{} \dt{}  \lesssim  \int_0^{\tau} \sumK{}  \int_{\mathcal{K}} \mathbb{S} (\nabla_x \widehat{\boldsymbol{u}}_h) : \nabla_x  \boldsymbol{\Phi} \dx{} \dt{} \\ + h^k \norm{\nabla_x \widehat{\boldsymbol{u}}_h}_{L^1L^1}  \norm{\boldsymbol{\Phi}}_{L^{\infty}W^{k+1,\infty}},
\end{multline*}
\begin{multline*}
    \int_0^{\tau} \sumintall{} \int_{\sigma} \diff{\widehat{\boldsymbol{u}}_h} \cdot \avg{\mathbb{S}(\nabla_x \Pi_h \boldsymbol{\Phi})} \cdot \boldsymbol{n} \ds{} \dt{} \\
    \lesssim \int_0^{\tau} \sumintall{} \int_{\sigma} \diff{\widehat{\boldsymbol{u}}_h} \cdot \underbrace{\avg{\mathbb{S}(\nabla_x \boldsymbol{\Phi})}}_{\mathbb{S}(\nabla_x \boldsymbol{\Phi})} \cdot \boldsymbol{n} \ds{} \dt{} + h^k \norm{\widehat{\boldsymbol{u}}_h}_{L^2J^2} \norm{\boldsymbol{\Phi}}_{L^2W^{k+1,2}}  \\
    \lesssim -\int_0^{\tau} \sumK{} \int_{\partial K}  \widehat{\boldsymbol{u}}_h \cdot {\mathbb{S}(\nabla_x \boldsymbol{\Phi})} \cdot \boldsymbol{n} \ds{} \dt{} + h^k \norm{\widehat{\boldsymbol{u}}_h}_{L^2J^2} \norm{\boldsymbol{\Phi}}_{L^2W^{k+1,2}},
\end{multline*}
\begin{multline*}
    \int_0^{\tau} \sumintall{} \int_{\sigma}  \diff{\Pi_h \boldsymbol{\Phi}} \cdot \avg{\mathbb{S}(\nabla_x \widehat{\boldsymbol{u}}_h)} \cdot \boldsymbol{n} \ds{} \dt{} \\
    \lesssim \int_0^{\tau} \sumintall{} \int_{\sigma} \underbrace{\diff{ \boldsymbol{\Phi}}}_0 \cdot \avg{\mathbb{S}(\nabla_x \widehat{\boldsymbol{u}}_h)} \cdot \boldsymbol{n} \ds{} \dt{} + h^k \norm{\nabla_x \widehat{\boldsymbol{u}}_h}_{L^2L^2} \norm{\boldsymbol{\Phi}}_{L^{2}W^{k+1,2}},
\end{multline*}
\begin{multline*}
    \int_0^{\tau} \sumintall{} \int_{\sigma} \frac{\eta}{h_\sigma} \diff{\widehat{\boldsymbol{u}}_h} \cdot \diff{\Pi_h \boldsymbol{\Phi}} \ds{} 
    \lesssim \int_0^{\tau} \sumintall{} \int_{\sigma} \frac{\eta}{h_\sigma} \diff{\widehat{\boldsymbol{u}}_h} \cdot \underbrace{\diff{ \boldsymbol{\Phi}}}_0 \ds{} + \eta h^k \norm{\widehat{\boldsymbol{u}}_h}_{L^2J^2}\norm{\boldsymbol{\Phi}}_{L^2W^{k+1,2}}. 
\end{multline*}
\textbf{Nudging term}\\
\begin{multline*}
        - \int_{0}^{\tau} \mathbbm{1}_{t \in [0,T]} \int_{\Omega}\Lambda_{\boldsymbol{u}} (1+\widehat{\varrho}_h) (\widehat{\boldsymbol{u}}_h- I_{\delta}[\boldsymbol{u}]) \cdot \Pi_h \boldsymbol{\Phi}  \dx{} \dt{} = - \int_{0}^{\tau} \mathbbm{1}_{t \in [0,T]} \int_{\Omega}\Lambda_{\boldsymbol{u}} (1+\widehat{\varrho}_h) (\widehat{\boldsymbol{u}}_h- I_{\delta}[\boldsymbol{u}]) \cdot \boldsymbol{\Phi}  \dx{} \dt{} \\ - \int_{0}^{\tau} \mathbbm{1}_{t \in [0,T]} \int_{\Omega}\Lambda_{\boldsymbol{u}} (1+\widehat{\varrho}_h) (\widehat{\boldsymbol{u}}_h- I_{\delta}[\boldsymbol{u}]) \cdot (\Pi_h \boldsymbol{\Phi} - \boldsymbol{\Phi})  \dx{} \dt{} \\
        \lesssim - \int_{0}^{\tau} \mathbbm{1}_{t \in [0,T]} \int_{\Omega}\Lambda_{\boldsymbol{u}} (1+\widehat{\varrho}_h) (\widehat{\boldsymbol{u}}_h- I_{\delta}[\boldsymbol{u}]) \cdot \boldsymbol{\Phi}  \dx{} \dt{} \\
        + \Lambda_{\boldsymbol{u}} \left( \norm{\widehat{\boldsymbol{u}}_h}_{L^1L^1} + \norm{\widehat{\varrho}_h\widehat{\boldsymbol{u}}_h}_{L^1L^1} + \norm{ \boldsymbol{u}}_{L^1L^1} + \norm{\widehat{\varrho}_h}_{L^1L^1}\norm{ \boldsymbol{u}}_{L^\infty L^\infty}  \right) h^{k+1} \norm{\boldsymbol{\Phi}}_{L^{\infty}W^{k+1,\infty}}. 
    \end{multline*}
Thus, by using these estimates, we obtain the momentum consistency \eqref{Syn cons-mom - nudge2} with 
\begin{multline*}
    e_{\widehat{\boldsymbol{m}}}  (\tau,|\Omega|,\Lambda_{\boldsymbol{u}}, h, \boldsymbol{\Phi}) = C (\tau,|\Omega|,\norm{\boldsymbol{\Phi}}_{W^{1,\infty}W^{k+1,\infty}}, \norm{\widehat\varrho_h \widehat{\boldsymbol{u}}_h}_{L^{\infty}L^1},\norm{\widehat\varrho_h \widehat{\boldsymbol{u}}_h \widehat{\boldsymbol{u}}_h }_{L^1L^1},\norm{p(\widehat\varrho_h)}_{L^1L^1}, \\ \norm{\widehat\varrho_h \widehat{\boldsymbol{f}}_h}_{L^1L^1},  \norm{\nabla_x \widehat{\boldsymbol{u}}_h}_{L^2L^2},\norm{\widehat{\boldsymbol{u}}_h}_{L^2J^2},\overline{\alpha} ) h^k. 
\end{multline*}
\end{proof}

\begin{proof}[Supplementary material in the proof of \Cref{thm: sync prop}]
\label{Proof_thm: sync prop}
    By using \Cref{Lem: (rho_h-rho)(u_h-u)}, we obtain the following estimate for $|R_{1}^E|$:
\begin{equation}
    |R_{1}^E| \leq C_{1} \left( C_0^* \int_0^{\tau} \int_{\Omega} E(\widehat{\varrho}_h,\widehat{\boldsymbol{u}}_h|\varrho,\boldsymbol{u}) \dx{} \dt{} \right. 
        \left. + \xi \int_0^{\tau} \norm{\widehat{\boldsymbol{u}}_h-\boldsymbol{u}}_{L^2(\Omega)}^2 \dt{} \right),
\end{equation}
where $C_1$ depends on $\norm{\frac{\nabla_x \cdot \mathbb{S}(\nabla_x \boldsymbol{u})}{\varrho} + \boldsymbol{f}}_{L^{\infty}((0,\tau)\times \Omega)}$, and $C_0^*, \xi>0$ are detailed in \Cref{Lem: (rho_h-rho)(u_h-u)}. \\
Further, by H\"older's inequality, we observe the following estimates:
\begin{gather}
    \modL{R_2^E} \leq C_2 \int_0^{\tau} \int_{\Omega} E(\widehat{\varrho}_h,\widehat{\boldsymbol{u}}_h|\varrho,\boldsymbol{u}) \dx{}\dt{}, \modL{R_3^E} \leq C_3 \int_0^{\tau} \int_{\Omega} E(\widehat{\varrho}_h,\widehat{\boldsymbol{u}}_h|\varrho,\boldsymbol{u}) \dx{} \dt{}
\end{gather}
where $C_2, C_3$ depend on $\norm{\nabla_x \boldsymbol{u}}_{L^{\infty}((0,\tau)\times \Omega)}$, 
and $\norm{\nabla_x \cdot \boldsymbol{u}}_{L^{\infty}((0,\tau)\times \Omega)}$ respectively. \\
By using \Cref{Lem: (rho_h-rho)(u_h-u)} and the approximation property \eqref{Approx prop - Sobolev norm} on $\boldsymbol{f}$, we obtain the following estimate for $|R_{4}^E|$:
\begin{eqnarray}
    |R_{4}^E| &\leq& \left| \int_0^{\tau} \int_{\Omega} \left( \widehat{\boldsymbol{f}}_h \cdot  (\widehat{\varrho}_h-\varrho) (\boldsymbol{u}-\widehat{\boldsymbol{u}}_h) + \varrho  (\widehat{\boldsymbol{f}}_h-\boldsymbol{f}) \cdot (\boldsymbol{u}-\widehat{\boldsymbol{u}}_h) \right) \dx{} \dt{} \right| \nonumber \\
    &\leq& C_4  \left( C_0^* \int_0^{\tau} \int_{\Omega} E(\widehat{\varrho}_h,\widehat{\boldsymbol{u}}_h|\varrho,\boldsymbol{u}) \dx{} \dt{} \right. \nonumber 
        \left. + \xi \int_0^{\tau} \norm{\widehat{\boldsymbol{u}}_h-\boldsymbol{u}}_{L^2(\Omega)}^2 \dt{} \right) \nonumber \\
        && + C_4'  \left( \frac{1}{2\widehat\xi}h^{2(k+1)} \norm{\boldsymbol{f}}_{L^{2}W^{k+1,2}}^2 \right. \nonumber  \left. + \frac{\widehat\xi}{2} \norm{\widehat{\boldsymbol{u}}_h - \boldsymbol{u}}_{L^2L^2}^2 \right) 
\end{eqnarray}
where $C_4, C_4'$, respectively, depend on $\norm{\boldsymbol{f}}_{L^{\infty}((0,\tau)\times \Omega)}, \norm{\varrho}_{L^{\infty}((0,\tau)\times \Omega)}$.
\end{proof}

\section{Modified nudging term}\label{a1}
In this section, we propose and analyse another nudging term. This nudging  is often used in the literature for simple dynamical systems as discussed in Introduction. More precisely, the interpolation operator is applied to both the synchronised and the observed solutions. The synchronised system reads as,
 \begin{align}
    &\partial_t \widehat\varrho +  \divx{} (\widehat{\varrho} \widehat{\boldsymbol{u}})  =-\mathbbm{1}_{t\in[0,T]}\Lambda_{{\varrho}} ({I}_{\delta}[\widehat{\varrho}] -{I}_{\delta}[\varrho]), \label{ns_s_rhoo}\\
    &\partial_t (\widehat{\varrho} \widehat{\boldsymbol{u}}) + \divx{} (\widehat{\varrho} \widehat{\boldsymbol{u}} \otimes \widehat{\boldsymbol{u}} + \widehat{p}\mathbb{I})  = \widehat\varrho \widehat{\boldsymbol{f}} +   \divx{} \mathbb{S}(\nabla\widehat{\boldsymbol{u}})-\mathbbm{1}_{t\in[0,T]}\Lambda_{{\boldsymbol{u}}}(1+ \widehat \varrho) ({I}_{\delta}[\widehat{\boldsymbol{u}}]-{I}_{\delta}[\boldsymbol{u}]). \label{ns_s_mm}
 \end{align} 
It can also be written in the form of \eqref{NS} with the nudging term 
\begin{equation*} 
    N(\widehat{\boldsymbol{U}},\boldsymbol{U}) = 
    \left(\begin{array}{c}
        -\mathbbm{1}_{t\in[0,T]}\Lambda_{{\varrho}} ({I}_{\delta}[\widehat{\varrho}] -{I}_{\delta}[\varrho])\\
        -\mathbbm{1}_{t\in[0,T]}\Lambda_{{\boldsymbol{u}}}(1+ \widehat \varrho) ({I}_{\delta}[\widehat{\boldsymbol{u}}]-{I}_{\delta}[\boldsymbol{u}])\\
        \end{array}\right).
\end{equation*}

\subsection{Numerical analysis}
\begin{lemma}
\label{lem:averaging pw}
Let $f$ be piecewise $H^1$ on a quasi-uniform mesh $\mathcal{T}_h$. Then
\begin{equation*}
\norm{f-I_\delta[f]}_{L^2(\Omega)}\leq C\delta\left(\norm{\nabla_x f}_{L^2(\Omega)}+\norm{f}_{J^2(\Omega)}\right).
\end{equation*}
\end{lemma}
\begin{proof}
Since the cells in $Q$ have equal size, $I_\delta[f]|_Q$ is the mean of $f$ over $Q$. The claim follows from the Poincar\'e--Friedrichs inequality for piecewise $H^1$ functions \cite[(1.9)]{Brenner2003} applied to $f-I_\delta[f]$ on $Q$, and scaling (for $d=1$, it follows directly from the fundamental theorem of calculus).
\end{proof}
To obtain analogous error estimates for a new nudging term as in \Cref{thm: sync prop}, we need to assume additional stability conditions as presented below. 
\begin{theorem}[Synchronisation property]
\label{thm: sync prop2}
    Let $(\widehat{\varrho}_h,\widehat{\boldsymbol{u}}_h)$ be a numerical solution obtained by DG scheme for \eqref{ns_s_rhoo}-\eqref{ns_s_mm} and let $(\varrho,\boldsymbol{u})$ be the solution of Navier-Stokes equations \eqref{NS_rho}-\eqref{NS_m} satisfying regularity \eqref{cond reg 1}-\eqref{cond reg 2}. Let us assume that $$\norm{\widehat{\varrho}_h}_{L^\infty L^\infty} \lesssim 1, \quad \norm{\nabla_x\widehat{\varrho}_h}_{L^\infty((0,T);L^2(\Omega))}+\norm{\widehat{\varrho}_h}_{L^\infty((0,T);J^2(\Omega))} \lesssim 1.$$
    Let $$\Lambda_{\boldsymbol{u}} \geq 2\Lambda_\varrho \left( 1 + \norm{\widehat{\varrho}_h}_{L^\infty ((0,T)\times \Omega)} + \norm{\varrho}_{L^\infty ((0,T)\times\Omega)} + C \norm{\boldsymbol{u}}_{L^\infty ((0,T)\times\Omega)}^2 \right), \qquad \delta^2\Lambda_{\boldsymbol{u}} \lesssim K(\mu,\lambda,d)$$ for a given $\Lambda_\varrho$. Then for $\tau \leq T$,
    \begin{equation}
    \label{Thm: Sync prop2 1}
    \int_{\Omega}E(\widehat{\varrho}_h,\widehat{\boldsymbol{u}}_h|\varrho,\boldsymbol{u}) \dx{} (t=\tau) \lesssim \mathrm{e}^{-(\frac{\Lambda_\varrho}{2} - C)\tau} \int_{\Omega}E(\widehat{\varrho}_h,\widehat{\boldsymbol{u}}_h|\varrho,\boldsymbol{u}) \dx{} (t=0) + \frac{h^k + \delta^2\Lambda_\varrho}{\frac{\Lambda_\varrho}{2} - C},
    \end{equation}
    and for $\tau > T$,
    \begin{multline}
    \label{Thm: Sync prop2 2}
    \int_{\Omega}E(\widehat{\varrho}_h,\widehat{\boldsymbol{u}}_h|\varrho,\boldsymbol{u}) \dx{} (t=\tau) \lesssim \left[ h^k +   \int_{\Omega}E(\widehat{\varrho}_h,\widehat{\boldsymbol{u}}_h|\varrho,\boldsymbol{u}) \dx{} (t=T) \right] \mathrm{e}^{C(\tau-T)}  \\
    \lesssim \left[ h^k + \mathrm{e}^{-(\frac{\Lambda_\varrho}{2} - C)T} \int_{\Omega}E(\widehat{\varrho}_h,\widehat{\boldsymbol{u}}_h|\varrho,\boldsymbol{u}) \dx{} (t=0) + \frac{h^k + \delta^2\Lambda_\varrho}{\frac{\Lambda_\varrho}{2} - C} \right] \mathrm{e}^{C(\tau-T)},
    \end{multline}
where $\Lambda_\varrho > 2C$.
The constant $C$ depends on $\delta, \gamma,\norm{\boldsymbol{f}}_{L^{\infty}((0,\tau)\times \Omega)}$, and the constant $D$ in \eqref{cond reg 2}. The constants in front of $h^k$ depend also on $\Lambda_\varrho$ and $\Lambda_{\boldsymbol{u}}$.
\end{theorem}
\begin{proof}
    In this case, the relative energy inequality simplifies as
\begin{multline*}
    \left[\int_{\Omega}E(\widehat{\varrho}_h,\widehat{\boldsymbol{u}}_h|\varrho,\boldsymbol{u}) \dx{}\right]_{t=0}^{\tau} + \int_0^{\tau}B_h(\widehat{\boldsymbol{u}}_h - \boldsymbol{u},\widehat{\boldsymbol{u}}
    _h - \boldsymbol{u})  \dt{} + \int_0^\tau \mathbbm{1}_{t \in [0,T]} \int_\Omega \Lambda_\varrho E(\widehat{\varrho}_h,\widehat{\boldsymbol{u}}_h|\varrho,\boldsymbol{u}) \dx{} \dt{} \\
    + \int_0^\tau \mathbbm{1}_{t \in [0,T]} \Lambda_{\boldsymbol{u}}  \norm{\widehat{\boldsymbol{u}}_h - \boldsymbol{u}}_{L^2(\Omega)}^2 \dt{} + \int_0^\tau \mathbbm{1}_{t \in [0,T]} \frac{\Lambda_{\boldsymbol{u}}}{2} \int_\Omega \widehat{\varrho}_h |\widehat{\boldsymbol{u}}_h - \boldsymbol{u}|^2 \dx{} \dt{} \leq  e_{\widehat{S}} + \sum_{i=1}^4 R_i^E \\
    + \int_0^\tau \mathbbm{1}_{t \in [0,T]} \Lambda_\varrho \int_\Omega   \underbrace{(I_\delta[\widehat{\varrho}_h]-I_\delta[\varrho])}_{(I_\delta[\widehat{\varrho}_h]-\widehat{\varrho}_h) + (\widehat{\varrho}_h-\varrho) + (\varrho-I_\delta[\varrho])} \boldsymbol{u} \cdot (\boldsymbol{u} -\widehat{\boldsymbol{u}}_h) \dx{} \dt{} \\ + \int_0^\tau \mathbbm{1}_{t \in [0,T]} \frac{\Lambda_\varrho}{2} \int_\Omega (I_\delta[\widehat{\varrho}_h]-I_\delta[\varrho]) |\boldsymbol{u} -\widehat{\boldsymbol{u}}_h|^2 \dx{} \dt{}   \\
    - \int_0^\tau \mathbbm{1}_{t \in [0,T]} \Lambda_\varrho \int_\Omega \left( P'(\widehat{\varrho}_h) - P'(\varrho)\right)\left( (I_\delta[\widehat{\varrho}_h] - \widehat{\varrho}_h ) - (I_\delta[\varrho] - \varrho ) \right) \dx{} \dt{} \\
    - \int_0^\tau \mathbbm{1}_{t \in [0,T]} \Lambda_{\boldsymbol{u}} \int_\Omega (1+\widehat{\varrho}_h) ((I_\delta[\widehat{\boldsymbol{u}}_h] - \widehat{\boldsymbol{u}}_h) -(I_\delta[\boldsymbol{u}]-\boldsymbol{u})) \cdot (\widehat{\boldsymbol{u}}_h-\boldsymbol{u}) \dx{} \dt{}. 
\end{multline*}
Since $I_\delta$ is contraction in $L^2(\Omega)$ and $L^\infty(\Omega)$, and $\norm{\widehat{\varrho}_h-\varrho}_{L^2(\Omega)}^2 + \norm{P'(\widehat{\varrho}_h)-P'(\varrho)}_{L^2(\Omega)}^2 \lesssim \int_\Omega E(\widehat{\varrho}_h,\widehat{\boldsymbol{u}}_h|\varrho,\boldsymbol{u}) \dx{}$ by \Cref{Lem: ess-res bound by relative energy} and $\norm{\widehat{\varrho}_h}_{L^\infty L^\infty} \lesssim 1$, we obtain the following estimates, 
\begin{multline*}
    \left| \int_0^\tau \mathbbm{1}_{t \in [0,T]} \frac{\Lambda_\varrho}{2} \int_\Omega  (I_\delta[\widehat{\varrho}_h-\varrho]) |\boldsymbol{u} -\widehat{\boldsymbol{u}}_h|^2 \dx{} \dt{} \right| \leq \int_0^\tau \mathbbm{1}_{t \in [0,T]} \frac{\Lambda_\varrho}{2}  \norm{\widehat{\varrho}_h-\varrho}_{L^\infty(\Omega)} \int_\Omega |\boldsymbol{u} -\widehat{\boldsymbol{u}}_h|^2 \dx{} \dt{} \\
    \leq \int_0^\tau \mathbbm{1}_{t \in [0,T]} \frac{\Lambda_\varrho}{2} \left( \norm{\widehat{\varrho}_h}_{L^{\infty}(\Omega)} + \norm{\varrho}_{L^{\infty}(\Omega)} \right) \norm{\boldsymbol{u} -\widehat{\boldsymbol{u}}_h}_{L^2(\Omega)}^2 \dt{} ,
\end{multline*}
\begin{multline*}
    \left| \int_0^\tau \mathbbm{1}_{t \in [0,T]} \Lambda_\varrho \int_\Omega   (I_\delta[\widehat{\varrho}_h]-I_\delta[\varrho]) \boldsymbol{u} \cdot (\boldsymbol{u} -\widehat{\boldsymbol{u}}_h) \dx{} \dt{} \right| \\
    \leq \int_0^\tau \mathbbm{1}_{t \in [0,T]}  \Lambda_\varrho \norm{\boldsymbol{u}}_{L^\infty(\Omega)} \norm{\widehat{\varrho}_h-\varrho}_{L^2(\Omega)} \norm{\boldsymbol{u} -\widehat{\boldsymbol{u}}_h}_{L^2(\Omega)} \dt{} \\ 
    \leq \int_0^\tau \mathbbm{1}_{t \in [0,T]} \frac{\Lambda_\varrho}{4} \int_\Omega E(\widehat{\varrho}_h,\widehat{\boldsymbol{u}}_h|\varrho,\boldsymbol{u}) \dx{} \dt{} + \int_0^\tau \mathbbm{1}_{t \in [0,T]}  C \Lambda_\varrho \norm{\boldsymbol{u}}_{L^\infty(\Omega)}^2 \norm{\boldsymbol{u} -\widehat{\boldsymbol{u}}_h}_{L^2(\Omega)}^2 \dt{},
\end{multline*}
\begin{multline*}
    \left| \int_0^\tau \mathbbm{1}_{t \in [0,T]} \Lambda_\varrho \int_\Omega \left( P'(\widehat{\varrho}_h) - P'(\varrho)\right)\left((I_\delta[\widehat{\varrho}_h] - \widehat{\varrho}_h ) - (I_\delta[\varrho] - \varrho ) \right) \dx{} \dt{} \right| \\
    \leq \int_0^\tau \mathbbm{1}_{t \in [0,T]} \Lambda_\varrho \norm{P'(\widehat{\varrho}_h) - P'(\varrho)}_{L^2(\Omega)} \norm{\widehat{\varrho}_h-\varrho-I_\delta[\widehat{\varrho}_h-\varrho]}_{L^2(\Omega)} \dt{} \\
    \lesssim \int_0^\tau \mathbbm{1}_{t \in [0,T]} \Lambda_\varrho \delta \left( \int_\Omega E(\widehat{\varrho}_h,\widehat{\boldsymbol{u}}_h|\varrho,\boldsymbol{u}) \dx{} \right)^{1/2} \dt{} \leq \int_0^\tau \mathbbm{1}_{t \in [0,T]} \frac{\Lambda_\varrho}{4} \int_\Omega E(\widehat{\varrho}_h,\widehat{\boldsymbol{u}}_h|\varrho,\boldsymbol{u}) \dx{} \dt{} + C\delta^2 \Lambda_\varrho,
\end{multline*}
\begin{multline*}
    \left|\int_0^\tau \mathbbm{1}_{t \in [0,T]} \Lambda_{\boldsymbol{u}} \int_\Omega (1+\widehat{\varrho}_h) ((I_\delta[\widehat{\boldsymbol{u}}_h] - \widehat{\boldsymbol{u}}_h)-(I_\delta[\boldsymbol{u}]-\boldsymbol{u})) \cdot (\widehat{\boldsymbol{u}}_h-\boldsymbol{u}) \dx{} \dt{} \right| \\
    \lesssim \int_0^\tau \mathbbm{1}_{t \in [0,T]} \Lambda_{\boldsymbol{u}} \delta \left( \norm{\nabla_x(\widehat{\boldsymbol{u}}_h-\boldsymbol{u})}_{L^2(\Omega)} + \norm{\widehat{\boldsymbol{u}}_h-\boldsymbol{u}}_{J^2(\Omega)} \right) \norm{\widehat{\boldsymbol{u}}_h-\boldsymbol{u}}_{L^2(\Omega)} \dt{} \\
    \leq \int_0^\tau \frac{K(\mu,\lambda,d)}{4} \left( \norm{\nabla_x(\widehat{\boldsymbol{u}}_h-\boldsymbol{u})}_{L^2(\Omega)}^2 + \norm{\widehat{\boldsymbol{u}}_h-\boldsymbol{u}}_{J^2(\Omega)}^2 \right) \dt{} + \int_0^\tau \mathbbm{1}_{t \in [0,T]} \frac{\Lambda_{\boldsymbol{u}}}{4} \norm{\widehat{\boldsymbol{u}}_h-\boldsymbol{u}}_{L^2(\Omega)}^2 \dt{}, 
\end{multline*}
where the last two estimates follow from \Cref{lem:averaging pw} together with $\norm{\nabla_x\widehat{\varrho}_h}_{L^\infty L^2}+\norm{\widehat{\varrho}_h}_{L^\infty J^2}\lesssim 1$ and \Cref{lem:averaging}, and $\delta^2\Lambda_{\boldsymbol{u}} \lesssim K(\mu,\lambda,d)$.
Therefore,
\begin{multline*}
    \left[\int_{\Omega}E(\widehat{\varrho}_h,\widehat{\boldsymbol{u}}_h|\varrho,\boldsymbol{u}) \dx{}\right]_{t=0}^{\tau} + \frac{3}{4}K(\mu,\lambda,d) \int_0^{\tau} \left(\norm{\nabla_x (\widehat{\boldsymbol{u}}_h - \boldsymbol{u})}_{L^2(\Omega)}^2 + \norm{\widehat{\boldsymbol{u}}_h - \boldsymbol{u}}_{J^2(\Omega)}^2 \right) \dt{} \\ + \int_0^\tau \mathbbm{1}_{t \in [0,T]} \int_\Omega \frac{\Lambda_\varrho}{2} E(\widehat{\varrho}_h,\widehat{\boldsymbol{u}}_h|\varrho,\boldsymbol{u}) \dx{} \dt{} \\
    + \int_0^\tau \mathbbm{1}_{t \in [0,T]} \left( \frac{3\Lambda_{\boldsymbol{u}}}{4} - \frac{\Lambda_\varrho}{2} \left( \norm{\widehat{\varrho}_h}_{L^{\infty}(\Omega)} + \norm{\varrho}_{L^{\infty}(\Omega)} \right) - C\Lambda_\varrho \norm{\boldsymbol{u}}_{L^\infty(\Omega)}^2 - (C_1+C_4)\xi - \frac{C_4'\widehat{\xi}}{2} \right) \\ \norm{\widehat{\boldsymbol{u}}_h - \boldsymbol{u}}_{L^2(\Omega)}^2 \dt{}  + \int_0^\tau \mathbbm{1}_{t \in [0,T]} \frac{\Lambda_{\boldsymbol{u}}}{2} \int_\Omega \widehat{\varrho}_h |\widehat{\boldsymbol{u}}_h - \boldsymbol{u}|^2 \dx{} \dt{} 
    \lesssim e_{\widehat{S}} + C \int_0^{\tau} \int_{\Omega} E(\widehat{\varrho}_h,\widehat{\boldsymbol{u}}_h|\varrho,\boldsymbol{u}) \dx{} \dt{} + h^{2k} + \delta^2\Lambda_\varrho.
\end{multline*}
Here, $C$ is a constant depending on $\left( C_2+C_3 + (C_1+C_4)C_0^* \right)$. \\
Since $\Lambda_{\boldsymbol{u}} \geq 2\Lambda_\varrho \left( 1 + \norm{\widehat{\varrho}_h}_{L^\infty ((0,T)\times \Omega)} + \norm{\varrho}_{L^\infty ((0,T)\times\Omega)} + C \norm{\boldsymbol{u}}_{L^\infty ((0,T)\times\Omega)}^2 \right)$ for a given $\Lambda_\varrho$, choosing $\xi$ and $\widehat{\xi}$ such that $(C_1+C_4)\xi + \frac{C_4'}{2}\widehat{\xi} \leq \min\left\{ \frac{\Lambda_{\boldsymbol{u}}}{4}, \frac{K(\mu,\lambda,d)}{4\widehat{C}} \right\}$, the Gronwall inequality yields \eqref{Thm: Sync prop2 1} for $\tau \leq T$. \\
For $\tau > T$, the nudging terms vanish, and \Cref{Lem: norm of u_h-u} together with the Gronwall inequality, yields \eqref{Thm: Sync prop2 2} as in the proof of \Cref{thm: sync prop}.
\end{proof}

\subsection{Numerical examples}
\begin{figure}[!ht]
    \centering
    \begin{subfigure}{0.4\textwidth}
        \includegraphics[width=\textwidth]{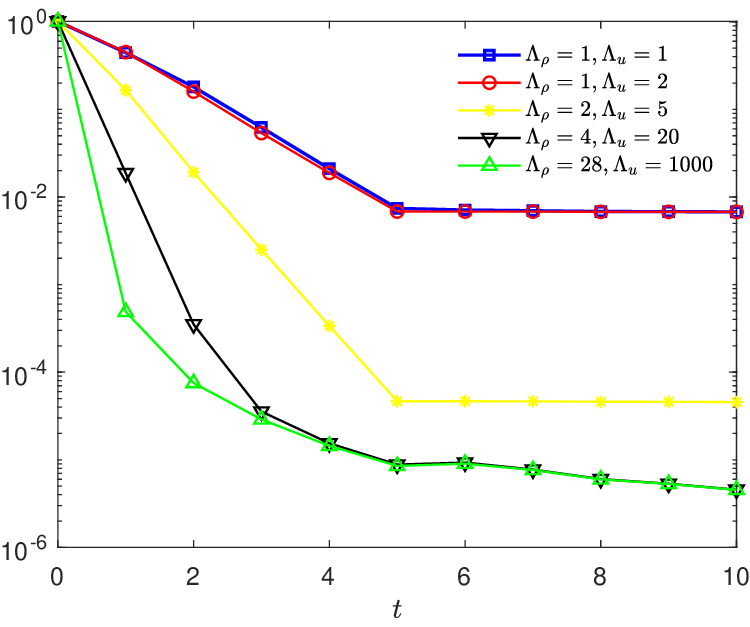}
        \caption{ $T=5$} 
    \end{subfigure}  
    \hfill
    \begin{subfigure}{0.4\textwidth}
        \includegraphics[width=\textwidth]{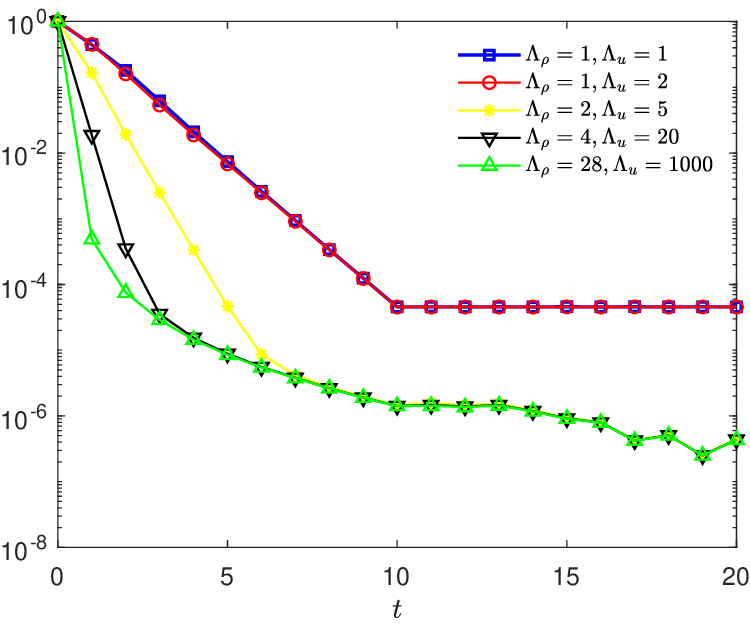}
        \caption{ $T=10$} 
    \end{subfigure} 
  
    \begin{subfigure}{0.4\textwidth}
        \includegraphics[width=\textwidth]{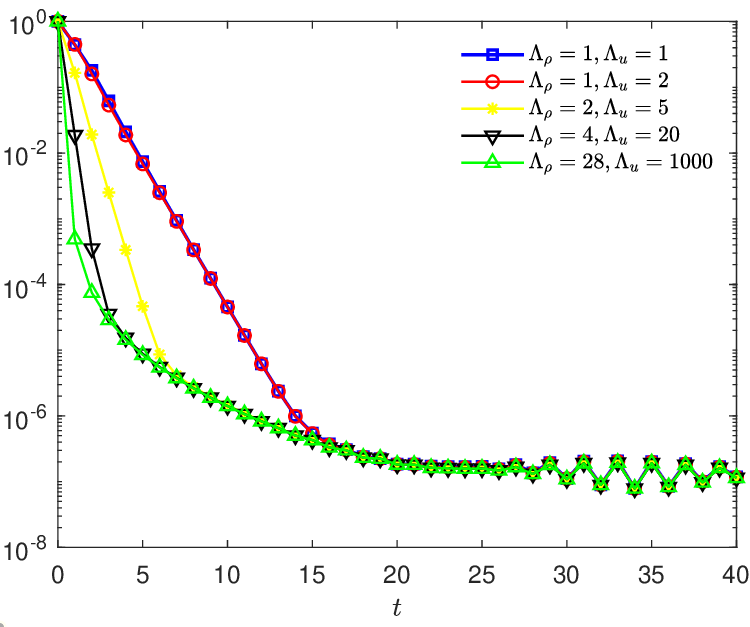}
        \caption{ $T=20$} 
    \end{subfigure}  
    \hfill
    \begin{subfigure}{0.4\textwidth}
        \includegraphics[width=\textwidth]{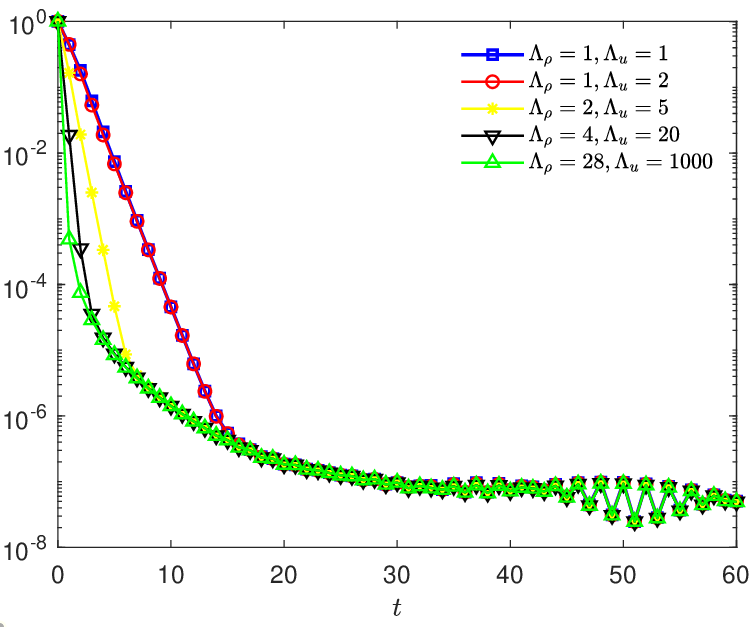}
        \caption{ $T=30$} 
    \end{subfigure} 
    \captionsetup{justification=centering}
    \caption{Example \ref{data_1d}: Time evolution of $||\varrho-\widehat{\varrho}||_{L^2}$ using a mesh with $N=160$ elements and different choices of $\Lambda_\varrho,\Lambda_u$, $\delta=1/10$.  }
    \label{fig:da1d_n}
\end{figure}

\begin{figure}[!ht]
    \centering
    \begin{subfigure}{0.36\textwidth} 
        \includegraphics[width=\textwidth]{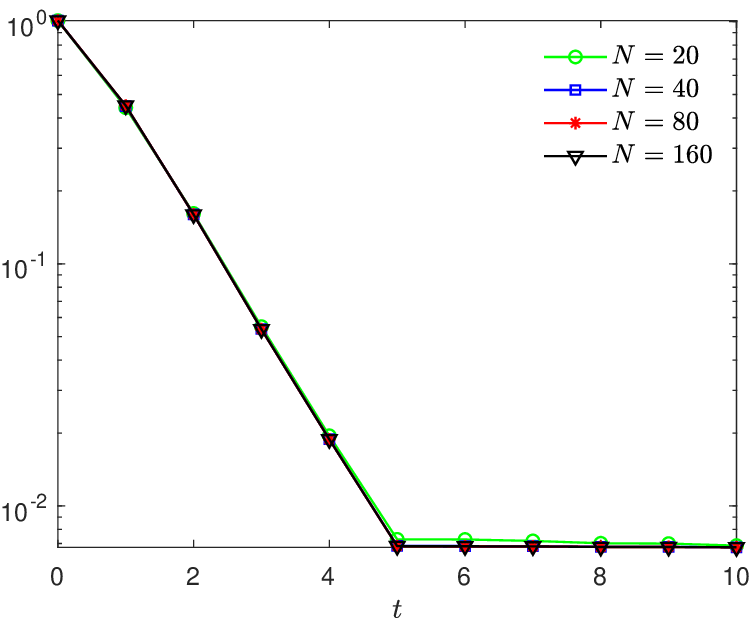}
        \caption{$T=5$} 
    \end{subfigure} 
    \qquad
    \begin{subfigure}{0.36\textwidth} 
        \includegraphics[width=\textwidth]{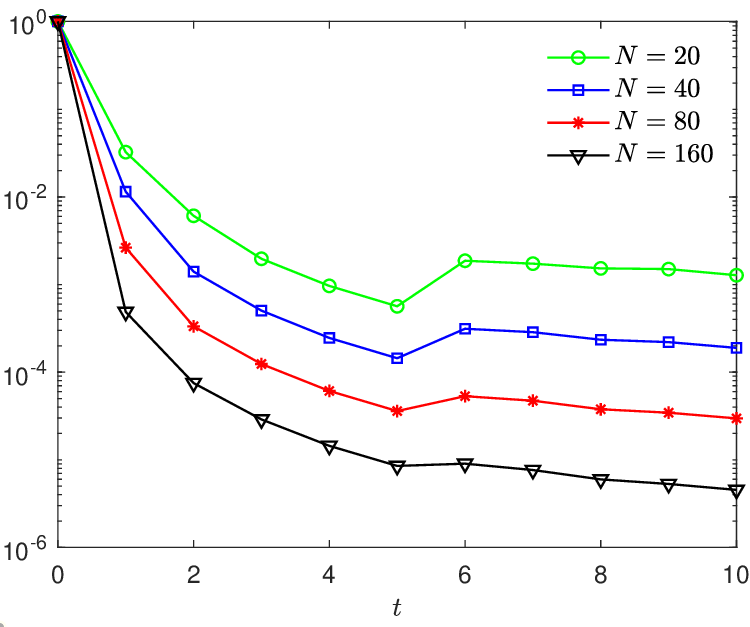}
        \caption{$T=5$} 
    \end{subfigure}  
    
    \begin{subfigure}{0.36\textwidth}
        \includegraphics[width=\textwidth]{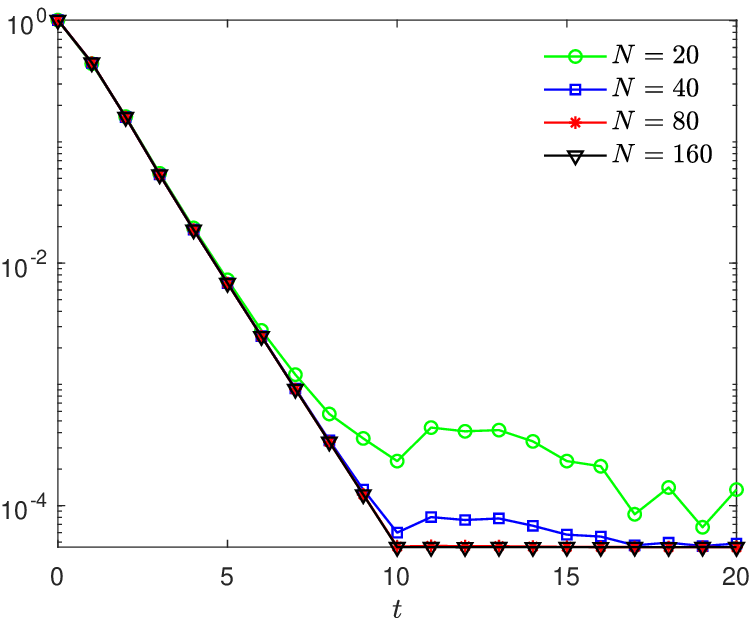}
        \caption{$T=10$} 
    \end{subfigure} 
    \qquad
    \begin{subfigure}{0.36\textwidth}
        \includegraphics[width=\textwidth]{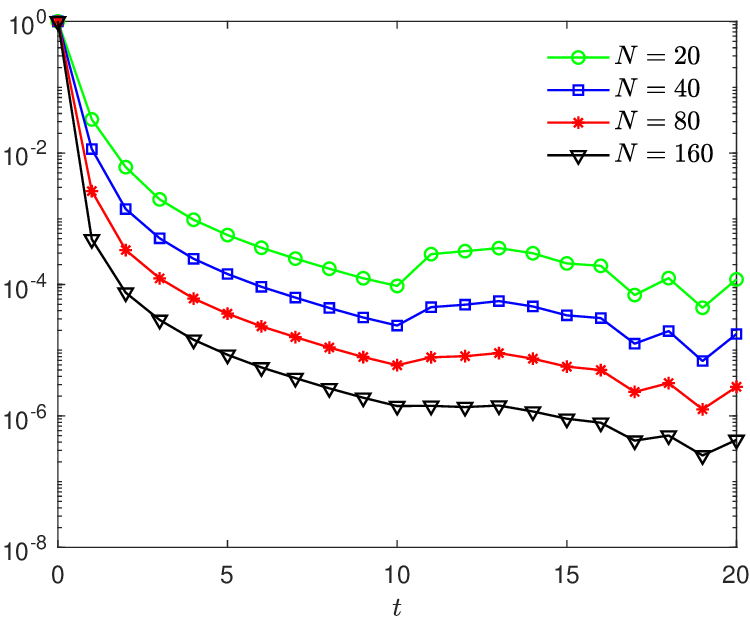}
        \caption{$T=10$} 
    \end{subfigure} 
  
    \begin{subfigure}{0.36\textwidth}
        \includegraphics[width=\textwidth]{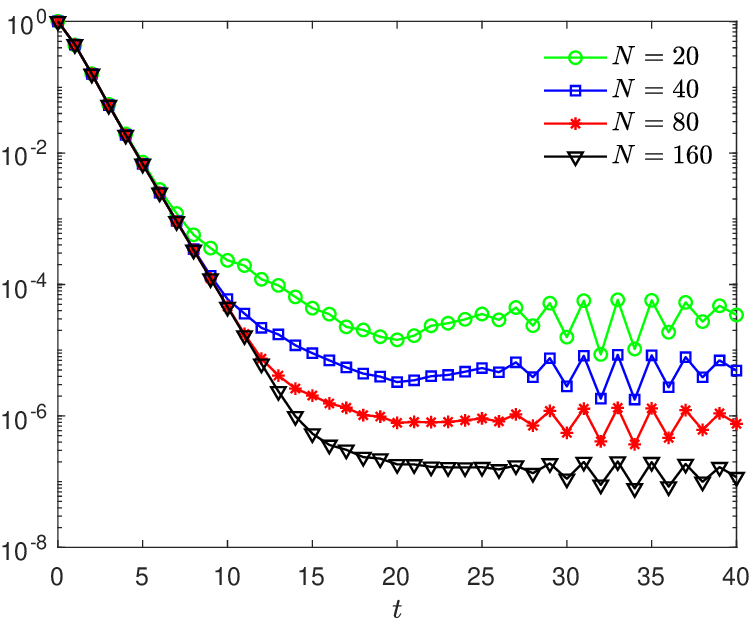}
        \caption{ $T=20$} 
    \end{subfigure} 
    \qquad
    \begin{subfigure}{0.36\textwidth}
        \includegraphics[width=\textwidth]{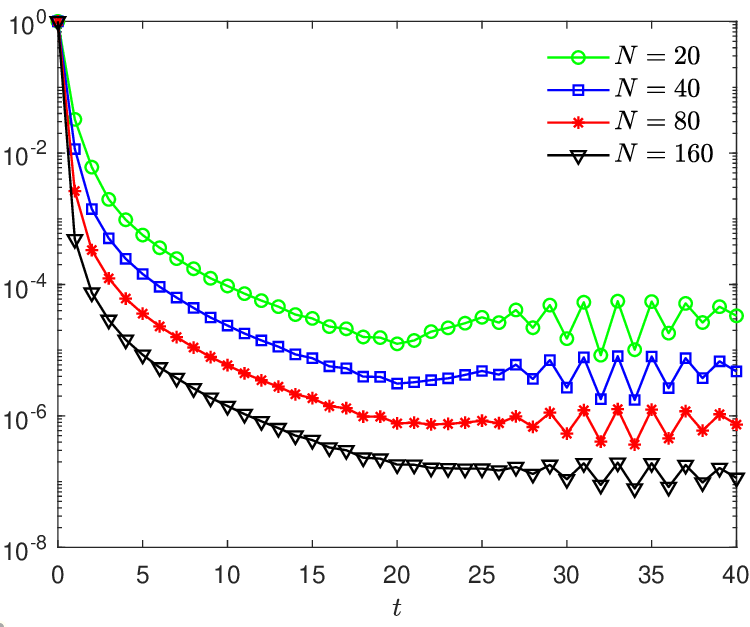}
        \caption{ $T=20$} 
    \end{subfigure} 
    
    \begin{subfigure}{0.36\textwidth}
        \includegraphics[width=\textwidth]{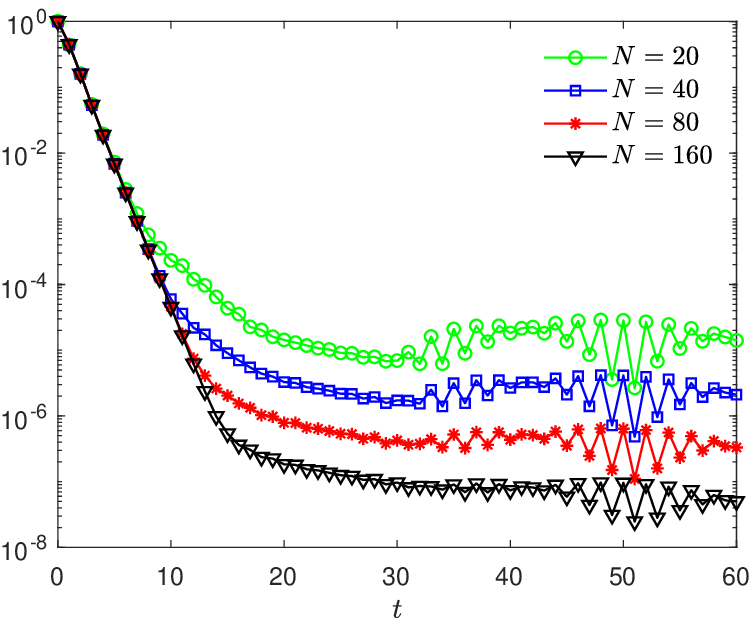}
        \caption{ $T=30$} 
    \end{subfigure} 
    \qquad
    \begin{subfigure}{0.36\textwidth}
        \includegraphics[width=\textwidth]{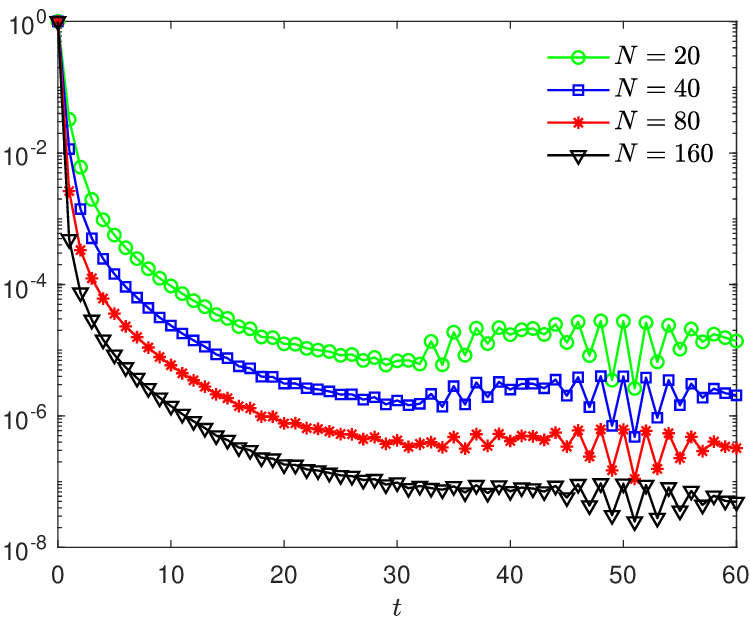}
        \caption{ $T=30$} 
    \end{subfigure} 
    \captionsetup{justification=centering}
    \caption{Example \ref{data_1d}: Time evolution of $||\varrho-\widehat{\varrho}||_{L^2}$ using meshes with $N$ elements. Left: $\Lambda_\varrho=1,\Lambda_u=2$, right: $\Lambda_\varrho=28,\Lambda_u=1000$, $\delta=1/10$. }
    \label{fig:L21d_n}
\end{figure}

We use the same SIPG scheme proposed in Section \ref{se:dg} coupled with IMEX-RK time discretisation to solve \eqref{ns_s_rhoo} - \eqref{ns_s_mm}.
For the one-dimensional case, the same example as in Section \ref{sub:nu} is tested, and the corresponding results are listed in Table \ref{ta:da1d_n} and Figs. \ref{fig:da1d_n} - \ref{fig:L21d_n}. 

The modified nudging terms yield an analogous synchronisation effect, as clearly reflected in the results. Nevertheless, a minor difference arises when the nudging mechanism acts over the time interval $[0,T]$. Unlike the nudging terms \eqref{ns_s_rho} - \eqref{ns_s_m}, the modified nudging terms \eqref{ns_s_rhoo} - \eqref{ns_s_mm} demonstrate that larger nudging parameters do not give rise to larger errors. Rather, as the nudging parameters increase, the feedback is stronger, and the synchronisation error decreases more rapidly. The synchronised system maintains a close fit to the observed solution. 

\begin{table}[htb!]
    \centering
    \footnotesize
    \caption{Example \ref{data_1d}: $L^{\infty}(T,2T;L^2(\Omega))$ norm of the errors of the density and momentum, $\delta=1/10$. }\label{ta:da1d_n}
    \begin{tabular}{c c c c c c c c c c}
    \toprule
    \multirow{2}{*}{$\Lambda$} &\multirow{2}{*}{$N$}  & \multicolumn{2}{c}{$T=5$} & \multicolumn{2}{c}{$T=10$} & \multicolumn{2}{c}{$T=20$} &  \multicolumn{2}{c}{$T=30$}\\
     \cmidrule(lr){3-4}  \cmidrule(lr){5-6} \cmidrule(lr){7-8} \cmidrule(lr){9-10}
     ~ & ~ &   \multicolumn{1}{c}{$\varrho$}&\multicolumn{1}{c}{$ \varrho u $} & \multicolumn{1}{c}{$\varrho$}&\multicolumn{1}{c}{$ \varrho u $}& \multicolumn{1}{c}{$\varrho$}&\multicolumn{1}{c}{$ \varrho u $} & \multicolumn{1}{c}{$\varrho$}&\multicolumn{1}{c}{$ \varrho u $}\\
     \midrule 
     \multirow{4}{*}{\makecell{$\Lambda_\varrho=1$\\$\Lambda_u =1$}}& 20  & 8.70E-03 & 2.16E-02 & 5.64E-04 & 2.59E-03 & 6.01E-05 & 2.69E-04 & 3.08E-05 & 1.38E-04 \\
     & 40  & 7.96E-03 & 1.71E-02 & 9.61E-05 & 3.96E-04 & 8.73E-06 & 3.91E-05 & 4.47E-06 & 2.01E-05 \\
     & 80  & 7.93E-03 & 1.69E-02 & 4.88E-05 & 7.61E-05 & 1.36E-06 & 6.08E-06 & 6.95E-07 & 3.12E-06 \\
     & 160 & 7.93E-03 & 1.69E-02 & 4.73E-05 & 6.00E-05 & 2.08E-07 & 9.27E-07 & 1.06E-07 & 4.78E-07 \\  
     \midrule
     \multirow{4}{*}{\makecell{$\Lambda_\varrho=1$\\$\Lambda_u =2$}}& 20  & 7.65E-03 & 1.48E-02 & 5.17E-04 & 2.36E-03 & 5.87E-05 & 2.63E-04 & 3.01E-05 & 1.35E-04 \\
     & 40  & 7.02E-03 & 8.36E-03 & 8.97E-05 & 3.57E-04 & 8.52E-06 & 3.82E-05 & 4.37E-06 & 1.96E-05 \\
     & 80  & 7.01E-03 & 8.22E-03 & 4.71E-05 & 5.76E-05 & 1.33E-06 & 5.94E-06 & 6.80E-07 & 3.06E-06 \\
     & 160 & 7.01E-03 & 8.21E-03 & 4.56E-05 & 1.95E-05 & 2.03E-07 & 9.09E-07 & 1.04E-07 & 4.67E-07 \\  
     \midrule
     \multirow{4}{*}{\makecell{$\Lambda_\varrho=2$\\$\Lambda_u =5$}}& 20  & 2.54E-03 & 1.23E-02 & 4.66E-04 & 2.13E-03 & 5.72E-05 & 2.56E-04 & 2.94E-05 & 1.32E-04 \\
     & 40  & 4.37E-04 & 2.11E-03 & 7.01E-05 & 3.21E-04 & 8.31E-06 & 3.72E-05 & 4.27E-06 & 1.92E-05 \\
     & 80  & 8.58E-05 & 3.46E-04 & 1.11E-05 & 5.07E-05 & 1.29E-06 & 5.79E-06 & 6.64E-07 & 2.98E-06 \\
     & 160 & 4.75E-05 & 5.63E-05 & 1.72E-06 & 7.89E-06 & 2.00E-07 & 9.05E-07 & 1.01E-07 & 4.56E-07\\  
     \midrule
     \multirow{4}{*}{\makecell{$\Lambda_\varrho=4$\\$\Lambda_u =20$}}& 20  & 2.33E-03 & 1.13E-02 & 4.41E-04 & 2.01E-03 & 5.64E-05 & 2.53E-04 & 2.90E-05 & 1.30E-04 \\
     & 40  & 3.96E-04 & 1.91E-03 & 6.64E-05 & 3.04E-04 & 8.20E-06 & 3.67E-05 & 4.21E-06 & 1.89E-05 \\
     & 80  & 6.60E-05 & 3.14E-04 & 1.05E-05 & 4.79E-05 & 1.28E-06 & 5.72E-06 & 6.56E-07 & 2.95E-06 \\
     & 160 & 1.09E-05 & 5.08E-05 & 1.63E-06 & 7.46E-06 & 2.00E-07 & 9.04E-07 & 1.00E-07 & 4.50E-07 \\  
     \midrule
     \multirow{4}{*}{\makecell{$\Lambda_\varrho=28$\\$\Lambda_u =1000$}}& 20  & 2.24E-03 & 1.09E-02 & 4.33E-04 & 1.97E-03 & 5.62E-05 & 2.52E-04 & 2.89E-05 & 1.30E-04 \\
     & 40  & 3.80E-04 & 1.84E-03 & 6.51E-05 & 2.98E-04 & 8.17E-06 & 3.66E-05 & 4.20E-06 & 1.88E-05 \\
     & 80  & 6.32E-05 & 3.01E-04 & 1.03E-05 & 4.69E-05 & 1.27E-06 & 5.69E-06 & 6.53E-07 & 2.93E-06 \\
     & 160 & 1.05E-05 & 4.86E-05 & 1.60E-06 & 7.30E-06 & 2.00E-07 & 9.04E-07 & 9.97E-08 & 4.48E-07 \\  
    \bottomrule
    \end{tabular}
\end{table}

\addcontentsline{toc}{section}{References}
\bibliographystyle{abbrv} 
\bibliography{references}

\end{document}